\documentclass[11pt,reqno]{amsart}
\usepackage{enumitem}
\usepackage{xparse}
\usepackage{color}
\usepackage{comment}
\usepackage{lineno}
\usepackage{amssymb}
\setlist[enumerate]{leftmargin=*}
\setlist[itemize]{leftmargin=*}
\setlist[description]{leftmargin=*}
\usepackage{mathtools}

\def\ell{l}
\def\R{\mathbb{R}}
\def\N{\mathbb{N}}

\def\calB{\mathcal{B}}

\def\calF{\mathcal{F}}

\def\e{\varepsilon}

\renewcommand{\epsilon}{\varepsilon}

\newcommand{\loc}{{\rm loc}}

\newcommand{\cd}{\mathrel{}\middle|\mathrel{}}
\NewDocumentCommand{\setdef}{o m}{%
  \left\{\IfNoValueF{#1}{#1\cd}#2\right\}%
}
\NewDocumentCommand{\mini}{o m}{%
  \min\left\{\IfNoValueF{#1}{#1\cd}#2\right\}%
}
\NewDocumentCommand{\maxi}{o m}{%
  \max\left\{\IfNoValueF{#1}{#1\cd}#2\right\}%
}
\NewDocumentCommand{\supr}{o m}{%
  \sup\left\{\IfNoValueF{#1}{#1\cd}#2\right\}%
}
\NewDocumentCommand{\infi}{o m}{%
  \inf\left\{\IfNoValueF{#1}{#1\cd}#2\right\}%
}
\NewDocumentCommand{\ball}{o m}{%
  B_{#2}\IfNoValueF{#1}{(#1)}%
}

\renewcommand{\thesection}{\textup{\arabic{section}}}

\renewcommand{\thesubsection}{\textup{\arabic{section}.\arabic{subsection}}}

\renewcommand{\thesubsubsection}{\textup{\arabic{section}.\arabic{subsection}.\arabic{subsubsection}}}

\theoremstyle{plain}

\newtheorem{theorem}{Theorem}[section]

\renewcommand{\thetheorem}{\textup{\arabic{section}.\arabic{theorem}}}

\newtheorem{lemma}[theorem]{Lemma}
\newtheorem{proposition}[theorem]{Proposition}
\newtheorem{corollary}[theorem]{Corollary}

\theoremstyle{plain}

\theoremstyle{definition}

\newtheorem{remark}[theorem]{Remark}

\makeatletter
 \@addtoreset{equation}{section}
\makeatother
\def\theequation{\arabic{section}.\arabic{equation}}

\allowdisplaybreaks[4]

\begin{document}
\title[Uniqueness and nonuniqueness of singular solutions]{Uniqueness and nonuniqueness of singular solutions for supercritical elliptic equations in two dimensions}

\author{Kenta Kumagai}
\thanks{The ORCiD iD of the author is 0000-0001-6907-6765.}
\thanks{The author was supported by JSPS KAKENHI Grant Number 26KJ0083.}
\address{Graduate School of Mathematical Sciences, The University of Tokyo,
 3-8-1 Komaba, Meguro-ku, Tokyo 153-8914, Japan
}          
\email{kumagai-kenta@g.ecc.u-tokyo.ac.jp}               
\date{}                                                            
  \keywords{Semilinear elliptic equations, singular
solutions, uniqueness and nonuniqueness, Trudinger--Moser
supercriticality, bifurcation diagrams}                                   
  \subjclass{35J61, 35A02, 35B32, 35B40.}

\begin{abstract}
In this paper, we address an open question concerning the uniqueness and multiplicity of radial singular solutions to semilinear elliptic equations in two dimensions. 
We show that both uniqueness and infinite multiplicity
can occur in the Trudinger--Moser supercritical regime, depending on the nonlinearity. More precisely, we establish the uniqueness result 
for a general class of nonlinearities that includes typical supercritical
nonlinearities. On the other hand, by slightly relaxing the assumptions defining
this class, we construct nonlinearities admitting a one-parameter family of radial singular solutions. This shows that the class is nearly optimal for uniqueness. Our results reveal a sharp contrast with the
higher-dimensional case, where the uniqueness of radial
singular solutions is determined solely by Sobolev supercriticality.

Based on these results, we establish both convergence
and non-convergence of bifurcation curves for the Gelfand
problem in the unit disk in the supercritical regime.
The non-convergence phenomenon also stands in contrast
to the classical bifurcation picture in higher dimensions.
\end{abstract}
\maketitle

\section{Introduction}\label{Section:intro}
Radial singular solutions
$U\in C^2(B_{r_0}\setminus\{0\})$ to
\begin{equation}\label{eqf}
-\Delta U=f(U)
\quad \text{in } B_{r_0}\setminus\{0\}\subset\R^N,
\qquad \lim_{|x|\to0} U(x)=\infty
\end{equation}
are fundamental objects in the qualitative theory of semilinear elliptic equations. They have played an important role in the analysis of various elliptic
and parabolic problems, notably the classical Gelfand problem (see, e.g., \cite{JL, Br, Nisack, MatanoMerle,SoupletWeissler}).

One of the central questions concerns the existence and
multiplicity of radial singular solutions. For $N\ge 3$, the Sobolev critical exponent plays a key role. Indeed, when $f(u)=(1+u)^p$, infinitely many radial singular solutions exist
for $1<p\le \frac{N+2}{N-2}$ (see \cite{Caffarelli,Nisack,Lions}). On the other hand, a unique radial singular solution exists 
for $p>\frac{N+2}{N-2}$ (see \cite{SZ}). 
These results have been extended by \cite{Mi2018, Mi2023,FI26} 
to more general nonlinearities satisfying
\begin{equation}\label{asf0}
f\in C^2(u_0,\infty),\quad
f>0,\quad f'>0,\quad  F(u):=\int_{u}^{\infty}\frac{dt}{f(t)}<\infty \quad\text{on }(u_0,\infty) \quad \text{with some $u_0>0$;}
\end{equation}
\begin{equation}\label{asf1}
\lim_{s\to\infty}H[f](s)=\frac{1}{q}\in(0,\infty), \quad \text{where $H[f](u):=\frac{f(u) f''(u)}{(f'(u))^{2}}$.}
\end{equation}
The exponent $q$ measures the growth rate of power-type nonlinearities. Indeed, $q=p/(p-1)$ for $f(u)=(1+u)^p$ with $p>1$.
In contrast, $q=1$ for exponential and super-exponential nonlinearities such as $f=e^u$, $f=e^{u^p}$ with $p>1$ and $f=e^{e^u}$. This means that $q$ does not distinguish between different growth rates of super-exponential nonlinearities.
In addition, we have $f'F\to q$ as $u\to \infty$ under \eqref{asf0} and \eqref{asf1}
(see \cite[Lemma 2.1]{Mi2023}).

Within this framework, Fujishima--Ioku \cite{FI26} 
established the infinite 
multiplicity result in the subcritical regime 
$(N+2)/4<q<N/2$. Miyamoto \cite{Mi2018} and
Miyamoto--Naito
\cite{Mi2023} proved the uniqueness result
in the supercritical regime $q<(N+2)/4$.
The key mechanism underlying the transition from infinite multiplicity to uniqueness is the change in sign of the damping coefficient in the associated Emden--Fowler-type equations
(see Subsection \ref{sec:mechanism}).

These results in higher dimensions
naturally raise the following question in two dimensions.
\begin{quote}
\noindent\textbf{Question.}
Does Trudinger--Moser criticality distinguish between uniqueness and infinite multiplicity of radial singular
solutions in two dimensions?
\end{quote}
Questions of this type have been raised as open problems in several papers (see, e.g., \cite{kuma2025,HM26,kikuchi-kumagai}).
However, for super-exponential nonlinearities in two dimensions, even the construction of radial singular solutions had long been limited to specific nonlinearities \cite{IRT, Gh, Fruf, IKNW}.
Recently, the following two general frameworks have been developed.
\begin{enumerate}[label=(F\arabic*),ref=F\arabic*]
\item\label{asF1} 
$g:=\log f$ satisfies $g\in C^4(u_0,\infty)$, $g$, $g'>0$ in $(u_0,\infty)$, 
\begin{equation}\label{asF1-1}
\int_{u_0}^{\infty}\frac{\,du}{g(u)}<\infty,\quad   \lim_{u\to\infty} H(u)= \frac{1}{B}\in (0,\infty),
\end{equation}
\[
\text{(H1)}\quad |H'(u)|\le C(g'/g)(u),\qquad
\text{(H2)}\quad |H''(u)|\le C(g'/g)^2(u)
\]
with some $C>0$ and $u_0>0$, where $H(u):=H[g](u)$ is as in \eqref{asf1}.
\item\label{asF2} $f$ satisfies \eqref{asf0} and 
\begin{equation*}
\lim_{u\to\infty} f'(u)F(u)=1,\quad B:=\lim_{u\to\infty} B_{2}[f](u)\in (0,\infty),
\end{equation*}
where 
\begin{equation*}
\frac{1}{B_1[f](u)}=(-\log F)(1-f'F), \quad \frac{1}{B_2[f](u)}=\frac{(1-f'F)'}{(-1/\log F)'}=f'F(-\log F)^2\left(\frac{ff''F}{f'}-1\right).
\end{equation*}
\end{enumerate}
These two frameworks measure the growth rate of super-exponential
nonlinearities in terms of different quantities.
The former uses the asymptotics of $H[g]$. The latter uses the finer asymptotics of $f'F-1$ through the l'H\^opital-type quantity $B_2$. By Lemma \ref{u:lem:hierarchy}, we have $B\ge 1$ under \eqref{asF1-1} and 
\begin{equation*}
\text{\eqref{asF1}}
\subset \text{\eqref{asF2}}
\subset \text{\eqref{asF1-1}}
\end{equation*}
with the same value of $B$. 
In addition, typical super-exponential nonlinearities satisfying \eqref{asF1} include
\begin{equation}\label{modelex}
f(u)=e^{u^p}\quad \left(B=\frac{p}{p-1},\ p>1\right),
\qquad f(u)=e^{e^u},\quad f(u)=e^{e^{e^u}}\quad (B=1).
\end{equation}
See Appendix \ref{apena} for further examples.

Kikuchi--Kumagai \cite{kikuchi-kumagai} constructed a radial singular solution with its asymptotic expansion under \eqref{asF1} and
\begin{equation}\label{astec}
g\in C^5(u_0,\infty), \qquad  |H^{(3)}(u)|\le C|(\frac{g'}{g})(u)|^3 \quad \text{for $u>u_0$ with some $C>0$.}
\end{equation}
Under \eqref{asF2},
Fujishima--Ioku--Ruf--Terraneo \cite{FIRT,FIRT26} constructed a radial singular solution $U_{\infty}$ satisfying
\begin{equation}\label{FIRTprofile}
U_{\infty}(r)=\Tilde{u}(r)+O(f(\Tilde{u})F(\Tilde{u})R(r)) \quad \text{as $r\to 0$, with } \Tilde{u}=F^{-1}(\frac{B}{4}r^2(1-2\log r)),  
\end{equation}
where $R$ is the remainder defined in \eqref{defR}. We note that $R\to 0$ as $r\to 0$.

The aim of this paper is to address the open problem of uniqueness
and multiplicity of radial singular solutions for super-exponential
nonlinearities in two dimensions. 
To the best of the author's knowledge, neither uniqueness
nor infinite multiplicity has been established even for
a single super-exponential nonlinearity in two dimensions. 
A major difficulty arises from the degeneracy of the damping structure underlying the results in higher dimensions (see Subsection \ref{sec:mechanism}).

In this paper, we show that the degeneracy leads to the coexistence of uniqueness and infinite multiplicity of radial singular solutions
in the supercritical regime. More precisely, we show that, for every fixed $B\in [1,2)$, both uniqueness and infinite multiplicity of radial singular solutions can occur, depending on the nonlinearity. Thus, we give a negative answer to the above question.
\begin{theorem}\label{mainthm-1}
Let $N=2$. Then, the following are satisfied.
\begin{enumerate}
    \item   \textbf{\upshape Uniqueness.}
    Assume \eqref{asF1} with $B\in [1,2)$. Then, there exists a unique radial singular solution $U\in C^{2}(0,r_0]$ to \eqref{eqf} for some $r_0>0$. In particular, $U=U_{\infty}$, where $U_{\infty}$ is as in \eqref{FIRTprofile}.
Moreover, 
\begin{equation}\label{maineq-1}
g(U(r))=-2\log r+l(-2\log r)+O\left(\frac{\log(-\log r)}{\sqrt{-\log r}}\right) \quad \text{as $r\to 0$},
\end{equation}
where 
\begin{equation}\label{deflY}
l(\rho):=\log\left(\frac{4G(\rho)Y'(\rho)}{\rho}\right),\quad G(\rho)=H(Y(\rho)),\quad Y(\rho)=g^{-1}(\rho).
\end{equation}
\item \textbf{\upshape Infinite multiplicity.}
For any $B\in [1,\infty)$, there exists a nonlinearity $f$ 
such that \eqref{eqf} admits a one-parameter family of pairwise distinct radial singular solutions $\{U_c\}_{c\in (-1, 1)} \subset C^{2}(0,r_0]$ for some $r_0>0$. Furthermore, the following properties are satisfied:
\begin{enumerate}
    \item The nonlinearity
    $f$ satisfies \eqref{asF2} and \eqref{asF1} except for (H2) with the prescribed value of $B$. In addition, 
\begin{equation}
\lim_{u\to\infty}\frac{H'(u)}{g'(u)/g(u)}=0,\qquad
\liminf_{u\to\infty}
\frac{H''(u)}{(g'(u)/g(u))^2}
=-\infty,\qquad
\limsup_{u\to\infty}
\frac{H''(u)}{(g'(u)/g(u))^2}
=\infty.
\end{equation}
\item Every
$U_c\in C^{2}(0,r_0]$ satisfies
\begin{equation}
U_c=\Tilde{u}(r)+O(f(\Tilde{u})F(\Tilde{u})R(r)) \quad \text{as $r\to 0$,}
\end{equation}
where $\Tilde{u}$ is as in \eqref{FIRTprofile} and $R$ is defined
in Theorem \ref{FIRTthm}. Moreover, $U_{c_1}$ and $U_{c_2}$ intersect infinitely many times near $r=0$ whenever $c_1\neq c_2$.
\end{enumerate}
\end{enumerate}
\end{theorem}
\begin{remark}
\begin{enumerate}
    \item In \eqref{maineq-1} of Theorem \ref{mainthm-1}, we give the same leading-order
    asymptotic expansion for $g(U)$ as in Kikuchi--Kumagai \cite{kikuchi-kumagai} without assuming \eqref{astec}. The asymptotic expansion for $U_\infty$ also holds in the regime $B\in [2,\infty)$ (see Theorem \ref{asythm}).
\item As noted above, standard supercritical nonlinearities such as those
in \eqref{modelex} satisfy \eqref{asF1}.
Thus, Theorem \ref{mainthm-1} (i) suggests that uniqueness is the typical behavior in the supercritical regime.
\item Theorem \ref{mainthm-1} (ii) also establishes infinite multiplicity for particular nonlinearities in the subcritical regime $B>2$.
We believe that infinite multiplicity holds for a wider class
of nonlinearities in this regime.
\end{enumerate}
\end{remark}
When $N\ge 3$, the uniqueness and infinite multiplicity of radial singular solutions are governed solely by the limit of $H[f]$ in the subcritical and supercritical regimes. 
In contrast, our results reveal that uniqueness and infinite multiplicity are governed not only by 
the limit of $H[g]$ but also by its finer asymptotic properties involving derivatives up to second order. Indeed, 
the bounds (H1) and (H2) in \eqref{asF1} ensure uniqueness in the supercritical regime. Moreover, large oscillations of $H''$ can lead to infinite multiplicity even when all the other assumptions
in \eqref{asF1} are satisfied and the bound on $H'$ is strengthened. In this sense, \eqref{asF1} is a nearly optimal condition for uniqueness in the supercritical regime.

The coexistence of uniqueness and infinite multiplicity of radial singular solutions suggests a striking possibility for the Gelfand problem: bifurcation curves may oscillate without converging even in the supercritical regime. Motivated by this observation, we investigate the bifurcation structure in the next subsection.

\subsection{Convergence and non-convergence of  bifurcation curves}
We consider the bifurcation structure of the following Gelfand problem
\begin{equation}\label{gelfand}
-\Delta u=\lambda f(u) \quad \text{in $B_{1}$,} \quad u>0 \quad \text{in $B_1$,} 
\quad u=0 \quad \text{on $\partial B_1$}, 
\end{equation}
where $N\ge 2$, $B_1\subset \R^N$ is the unit ball and $\lambda>0$.
In this subsection, we assume that $f$ satisfies
\begin{equation}\label{asf2}
f\in C^{1}[0,\infty) \quad \text{and} \quad f>0\quad  \text{in $[0,\infty)$.} 
\end{equation}
It is known by \cite{korman, Gidas} that any classical solution to \eqref{gelfand}
is radially symmetric, and the set of solutions is parametrized by $\{(\lambda(\alpha), u(r,\alpha)); \alpha>0\}$ with $\alpha:=\lVert u\rVert_{L^{\infty}}=u(0)$. Moreover, this curve (called the bifurcation curve) is an unbounded $C^1$ curve
emanating from $(0,0)$. 

In the supercritical regime $q<(N+2)/4$ with $3\le N\le 9$, 
Miyamoto \cite{Mi2018} and Miyamoto--Naito \cite{Mi2023} showed the following properties under \eqref{asf0} and \eqref{asf1}:
\begin{enumerate}
    \item There exists a radial singular solution $(\lambda_{*}, U_{*})$ \footnote{We call $(\lambda_*,U_*)$ a radial singular solution
of \eqref{gelfand} if $\lambda_*>0$, $U_*\in C^2(0,1]$,
$U_*$ satisfies \eqref{gelfand} with $\lambda=\lambda_*$ in
$B_1\setminus\{0\}$, and $U_*(r)\to\infty$ as $r\to0$.} such that the bifurcation curve oscillates around $\lambda=\lambda_{*}$ infinitely many times.
    \item The radial singular solution $(\lambda_{*}, U_{*})$ is unique. Moreover, the bifurcation curve converges to the singular solution.
\end{enumerate}
In particular, $\lambda_{*}$ is the unique value for which \eqref{gelfand} admits a sequence of solutions with unbounded $L^{\infty}$-norms.

In the supercritical regime with $N=2$, we also obtain
the following oscillation result. 
\begin{theorem}\label{mainthm-2}
Let $N=2$ and assume that $f$ satisfies \eqref{asf2} and \eqref{asF2} with $B\in [1,2)$. Then, the following hold. 
\begin{enumerate}
    \item[(i)]
There exists $\lambda_0>0$ such that \eqref{gelfand} admits a unique solution for all fixed $0<\lambda<\lambda_0$.
    \item[(ii)] Equation \eqref{gelfand} admits a singular solution $(\lambda_{*},U_{*})$ such that the bifurcation curve oscillates around $\lambda=\lambda_{*}$ infinitely many times.
\end{enumerate}
\end{theorem}
\begin{remark}
\begin{enumerate}
    \item The uniqueness result in Theorem \ref{mainthm-2} (i) was established
by the present author \cite{kuma2025} under the weaker supercritical condition
\begin{equation}\label{supercritical}
I_{\infty}:=\limsup_{u\to \infty} \left(\frac{I_f(u)\log I_f(u)}{f(u)}\right)'<\frac{1}{2}\qquad\text{where } I_f(u)=\int_{0}^{u}f(s)\,ds.
\end{equation}
Indeed, under \eqref{asF1-1}, we have $I_{\infty}=1-1/B$
(see Lemma \ref{u:lem:hierarchy}).
The author also proved that the bifurcation curve has infinitely
many turning points under the additional analyticity assumption on $f$.
\item Naimen \cite{Naimen1-1, Naimen1-2, Naimen2-1, Naimen2-2} proved that the bifurcation
curve oscillates around $\lambda=\lambda_*$ infinitely many times by a detailed concentration analysis.
His result requires the existence of a singular solution
$(\lambda_*,U_*)$ with suitable asymptotics as well as
\eqref{asF1-1} and additional assumptions on $f$
(see (H1) and (H2) in \cite{Naimen2-2}).
Kikuchi--Kumagai \cite{kikuchi-kumagai} obtained the oscillation result
under \eqref{asf2}, \eqref{asF1} and \eqref{astec}.
Theorem \ref{mainthm-2} (ii) extends the latter result to
the broader framework \eqref{asF2}.
\item Theorem \ref{mainthm-2} cannot be extended in general to the subcritical and critical regime. Indeed, when $f(u)=e^{u^p}$ with $1\le p\le 2$,
it is known by \cite{JL, Atkinson} that the bifurcation curve  satisfies $\lambda(\alpha)\to 0$
as $\alpha\to\infty$.
\end{enumerate}
\end{remark}
Despite these results on the oscillation of the bifurcation curve,
its convergence to a singular solution has remained an open problem
(see \cite[p.~11-12]{Naimen1-2} and \cite{kuma2025}). 
The following theorem shows that both convergence and non-convergence
can occur in the supercritical regime.
\begin{theorem}\label{mainthm-3}
Assume that $N=2$. Then, we obtain the following.
\begin{enumerate}
    \item \textbf{\upshape Convergence.}
    Suppose that $f$ satisfies  \eqref{asf2} and
    \eqref{asF1} with $B<2$. Then, \eqref{gelfand} admits the unique radial  singular solution $(\lambda_{*}, U_{*})\in (0,\infty)\times C^{2}(0,1]$ such that
\begin{equation*}
\lambda(\alpha)\to \lambda_{*},\quad\text{and}\quad u(r,\alpha)\to U_{*}(r) \quad \text{in $C^{2}_{\loc}(0,1]$} \quad \text{as $\alpha\to\infty$}.
\end{equation*}
In particular, $\lambda_{*}$ is the unique value for which
the equation admits a sequence of solutions with unbounded
$L^\infty$-norms.
\item \textbf{\upshape Non-convergence.}
For any $B\in [1,2)$, there exists $f$ satisfying \eqref{asf2} and
all properties of Theorem \ref{mainthm-1} (ii) 
such that the bifurcation curve of \eqref{gelfand}
oscillates infinitely many times between two levels $0<\lambda_{-}<\lambda_{+}<\infty$, where
$$
\lambda_{-}:=\liminf_{\alpha\to\infty} \lambda(\alpha),\quad \lambda_{+}:=\limsup_{\alpha\to \infty}\lambda(\alpha).
$$
In particular, \eqref{gelfand} admits a sequence of solutions with unbounded $L^\infty$-norms
for any fixed $\lambda\in (\lambda_{-},\lambda_{+})$.
In addition, for any fixed $\lambda\in [\lambda_{-},\lambda_{+}]$, there exists a radial singular solution $U\in C^{2}(0,1]$. 
\end{enumerate}
\end{theorem}
Naimen \cite[Theorem 2.1 and Corollary 2.4]{Naimen2-2} showed that,
under (H1) and (H2) in \cite{Naimen2-2}, the profiles of $u(r,\alpha)$
exhibit infinitely many oscillations near $r=0$ as $\alpha\to\infty$,
with oscillation amplitudes tending to zero in a suitable normalization.
Here, we point out that for $B\in(1,2)$, the nonlinearity constructed
in Theorem \ref{mainthm-3} (ii) satisfies (H1) and (H2) in
\cite{Naimen2-2} (see Remark \ref{rem:Naimen}).
Therefore, our results reveal that the vanishing of the oscillation
amplitudes of the solution profiles does not necessarily imply
that of the bifurcation curve.

\subsection{Mechanism  underlying coexistence of uniqueness and infinite multiplicity}\label{sec:mechanism}
In the case $N\ge 3$, the mechanism underlying the uniqueness and
infinite multiplicity of radial singular solutions can be understood
through a variant of the Emden--Fowler transformation used in \cite{Mi2023}.
For a nonlinearity $f$ satisfying \eqref{asf0} and \eqref{asf1}
and a radial singular solution $U\in C^2(0,r_{0}]$ to \eqref{eqf} with some $r_0>0$, we set
$y(\rho)=-\log F(U(r))-\rho$ with $\rho=-2\log r$.
Then, $y\in C^2[\rho_0,\infty)$ satisfies
\begin{equation*}
y''-\frac{N-2}{2}y'+\frac14e^y-\frac{N-2}{2}
+(f'(U)F(U)-1)(1+y')^2=0 \quad \text{in $(\rho_{0},\infty)$,}\quad \text{where $\rho_0=-2\log r_0$.} 
\end{equation*}
Since $f'F\to q$ as $u\to\infty$, the limiting equation as $\rho\to\infty$ is
\begin{equation}\label{eq:limiting-EF}
y''-\frac{N+2-4q}{2}y'+(q-1)(y')^2
+\frac14e^y-\frac{N-2q}{2}=0.
\end{equation}
When $q<N/2$, equation \eqref{eq:limiting-EF} admits an equilibrium
$y=\log(2(N-2q))$, whose dynamical stability changes at $q=(N+2)/4$
due to the change in sign of the damping coefficient. In contrast, in our case $N=2$ and $q=1$, \eqref{eq:limiting-EF} reduces to
$y''+\frac14e^y=0$. Thus, not only does the damping term disappear,
but the limiting equation also loses its equilibrium.
This degenerate limiting equation fails to capture
the mechanisms governing uniqueness and infinite multiplicity
in two dimensions.

To identify these mechanisms, we introduce two transformations
leading to more refined asymptotic model equations.
We first consider the normalized difference between an arbitrary
radial singular solution $U$ and the singular solution $U_\infty$
constructed in \cite{FIRT26}:
\[
S(x):=\frac{U(r)-U_\infty(r)}{\rho Y'(\rho)},
\qquad x=\log\rho,\quad \rho=-2\log r.
\]
In the negative region away from $S=0$, the transformed equation formally approaches the following model equation as $x\to\infty$:
\[
S_{xx}-(\frac{2}{B}-1)S_x
-\frac{1}{B}(1-\frac{1}{B})S=\frac{1}{B}.
\]
Remarkably, this model equation revives the sign-changing
damping structure with the critical threshold $B=2$.
Exploiting this structure, we show that $S\to0$ as $x\to\infty$
in the supercritical regime, even without assuming (H2)
(see Theorem \ref{u:prop:unified-profile}).

However, this common asymptotic behavior does not guarantee
the uniqueness of singular solutions in two dimensions (see Theorem \ref{mainthm-1} (ii)). We therefore introduce a second transformation to examine the deviation of $g(U)$ from its  asymptotic profile:
\[
w(t):=g(U(r))-\rho-l(\rho),\qquad t=2\sqrt{\rho}.
\]
Then, we obtain an equation of the form
\[
w_{tt}-\frac{1+4G(\rho)}{t}w_t
+G(\rho)(e^w-1)=\mathcal F(t,w,w_t),
\]
where the perturbation term $\mathcal F$ is defined in Section 3.
Unlike in the first model equation, the damping coefficient
is always negative and tends to zero as $t\to\infty$ (since $G\to 1/B$). Thus, the competition between the vanishing negative damping and the perturbation term $\mathcal F$
plays a crucial role. Under \eqref{asF1}, particularly (H2), we can control the perturbation and upgrade the asymptotic estimates \eqref{u:common:start}, which are
derived from $S\to0$, to the refined estimate
\eqref{u:w-virial-final} (see Lemma \ref{u:lem:virial}).
This refined estimate enables us to establish the uniqueness of
radial singular solutions.

Conversely, to realize infinite multiplicity, we induce suitable
oscillations in the perturbation term.
For this purpose, we introduce a variable $v$ through a variant
of the above Emden--Fowler-type transformation, which measures
the deviation of $U$ from the asymptotic profile
$\widetilde u$ in \eqref{FIRTprofile}.
The resulting equation takes a similar form:
\[
v_{tt}-\frac{1+4/B}{t}v_t
+\frac1B(e^v-1+D_0(t))=\mathcal R_0(t,v,v_t),
\]
where $D_0$ and $\mathcal R_0$ are defined in Section 6.
Our approach is to prescribe the perturbation term $D_0$ and reconstruct $f$ from it. The key point is to choose $D_0$ through an oscillatory
profile with carefully chosen amplitude and phase. As a consequence, a stable direction emerges in the linearized model equation despite the presence of an anti-damping term.
This stable direction enables us to construct
a one-parameter family of singular solutions.

This paper is organized as follows. In Section 2, we establish
asymptotic properties of $Y$, $G$ and $l$ and clarify the relationships
among the assumptions on $f$. In Section 3, we establish refined
asymptotic estimates using the second transformation and obtain
the asymptotic expansion of $U_\infty$. In Section 4, we show that
$S\to0$ using the first transformation. In Sections 5 and 6, we prove
Theorem \ref{mainthm-1} (i) and (ii), respectively. In Section 7,
we prove Theorems \ref{mainthm-2} and \ref{mainthm-3}.

\section{Preliminaries}
Throughout the rest of the paper, we fix $N=2$. In Sections 2, 3 and 4, $C$ denotes a positive constant depending only on $f$, whose value may change from line to line unless otherwise stated. We write $a\simeq b$ if $C^{-1}b\le a\le Cb$ for some $C\ge1$.

We first define the following class. For any $\sigma\in \R$,
we say that $h\in\mathrm{RV}_\sigma$ if
$h\in C(u_0,\infty)$ for some $u_0>0$, it
satisfies $h>0$ and
\[
\lim_{t\to\infty}\frac{h(\lambda t)}{h(t)}
=\lambda^\sigma
\qquad\text{for every }\lambda>0.
\]
We also introduce the following class of nonlinearities:
\begin{equation}\label{asHweak}
 g\in C^3(u_0,\infty),\quad g,g'>0\quad\text{in $(u_0,\infty)$},\qquad
 \lim_{u\to\infty}\frac{H'(u)}{(g'/g)(u)}=0
\end{equation}
with some $u_0>0$.
In the following lemma, we establish the fundamental properties of $Y$, $G$ and $l$.
\begin{lemma}\label{u:lem:G}
Assume either \eqref{asF1} or both \eqref{asF1-1} and \eqref{asHweak}.
Let $Y$, $G$ and $l$ be as in \eqref{deflY}. Then, we have
$Y\in C^3(\rho_*,\infty)$ and
$G,l\in C^1(\rho_*,\infty)$ for some $\rho_*>0$. Moreover,
we obtain the following:
\begin{enumerate}
    \item We have
    \begin{equation}\label{u:Y-ident}
Y'=\frac1{g'(Y)}>0,\qquad
\frac{Y''}{Y'}=-\frac{G(\rho)}\rho
\qquad\text{for all sufficiently large $\rho$},
\end{equation}
\begin{equation}\label{u:Y-ident-2}
\log Y'(\rho)=-(\frac{1}{B}+o(1))\log\rho
\qquad \text{as $\rho\to\infty$.}
\end{equation}
Moreover, as $\rho\to\infty$,
\begin{equation}\label{u:G-bounds}
G=\frac{1+o(1)}{B},\quad G'=o(\rho^{-1}),\quad
l=O(\log\rho),\quad l'=O(\rho^{-1}).
\end{equation}
    \item There exists $\rho_{0}>0$ such that
\begin{equation}\label{u:Y-shift}
\log\frac{Y'(\rho+h)}{Y'(\rho)}
=-\int_\rho^{\rho+h}\frac{G(\sigma)}\sigma\,d\sigma,
\quad
\left|\log\frac{Y'(\rho+h)}{Y'(\rho)}\right|
+|G(\rho+h)-G(\rho)|\le C\frac{|h|}\rho
\end{equation}
for any $\rho>\rho_0$ and $|h|<\frac{\rho}{2}$.
In particular, for each fixed $M>0$, there exist
$\rho_M,C>0$ depending only on $M$ and $f$ such that
\begin{equation}\label{u:Y-local}
|\frac{Y'(\rho+h)}{Y'(\rho)}-1|\le C \frac{\log\rho}{\rho},\qquad
|G(\rho+h)-G(\rho)|\le C\frac{\log\rho}{\rho}
\quad \text{for any $\rho>\rho_M$ and $|h|\le M\log\rho$.}
\end{equation}
\item We have
$Y'\in \mathrm{RV}_{-1/B}$. When $B<2$,
for any
$0<\delta<\frac{1}{B}-\frac{1}{2}$, there exist
$\rho_{\delta},C_1,C_2>0$ depending only on $f$ and $\delta$ such that
\begin{equation}\label{u:eq:H1-Yprime}
C_1\rho^{-\frac{1}{B}-\delta}\le Y'(\rho)
\le C_2\rho^{-\frac{1}{B}+\delta}
\quad \text{for any $\rho>\rho_{\delta}$},
\qquad
\int_{\rho_\delta}^\infty Y'(\rho)^2\,d\rho<\infty.
\end{equation}
\item We have
\begin{equation}\label{u:Y-regimes}
\begin{cases}
\displaystyle\lim_{\rho\to\infty}
\dfrac{Y(\rho)}{\rho Y'(\rho)}=\dfrac1{1-\frac1B},
\quad Y\in \mathrm{RV}_{1-\frac1B},
\quad \displaystyle\lim_{u\to\infty}
\dfrac{ug'(u)}{g(u)}=\dfrac1{1-\frac1B},
&B>1,\\[6pt]
\displaystyle\lim_{\rho\to\infty}
\dfrac{Y(\rho)}{\rho Y'(\rho)}=\infty,
\quad Y\in \mathrm{RV}_0,\quad \rho Y'(\rho)\in \mathrm{RV}_0,
&B=1.
\end{cases}
\end{equation}
\item If, in addition, \eqref{asF1} holds, then
$Y\in C^4(\rho_*,\infty)$ and $G,l\in C^2(\rho_*,\infty)$.
Moreover,
\begin{equation}\label{u:G-bounds-2}
G''=O(\rho^{-2}),\qquad l''=O(\rho^{-2})
\quad \text{as $\rho\to\infty$.}
\end{equation}
\end{enumerate}
\end{lemma}
\begin{remark}
In Lemma \ref{u:lem:hierarchy}, we prove that \eqref{asHweak} and \eqref{asF1-1} hold if \eqref{asF1} holds.
\end{remark}
\begin{proof}
We first prove (i) and (v) except for \eqref{u:Y-ident-2}.
Since $g\in C^3$, $g,g'>0$ and $\int_{u_0}^{\infty}dv/g<\infty$,
we have $Y\in C^3(\rho_*,\infty)$ for some $\rho_*>0$. Since $H\in C^1$ and $H\to 1/B>0$, we also have $G,l\in C^1(\rho_*,\infty)$ by increasing $\rho_*$ if necessary.
In addition, since
$g(Y(\rho))=\rho$, we have
\[
Y'=\frac{1}{g'(Y)}>0 \quad \text{and} \quad
\frac{Y''}{Y'}=-\frac{g''(Y)}{g'(Y)^2}=-\frac{G(\rho)}\rho.
\]
Moreover, by the definition of $G$, we have $G\to 1/B$ as $\rho\to\infty$.

Suppose first that \eqref{asF1} holds. Since $g\in C^4$ and $H\in C^2$, we have $Y\in C^4(\rho_*,\infty)$ and $G,l\in C^2(\rho_*,\infty)$. Moreover, it follows from (H1) and (H2) that
\[
G'=H'(Y)Y'=O(\rho^{-1}),\quad
G''=H''(Y)(Y')^2+H'(Y)Y''=O(\rho^{-2})\quad \text{as $\rho\to\infty$}.
\]
Consequently, we obtain
\[
l''=\frac{G''}G-\left(\frac{G'}G\right)^2
-\frac{G'}\rho+\frac{1+G}{\rho^2}=O(\rho^{-2})\quad \text{as $\rho\to\infty$}.
\]
This completes the proof of (v).
In addition, for every $h>0$, we obtain
\[
G((1+h)\rho)-G(\rho)
=h\rho G'(\rho)
+\int_\rho^{(1+h)\rho}
((1+h)\rho-s)G''(s)\,ds.
\]
By using $G''=O(\rho^{-2})$ as $\rho\to\infty$, we obtain
\[
\limsup_{\rho\to\infty}|\rho G'(\rho)|
\le
\limsup_{\rho\to\infty}\frac{|G((1+h)\rho)-G(\rho)|}{h}
+\frac{Ch}{2}.
\]
By letting $h\downarrow0$, we obtain $\rho G'(\rho)=o(1)$ as $\rho\to\infty$.

Suppose next that \eqref{asF1-1} and \eqref{asHweak} hold. Then, we have
\[
\rho G'(\rho)=\frac{H'(Y(\rho))}{(g'/g)(Y(\rho))}
\to0\quad \text{as $\rho\to\infty$.}
\]
Thus, whether we assume \eqref{asF1} or both
\eqref{asF1-1} and \eqref{asHweak}, we have $G'=o(\rho^{-1})$ as $\rho\to\infty$. Consequently,
\[
l'=\frac{G'}G-\frac{1+G}{\rho}=O(\rho^{-1})\quad \text{as $\rho\to\infty$}.
\]
In particular, we have $l=O(\log\rho)$.
Thus, we complete the proof of (i) except for \eqref{u:Y-ident-2}.

In the following, we prove the remaining assertions by using only \eqref{u:Y-ident} and \eqref{u:G-bounds}. We start by proving (ii).
Recall that $(\log Y')'=-G/\rho$. This implies the identity in
\eqref{u:Y-shift}. Moreover, by \eqref{u:G-bounds}, we obtain
$$
|G(\sigma)/\sigma|+|G'(\sigma)|\le C/\rho
\quad \text{on $[\rho/2,3\rho/2]$}
$$
for any $\rho>\rho_0$ with some $\rho_0>0$ depending only on $f$.
The inequality in \eqref{u:Y-shift} follows from this estimate
and the mean value theorem.
The estimate \eqref{u:Y-local} directly follows from
\eqref{u:Y-shift}.

We then prove (iii) and \eqref{u:Y-ident-2}.
Since $G\to 1/B$ as $\rho\to\infty$, for every $c>0$ we have
\[
\log\frac{Y'(c\rho)}{Y'(\rho)}
=-\int_\rho^{c\rho}\frac{G(s)}s\,ds
\to-\frac{1}{B}\log c,
\]
which means that $Y'\in\mathrm{RV}_{-1/B}$.
For any $\delta>0$, we choose $\rho_1$ sufficiently large
so that $|G-\frac{1}{B}|\le\delta$ on $[\rho_1,\infty)$.
Then, for all $\rho\ge\rho_1$,
\[
\left|\log\frac{Y'(\rho)}{Y'(\rho_1)}
+\frac{1}{B}\log\frac{\rho}{\rho_1}\right|
\le\int_{\rho_1}^\rho\frac{|G(s)-\frac{1}{B}|}{s}\,ds
\le\delta\log\frac{\rho}{\rho_1}.
\]
Since $\delta>0$ is arbitrary, we obtain
\eqref{u:Y-ident-2}.
As a result, we have \eqref{u:eq:H1-Yprime}.

Finally, we prove (iv). Recall that
\[
(\rho Y')'=Y'+\rho Y''=(1-G)Y'.
\]
Then, for any $\delta>0$, there exists $\rho_1>0$ such that
\begin{align*}
\left|\rho Y'(\rho)-\rho_1Y'(\rho_1)
-(1-\frac{1}{B})(Y(\rho)-Y(\rho_1))\right|
 \le\int_{\rho_1}^\rho|G(s)-\frac{1}{B}|Y'(s)\,ds
\le \delta(Y(\rho)-Y(\rho_1))
\end{align*}
for any $\rho_1<\rho$. Hence, we obtain
\[
\lim_{\rho\to\infty}\frac{\rho Y'(\rho)}{Y(\rho)}
=1-\frac{1}{B}, \qquad
\log\frac{Y(c\rho)}{Y(\rho)}
=\int_\rho^{c\rho}\frac{sY'(s)}{Y(s)}\frac{ds}{s}
\to(1-\frac{1}{B})\log c,\quad \text{for any $c>0$.}
\]
Thus, we have $Y\in\mathrm{RV}_{1-\frac{1}{B}}$.
In the case $B=1$, we also have $\rho Y'(\rho)\in\mathrm{RV}_{0}$
from $Y'\in\mathrm{RV}_{-1}$.
Since
\[
\frac{ug'(u)}{g(u)}
=\frac{Y(\rho)}{\rho Y'(\rho)}
\quad\text{with $\rho=g(u)$},
\]
we get \eqref{u:Y-regimes}.
\end{proof}

Next, we introduce the following function:
\begin{equation}
T(\rho)=\int_0^\infty e^{-z}\frac{Y'(\rho+z)}{Y'(\rho)}\,dz.
\end{equation}
By Lemma \ref{u:lem:G}, $Y$ is nondecreasing and concave for all large $\rho$. Hence, we have $T(\rho)<\infty$ for all sufficiently large $\rho$.
We then obtain the following characterization.
\begin{lemma}\label{Tlem}
Assume \eqref{asF1-1} and \eqref{asHweak}. Then, $f$ satisfies \eqref{asf0}. Moreover,
\begin{equation}\label{Tidentity}
F(Y(\rho))=e^{-\rho}Y'(\rho)T(\rho), \quad f'(Y(\rho))F(Y(\rho))=T(\rho)
\end{equation}
for all sufficiently large $\rho$. Moreover, we have 
\begin{equation}\label{Texpansion}
    T(\rho)=1-\frac{G(\rho)}{\rho}+\frac{G(\rho)(G(\rho)+1)}{\rho^2}+o(\rho^{-2}) \quad \text{as $\rho\to\infty$.}
\end{equation}
\end{lemma}
\begin{proof}
By the definition of $F$, we obtain
\begin{equation}
F(Y(\rho))=\int_{Y(\rho)}^{\infty}e^{-g(s)}\,ds=\int_{\rho}^{\infty}e^{-t}Y'(t)\,dt=\int_{0}^{\infty}e^{-v-\rho}Y'(\rho+v)\,dv=e^{-\rho}Y'(\rho)T(\rho),
\end{equation}
where $t=g(s)$ and $v=t-\rho$. Hence, we obtain \eqref{asf0}. Since $f'(Y)=e^{g(Y)}g'(Y)=Y'^{-1}e^\rho$, we obtain \eqref{Tidentity}. 

Now, we show \eqref{Texpansion}. By Lemma \ref{u:lem:G}, we have $\vartheta(\rho)=\sup_{s\ge \rho}|sG'(s)|=o(1)$ as $\rho\to\infty$. Lemma \ref{u:lem:G} also yields
\begin{align*}
    \log \frac{Y'(\rho+z)}{Y'(\rho)}&=-\int_{0}^{z}\frac{G(\rho+v)}{\rho+v}\,dv=-\int_{0}^{z}(G(\rho)+O(\vartheta v/\rho))(\rho^{-1}-v\rho^{-2}+O(v^2\rho^{-3}))\,dv\\
    &=-\frac{G(\rho)z}{\rho}+\frac{G(\rho)z^2}{2\rho^2}+O(\vartheta(\rho)\frac{z^2}{\rho^2}+\frac{z^3}{\rho^3})
\end{align*}
uniformly for $z\in [0,4\log \rho]$ as $\rho\to\infty$. As a result, we obtain
\[
 \frac{Y'(\rho+z)}{Y'(\rho)}
 =1-\frac{G(\rho)}\rho z+\frac{G(\rho)(G(\rho)+1)}{2\rho^2}z^2
 +O\left(\vartheta(\rho)\frac{z^2}{\rho^2}
              +\frac{z^3}{\rho^3}\right) \quad \text{on $[0,4\log \rho]$}.
\]
Thus, it follows from the fact that $Y'>0$ and
$Y''<0$ (see Lemma \ref{u:lem:G}) that 
\begin{align*}
T(\rho)&=\int_{0}^{4\log \rho}e^{-z}\frac{Y'(\rho+z)}{Y'(\rho)}\,dz +\int_{4\log \rho}^{\infty}e^{-z}\frac{Y'(\rho+z)}{Y'(\rho)}\,dz\\
&=\int_{0}^{4\log \rho}e^{-z}(1-\frac{G(\rho)}{\rho}z+\frac{G(\rho)(G(\rho)+1)z^2}{2\rho^2}+O(\vartheta(\rho)\frac{z^2}{\rho^2}
              +\frac{z^3}{\rho^3}))\,dz +O(\rho^{-4})\\
&=1-\frac{G(\rho)}{\rho}+\frac{G(\rho)(G(\rho)+1)}{\rho^2}+o(\rho^{-2}).
\end{align*}
\end{proof}

\begin{lemma}\label{u:lem:hierarchy}
\begin{enumerate}
    \item If $f$ satisfies \eqref{asF1} with some $B>0$, then $g$ satisfies \eqref{asF1-1} and \eqref{asHweak}
with some $u_0>0$. Moreover, if $g$ satisfies \eqref{asF1-1} and \eqref{asHweak}, then $f$ satisfies \eqref{asF2} with the same $B$.
    \item If $f$ satisfies \eqref{asF2} with some $B>0$, then $g=\log f$ satisfies $g\in C^2(u_0,\infty)$, $g,g'\to\infty$ as $u\to\infty$
    and \eqref{asF1-1} with some $u_0>0$. 
Moreover,
\begin{equation}\label{o:eq:logF}
-\log F(u)=(1+o(1))g(u)\quad \text{as $u\to\infty$}.
\end{equation}    
In addition, for every $\delta\in(0,1)$ and $C_0\in\mathbb R$, there exists $\vartheta\in(0,1)$ such that
\begin{equation}\label{o:eq:shrink}
 g(\delta u+C_0)\le\vartheta g(u)\quad \text{for any $u $ sufficiently large}.
\end{equation}
\item Suppose that $g=\log f$ satisfies $g\in C^2(u_0,\infty)$, 
$g, g'>0$ in $(u_0,\infty)$ for some $u_0>0$ and 
\eqref{asF1-1}. Then, we have $B\ge 1$. If additionally \eqref{asf2} is imposed, then $I_{\infty}=1-1/B$, where $I_{\infty}$ is as in \eqref{supercritical}. 
\end{enumerate}
\end{lemma}
\begin{proof}
We first claim that if $g\in C^2(u_{0},\infty)$ satisfies
$g,g'>0$, $g\to\infty$ and $H[g]\to 1/B\in (0,\infty)$ as $u\to\infty$, then 
\begin{equation}\label{sec2cl-1}
g'=g^{1/B+o(1)} \quad \text{as $u\to\infty$}, \quad \lim_{u\to\infty}\frac{g(u)}{ug'(u)}
 =1-\frac1B, \quad B\ge 1.
\end{equation}
Indeed, since
\[
 \frac{(\log g')'(u)}{(\log g)'(u)}=H[g](u)\to 1/B \quad \text{as $u\to \infty$,}
\]
we obtain $g'=g^{1/B+o(1)}\to\infty$. 
In addition, since
\[
 \left(\frac{g}{g'}\right)'=1-H[g]\to1-\frac1B,
\]
we obtain
\[
 0\le\lim_{u\to\infty}\frac{g(u)}{ug'(u)}
 =1-\frac1B<1.
\]
Thus, we have $B\ge1$. Therefore, we obtain \eqref{sec2cl-1}.

\medskip
\noindent
\emph{Proof of (i).}
Under \eqref{asF1}, by Lemma \ref{u:lem:G}, we have
\[
 \frac{H'(u)}{(g'/g)(u)}=g(u)G'(g(u))\to0\quad \text{as $u\to\infty$}.
\]
Thus, \eqref{asF1-1} and \eqref{asHweak} hold. Now, assume \eqref{asF1-1} and \eqref{asHweak}.
Since $g\to\infty$ by \eqref{asF1-1}, the above argument yields $B\ge 1$. 
By Lemmata \ref{u:lem:G} and \ref{Tlem}, we obtain \eqref{asf0} and
\[
 -\log F(Y(\rho))=\rho-\log Y'(\rho)-\log T(\rho)=\rho+O(\log \rho) \quad \text{as $\rho\to\infty$.}
\]
Using $f''=f(g'^2+g'')$ and $g''/g'^2=G(\rho)\rho^{-1}$ at $u=Y(\rho)$,
we find
\begin{align*}
 \frac{f(Y(\rho))f''(Y(\rho))F(Y(\rho))}{f'(Y(\rho))}-1&=\frac{ff''}{f'^2}(Y)T(\rho)-1=\frac{g'^2(Y)+g''(Y)}{g'^2(Y)}T(\rho)-1\\
 &=\left(1+\frac{G(\rho)}\rho\right)T(\rho)-1=\frac{G(\rho)}{\rho^2}+o(\rho^{-2}) \quad \text{as $\rho\to\infty$}.
\end{align*}
In addition, we recall that $f'(Y(\rho))F(Y(\rho))=T(\rho)\to 1$ as $\rho\to\infty$.
Therefore, \eqref{asF2} follows from the fact that $G\to 1/B$.

\medskip\noindent
\emph{Proof of (ii).}
We set $h(u)=f(u)F(u)$ and $\varphi(u)=-\log F(u)$.
Then,
\[\varphi'(u)=\frac{1}{h(u)},\quad 
 h'(u)=f'(u)F(u)-1,\quad
 h(u)h''(u)=f'(u)F(u)
 \left(\frac{f(u)f''(u)F(u)}{f'(u)}-1\right).
\]
By l'H\^opital's rule, we get
$1/B_{1}[f]\to 1/B$. Thus, we have 
\begin{equation*}
\text{$h'(u)\to0$, \quad $\varphi h'\to-\frac1B$, \quad 
$\varphi^2(u)h(u)h''(u)\to 1/B$\quad as $u\to\infty$.}
\end{equation*}
Moreover, since
\[
 g'(u)=\frac{1+h'(u)}{h(u)},\qquad
 g''(u)=\frac{h(u)h''(u)-h'(u)(1+h'(u))}{h^2(u)},
\]
we have
\[
 \frac{g'(u)}{\varphi'(u)}=1+h'(u)\to1,
 \qquad \frac{g(u)}{\varphi(u)}\to1 \quad \text{as $u\to \infty$}.
\]
Thus, we obtain \eqref{o:eq:logF}. Moreover,
\[
 H[g](u)=\frac{g(u)}{\varphi(u)}\cdot
 \frac{\varphi(u)h(u)h''(u)-\varphi(u)h'(u)(1+h'(u))}{(1+h'(u))^2}
 \to 1/B \quad \text{as $u\to \infty$}.
\]
We now check the other conditions. 
By \eqref{sec2cl-1}, we have $g'=g^{1/B+o(1)}\to\infty$.
Since $H[g]\to 1/B$ and $g'\to\infty$ as $u\to \infty$, we have
\[
 \int_u^\infty\frac{ds}{g(s)}
 \le 2B\int_u^\infty\frac{g''(s)}{(g'(s))^2}\,ds
 =\frac{2B}{g'(u)}<\infty
\]
for all sufficiently large $u$.
In addition, by \eqref{sec2cl-1}, we have $g'/g\ge m/u$
for some $m>1$ and all sufficiently large $u$.
Integrating this inequality, we obtain
\[
 \frac{g(s)}{g(u)}\le\left(\frac{s}{u}\right)^m
 \quad\text{for all sufficiently large $u\ge s$}.
\]
By taking $s=\delta u+C_0$, we have \eqref{o:eq:shrink}.

\medskip\noindent
\emph{Proof of (iii).} 
Recall that $g\to\infty$ by \eqref{asF1-1}. Then, we have \eqref{sec2cl-1}. Assume additionally \eqref{asf2}.
Then, we have $f/(gg')\to\infty$ since $g'=g^{1/B+o(1)}$. By l'H\^opital's rule, we get
\begin{align*}
\lim_{u\to\infty}g\left(\frac{g'I_f}{f}-1\right)
 =\lim_{u\to\infty}\frac{I_f-f/g'}{f/(gg')}
 =\lim_{u\to\infty}
 \frac{f-f(1-H[g]/g)}
 {(f/g)(1-(1+H[g])/g)}=\lim_{u\to\infty}
 \frac{H[g]}{1-(1+H[g])/g}
 =\frac1B.
\end{align*}
In particular, $I_f=(1+o(1))f/g'$ and hence
$\log I_f=g-\log g'+o(1)=(1+o(1))g$.
Therefore,
\begin{align*}
 \left(\frac{I_f\log I_f}{f}\right)'=1+\log I_f-\frac{g'I_f\log I_f}{f}=1-\frac{\log I_f}{g}
 g\left(\frac{g'I_f}{f}-1\right)\to1-\frac1B \quad \text{as $u\to\infty$.}
\end{align*}
This yields the asserted value of $I_{\infty}$.
\end{proof}

\section{Asymptotic expansion of a singular solution}
We begin by recalling the following result.
\begin{theorem}[see \cite{FIRT26}]
\label{FIRTthm}
Assume $N=2$ and \eqref{asF2}. Then, \eqref{eqf} admits a singular solution $U_{\infty}\in C^{2}(0,r_{0}]$ with some $r_0>0$ satisfying \eqref{FIRTprofile} and
\begin{equation}
|\frac{U_{\infty}'(r)}{\Tilde{u}'(r)}-1|\le \frac{C}{\sqrt{1-2\log r}}R(r)\quad \text{for any $r\in(0,r_0]$},
\end{equation}
where
\begin{equation}\label{defR}
R(r)=\sup_{0<s\le r}
\left(
\left|\frac{1}{B_{1}[f](\Tilde{u}(s))}
-\frac{1}{B_{1}[f_0](\Tilde{u}_0(s))}\right|
+\left|\frac{1}{B_{2}[f](\Tilde{u}(s))}
-\frac{1}{B_{2}[f_0](\Tilde{u}_0(s))}\right|
\right),
\end{equation}
with
\begin{equation}
f_0=
\begin{cases}
   \frac{4(B-1)}{B^2}u^{1-\frac{2B}{B-1}}e^{u^{\frac{B}{B-1}}} &\text{if $B>1$},\\
   4e^{e^u-2u} &\text{if $B=1$,}
\end{cases}
\qquad \text{and} \qquad
\Tilde{u}_0=
\begin{cases}
(-2\log r)^{\frac{B-1}{B}} &\text{if $B>1$},\\
\log(-2\log r) &\text{if $B=1$.}
\end{cases}
\end{equation}
In particular, $R(r)\to 0$ as $r\to 0$.
\end{theorem}
By Lemma \ref{u:lem:hierarchy}, Theorem \ref{FIRTthm}
also applies under \eqref{asF1}. The purpose of this section is to obtain the following asymptotic expansion of their singular solution.
\begin{theorem}\label{asythm}
Assume \eqref{asF1}. Then, the singular solution $U_{\infty}\in C^2(0,r_0]$
in Theorem \ref{FIRTthm} satisfies
\begin{equation}\label{u:wasy}
|w(t)|+|w_t(t)|= O(\frac{\log t}{t}) \quad \text{as $t\to\infty$} \quad \text{where}\quad w(t):=g\bigl(U_{\infty}(e^{-t^2/8})\bigr)-\frac{t^2}{4}- l(t^2/4).
\end{equation}
Here, $l$ is defined in \eqref{deflY}. Equivalently, we obtain
\begin{equation}\label{gasym}
g(U_{\infty}(r))=-2\log r+l(-2\log r)+O\left(|\frac{\log(-\log r)}{\sqrt{-\log r}}|\right) \quad \text{as $r\to 0$}
\end{equation}
and
\begin{equation*}
rg'(U_{\infty})U_{\infty}'=-2(1+O(|\frac{\log(-\log r)}{\log r}|)) \quad \text{as $r\to 0$.}
\end{equation*}
\end{theorem}
\subsection{Transformations}
For a singular solution $U\in C^{2}(0,r_0]$ to \eqref{eqf}, we first use the Lane--Emden transformation
\begin{equation}\label{u:def:y}
y(\rho)=U(r) \quad\text{with $\rho=-2\log r$.} 
\end{equation}
Then, $y\in C^2(\rho_0, \infty)$ satisfies
\begin{equation}
y''+\frac{1}{4}e^{g(y(\rho))-\rho}=0 \quad \text{in $(\rho_0,\infty)$,}\quad y(\rho)
\to\infty \quad\text{as $\rho\to\infty$,} \qquad
\text{where $\rho_0=-2\log r_0$.}
\end{equation}
Moreover, for the solution $y$, we introduce the transformation
\begin{equation}\label{u:def:w}
w(t)=g(y(\rho))-\rho-l(\rho), \quad \text{where $\rho=\frac{t^2}{4}$.}
\end{equation}
Then, by direct calculation, we have
\begin{equation}\label{w-standard}
w_{tt}-\frac{1+4G(t^2/4)}{t}w_t+G(t^2/4)(e^w-1)=\calF(t,w,w_t) \quad \text{in $(t_0,\infty)$}
\end{equation}
with some $t_0>0$ depending only on $g$ and $U$.
Here, $\calF$ is defined by
$$
\calF(t,w,p)=-\rho l''(\rho)+\mathcal{A}(t,w)m(t,p)^2-\calB(t,w)e^w-\frac{4G(t^2/4)}{t}p+G(t^2 /4)(e^w - 1),
$$
where 
$$
\mathcal{A}(t,w)=\frac{\rho G(s(t,w))}{s(t,w)}, \quad  \calB(t,w)=G(t^2/4)\frac{Y'(\rho)}{Y'(s(t,w))}\quad \text{and} 
\quad m(t,p)=1+l'(\rho)+\frac{2p}{t}
$$
with
$$
s(t,w)=\rho+l(\rho)+w \quad \text{and} \quad \rho=\frac{t^2}{4}.
$$
Moreover, this equation can be rewritten as
\begin{equation}\label{u:w-potential-exact}
 w_{tt}-\frac{a(t,w)}t w_t
 -\frac{4\mathcal{A}(t,w)}{t^2}w_t^2
 +\mathcal U_w(t,w)+F_0(t)=0\quad \quad \text{in $(t_0,\infty)$}, 
 \qquad a(t,v):=1+4\mathcal{A}(t,v)(1+l'(\rho)),
\end{equation}
where
\begin{equation}
 \begin{aligned}
 \mathcal U(t,w)&:=\int_0^w\!\left\{\calB(t,\zeta)e^\zeta-\calB(t,0)
       -[\mathcal{A}(t,\zeta)-\mathcal{A}(t,0)](1+l'(\rho))^2\right\}\,d\zeta,\\
 F_0(t)&:=\rho l''(\rho)+\calB(t,0)-\mathcal{A}(t,0)(1+l'(\rho))^2=-\calF(t,0,0).
 \end{aligned}
\end{equation}
The transformation from $y$ to $w$ plays a key role
in our asymptotic analysis. Indeed, in Subsection
\ref{sec:refined-w}, we derive the same refined estimate
\eqref{u:wasy} under different a priori assumptions
by using the two forms of the equation for $w$.
More precisely, Lemma \ref{u:lem:F} uses
\eqref{w-standard} under the assumption $w,w_t\to0$,
while Lemma \ref{u:lem:virial} uses
\eqref{u:w-potential-exact} assuming only
the weaker estimates \eqref{weakeresti}.

In Lemma \ref{u:lem:FIRT-weak}, we show that the singular solution in Theorem \ref{FIRTthm} satisfies $w,w_t\to0$. Thus, Theorem \ref{asythm} follows from Lemma \ref{u:lem:F}.
\subsection{Refined estimates for $w$}\label{sec:refined-w}
\begin{lemma}\label{u:lem:F}
Assume that $f$ satisfies \eqref{asF1}. Then, 
there exist $T_0>0$, $\delta_0>0$, and $C>0$ such that
\begin{equation}\label{u:Fest}
|\mathcal F(t,w,p)|
\le C\frac{\log t}{t^2} \quad \text{and} \quad |\mathcal F(t,w,p)-\mathcal F(t,\widetilde w,\widetilde p)|
\le C\frac{\log t}{t^2}(|w-\widetilde w|+|p-\widetilde p|),
\end{equation}
for any $t\in (T_0,\infty)$ and 
$(w,p), (\Tilde{w},\Tilde{p})
\in (-\delta_{0},\delta_{0})^2$. Moreover, for any solution $w\in C^2(t_0,\infty)$ to \eqref{w-standard} satisfying $w,w_t\to 0$ as $t\to\infty$, we obtain 
\begin{equation*}
    |w(t)|+|w_t(t)|=O(\log t/t) \quad \text{as $t\to\infty$}.
\end{equation*}
\end{lemma}
\begin{proof}
We first show \eqref{u:Fest}. Let $w,p$ be such that $|w|,|p|\le\delta_0$. Then, by Lemma 
\ref{u:lem:G}, we have $s(t,w)=\rho+O(\log\rho)$ as $t\to\infty$. In particular, $s\in [\rho/2,2\rho]$ for any $\rho$ sufficiently large.
Thus, Lemma \ref{u:lem:G} implies
\begin{equation*}
 G(s)-G(\rho)=O(\log\rho/\rho),\quad \frac{Y'(\rho)}{Y'(s)}-1=O(\frac{\log\rho}{\rho})\quad\text{and}\quad\frac{\rho}{s}-1=O(\frac{\log\rho}{\rho})
\end{equation*}
as $t\to\infty$. As a result, by the definitions of $\mathcal{A},\calB$, we have
\begin{equation}\label{u:eq:F-AB}
 \mathcal{A}(t,w)=G\left(\frac{t^2}{4}\right)+O\left(\frac{\log\rho}{\rho}\right), \quad  \calB(t,w)= G\left(\frac{t^2}{4}\right)+O\left(\frac{\log\rho}{\rho}\right).
\end{equation}
Since $\partial_w s(t,w)=1$, it follows from Lemma \ref{u:lem:G} that
\begin{equation}\label{u:eq:F-ABs}
\begin{aligned}
 \mathcal{A}_w(t,w)&=\rho\left(\frac{G'(s)}s-\frac{G(s)}{s^2}\right),
 &\calB_w(t,w)&=\calB(t,w)\frac{G(s)}s,\\
 \mathcal{A}_{ww}(t,w)&=\rho\left(\frac{G''(s)}s
          -\frac{2G'(s)}{s^2}+\frac{2G(s)}{s^3}\right),
 &\calB_{ww}(t,w)&=\calB(t,w)\left(\frac{G'(s)}s
                      +\frac{G(s)^2-G(s)}{s^2}\right).
\end{aligned}
\end{equation}
Hence, Lemma \ref{u:lem:G}, \eqref{u:eq:F-AB} and \eqref{u:eq:F-ABs}
yield
\begin{equation}\label{u:eq:F-ABs-bounds}
 |\mathcal{A}_w|+|\calB_w|\le C\rho^{-1},\quad
 |\mathcal{A}_{ww}|+|\calB_{ww}|\le C\rho^{-2},\quad |\calF(t,0,0)|=|-\rho l''+\mathcal{A}(t,0)(1+ l')^2
       -\calB(t,0)|\le C\frac{\log \rho}{\rho}
\end{equation}
for any $t$ sufficiently large. Moreover, by direct calculation, we have
\begin{align}
 \partial_w\mathcal F
 &=\mathcal{A}_w(t,w)m(t,p)^2
   -\calB_w(t,w)e^w+(G(t^2/4 )-\calB(t,w))e^w,
       \label{u:eq:F-dw}\\
 \partial_p\mathcal F
 &=\frac4t \mathcal{A}(t,w)m(t,p)-\frac{4G(t^2/4)}t=\frac4t\left\{\mathcal{A}(t,w)-G(t^2/4)          +\mathcal{A}(t,w) l'(\rho)+\frac{2\mathcal{A}(t,w)}t p\right\}.
       \label{u:eq:F-dp}
\end{align}
Here, we note that $m,\mathcal{A},\calB,e^w$ are bounded in this fixed neighborhood.
Combining \eqref{u:eq:F-AB}--\eqref{u:eq:F-ABs-bounds}, 
$ l'=O(\rho^{-1})$ and \eqref{u:eq:F-dw}--\eqref{u:eq:F-dp},
we obtain
\begin{align*}
 |\partial_w\mathcal F|\le C\frac{\log t}{t^2} \quad\text{and} \quad
 |\partial_p\mathcal F|\le  C\frac{\log t}{t^2}.
\end{align*}
In addition, by the mean-value theorem, we have
\[
 |\calF(t,w,p)|\le |\calF (t,0,0)|+
 \int_{0}^{1}\left|w\,\partial_w\calF(t,\sigma w,\sigma p)
       +p\,\partial_p\calF(t,\sigma w,\sigma p)\right|d\sigma\le C\frac{\log t}{t^2}.
\]
Moreover, for $(w,p), (\widetilde w,\widetilde p) \in (-\delta_0,\delta_0)^2$, we have
\begin{align*}
 &|\mathcal F(t,w,p)-\mathcal F(t,\widetilde w,\widetilde p)|\\
 &\le \int_{0}^{1}\left|(w-\widetilde w)\partial_w\mathcal F
        (t,\widetilde w+\sigma(w-\widetilde w),
              \widetilde p+\sigma(p-\widetilde p))+(p-\widetilde p)\partial_p\mathcal F
        (t,\widetilde w+\sigma(w-\widetilde w),
              \widetilde p+\sigma(p-\widetilde p))\right|d\sigma\\
&\le C\frac{\log t}{t^2}(|w-\widetilde w|+|p-\widetilde p|).
\end{align*}
Therefore, we obtain \eqref{u:Fest}.

We now obtain the refined estimates for $w$ and $w_t$. We
define
$$
E(t)=\frac{w_{t}^2}{2G(t^2/4)}+e^{w}-w-1.
$$
Then, by using Lemma \ref{u:lem:G} and \eqref{w-standard}, we can verify that
\begin{align*}
E'(t)=(\frac{1+4G(t^2/4)}{tG(t^2/4)}-\frac{tG'(t^2/4)}{4G(t^2/4)^2})w_{t}^2+\frac{\calF}{G(t^2/4)}w_{t}\ge -C\frac{\log t |w_{t}|}{t^2}\ge -C\frac{\log t \sqrt{E}}{t^2}
\end{align*}
for any $t$ sufficiently large. Hence, since $E(t)\to0$ as $t\to\infty$,
for each $\e>0$, we have
$$
\sqrt{E(t)+\e}-\sqrt{\e}=-\frac{1}{2}\int_{t}^{\infty}E'(s)(E(s)+\e)^{-1/2}\le C\int_{t}^{\infty}\frac{\log s}{s^2}\,ds\le C\frac{\log t}{t}.
$$
By letting $\e\to 0$, we obtain 
$E(t)\le C\frac{(\log t)^2}{t^2}$. This implies the desired estimate.
\end{proof}
The preceding lemma requires $w,w_t\to0$. However, in the proof of the uniqueness of singular solutions, we will initially have
only the weaker estimates \eqref{weakeresti} (see Theorem \ref{u:prop:unified-profile}).
The next lemma obtains the same refined bound directly from
these estimates, using the formulation
\eqref{u:w-potential-exact} and a modified energy functional $J$.
Here the supercritical condition $B<2$ plays a crucial role.

\begin{lemma}\label{u:lem:virial}
Assume \eqref{asF1} with some $B\in [1,2)$. Let $w\in C^2([T,\infty))$
be a solution of \eqref{u:w-potential-exact} satisfying
\begin{equation}\label{weakeresti}
 w=o(t^2),\qquad w_t=o(t),\qquad e^w=o(t^2) \quad \text{as $t\to\infty$.}
\end{equation}
Put $P_0(w):=e^w-1-w$.  Then the following bounds hold
along the solution:
\begin{equation}\label{u:potbounds}
\begin{split}
&\mathcal U(t,w)=(\frac{1}{B}+o(1))P_0(w),\qquad
 w\mathcal U_w(t,w)\ge(1-o(1))\mathcal U(t,w), \quad \mathcal U_t(t,w)=o\bigl(\mathcal U(t,w)/t\bigr), \\&a(t,w)=1+4/B+o(1),\quad
 \mathcal{A}(t,w)=\frac{1}{B}+o(1),\quad
 |F_0(t)|=|\calF(t,0,0)|=O(\frac{\log t}{t^2})
\end{split}
\end{equation}
as $t\to\infty$.
Here, $\mathcal U_t$ is taken with $w$ fixed.
Furthermore,
\begin{equation}\label{u:w-virial-final}
 |w(t)|+|w_t(t)|=O\left(\frac{\log t}{t}\right)
 \quad\text{as $t\to\infty$}.
\end{equation}
\end{lemma}
\begin{proof}
\noindent\emph{Step 1: Proof of  \eqref{u:potbounds}.} We recall that $\rho=t^2/4$. Since $w(t)=o(t^2)$ as $t\to\infty$, we get
\[
s(t,\xi)=\rho+l(\rho)+\xi=\rho+o(\rho) \quad \text{as $t\to\infty$}
\]
uniformly for $\xi$ between $0$ and $w(t)$.
Then, by Lemma~\ref{u:lem:G}, the definitions of $\mathcal{A},\calB$,
and \eqref{u:eq:F-ABs}, we obtain
\begin{equation}\label{u:uniform-vderivs}
 |\mathcal{A}_w(t,\xi)|+|\calB_w (t,\xi)|=O(\rho^{-1}),\quad
 |\mathcal{A}_{ww}(t,\xi)|+|\calB_{ww}(t,\xi)|=O(\rho^{-2}),\quad
 \mathcal{A}(t,\xi),\calB(t,\xi)=\frac1B+o(1) 
\end{equation}
as $t\to\infty$, uniformly for $\xi$ between $0$ and $w(t)$.
Moreover, by using the definitions of $\mathcal{A}$, $\calB$ and \eqref{u:eq:F-ABs}, we obtain
\[
 \begin{aligned}
 (\mathcal{A}_w)_t&=\frac t2\left(\frac{G'(s)}{s}-\frac{G(s)}{s^2}\right)
  +\frac{\rho t(1+l'(\rho))}2\left(\frac{G''(s)}{s}
       -\frac{2G'(s)}{s^2}+\frac{2G(s)}{s^3}\right),\\
 \frac{\calB_t}\calB&=\frac{tG'(t^2/4)}{2G(t^2/4)}-\frac t2\frac{G(\rho)}\rho
                    +\frac{t(1+l'(\rho))}2\frac{G(s)}{s},\quad (\calB_w)_t=\calB_t\frac{G(s)}{s}
       +\frac{t(1+l'(\rho))}2 \calB\left(\frac{G'(s)}{s}
                              -\frac{G(s)}{s^2}\right).
 \end{aligned}
\]
By using these formulas and Lemma \ref{u:lem:G} again, we get
\begin{equation}\label{u:uniform-vderivs-2}
\calB_{t}(t,\xi)=O(t^{-1}), \quad |(\mathcal{A}_w)_t(t,\xi)|+|(\calB_w)_t(t,\xi)|=O(t^{-3}) \quad \text{as $t\to\infty$}
\end{equation}
uniformly for $\xi$ between $0$ and $w(t)$, and 
\begin{equation}\label{u:uniform-vderivs-3}
 \frac{\calB_t(t,0)}{\calB(t,0)}=\frac{tG'(t^2/4)}{2G(t^2/4)}
 +\frac t2\left[-\frac{G(\rho)}\rho
 +\frac{G(\rho+l(\rho))}{\rho+l(\rho)}(1+l'(\rho))\right]
 =o(t^{-1})+O((\log t)t^{-3})=o(t^{-1})
\end{equation}
as $t\to\infty$. By the mean value formula, \eqref{u:uniform-vderivs} and \eqref{u:uniform-vderivs-2}, we have
\begin{align}\label{ABbound}
\begin{split}
|\mathcal{A}(t,w)-\mathcal{A}(t,0)|+|\calB(t,w)-\calB(t,0)|=O(t^{-2})|w|,\\
|\mathcal{A}_t(t,w)-\mathcal{A}_t(t,0)|+|\calB_t(t,w)-\calB_t(t,0)|=O(t^{-3})|w|.
\end{split}
\end{align}
Now, we define 
\begin{equation}
\mathcal D(t,w)=(\calB(t,w)-\calB(t,0))e^w -(\mathcal{A}(t,w)-\mathcal{A}(t,0))(1+l'(\rho))^2, \quad   R_{0}(t,w)=\int_0^w\mathcal D(t,v)\,dv.
\end{equation}
Then, it follows from \eqref{ABbound}, \eqref{u:G-bounds} and \eqref{u:G-bounds-2}
that
\[
 |\mathcal D(t,v)|\le Ct^{-2}|v|(1+e^v),\qquad
 |\mathcal D_t(t,v)|\le Ct^{-3}|v|(1+e^v)
\]
for all sufficiently large $t$, uniformly for $v$
between $0$ and $w(t)$. Moreover, since
\[
 |v|(1+e^v)\le C(1+|v|)|e^v-1|,
 \qquad
 \int_{\min(0,w)}^{\max(0,w)}|e^v-1|\,dv=P_0(w),
\]
we have
\begin{equation}\label{R0bound}
|R_{0}|+t|R_{0,t}|\le Ct^{-2}(1+|w|)P_{0},\quad |wR_{0,w}|\le Ct^{-2}(1+|w|)w(e^w-1).
\end{equation}
We remark that
\[
 \mathcal U=\calB(t,0)P_0(w)+R_{0},\qquad
 \mathcal U_w=\calB(t,0)(e^w-1)+R_{0,w},\qquad
 \mathcal U_t=\calB_t(t,0)P_0(w)+R_{0,t}.
\]
Therefore, by combining \eqref{u:uniform-vderivs}, \eqref{u:uniform-vderivs-3}, \eqref{R0bound} and $w(t)=o(t^2)$,
we deduce that $\mathcal U=(\frac{1}{B}+o(1))P_0(w)$
and thus $|\mathcal{U}_t|=o(\mathcal{U}/t)$. Moreover, we have
$$
w\mathcal{U}_w=(\calB(t,0)+o(1))(e^{w}-1)w\ge P_{0}(w)(1/B-o(1))\ge (1-o(1))\mathcal{U} \quad\text{since $(e^w-1)w\ge P_0$ for $w\in\R$}.
$$
The remaining estimates in \eqref{u:potbounds} follow from \eqref{u:G-bounds}, \eqref{u:G-bounds-2}, \eqref{u:uniform-vderivs} and \eqref{u:eq:F-ABs-bounds}.

\smallskip\noindent
\emph{Step 2: Proof of \eqref{u:w-virial-final}.}
Put $c_*:=1+4/B>3$ and
\begin{equation}\label{u:eq:common-EJ}
 E(t):=\frac12 w_{t}^2+\mathcal U(t,w),\qquad
 \lambda:=\frac{2c_*}{3}>2,\qquad
 J(t):=E(t)-\frac{\lambda}{t}ww_t.
\end{equation}
By \eqref{weakeresti} and Step 1, we have $E=o(t^2)$. Moreover, 
since 
\begin{equation}
 w^2\le C(1+|w|)P_0(w)
 \qquad\text{for any $w\in\mathbb R$},
\end{equation}
the condition \eqref{weakeresti} yields 
\[
 \frac{w^2}{t^2}=o(P_0(w))=o(E) \quad \text{and} \quad  |J-E|
 \le\lambda\sqrt{\frac{w^2}{t^2}}\,|w_t|
 =o(E) \quad \text{as $t\to\infty$}.
\]
Hence, $J=(1+o(1))E=o(t^2)$ as $t\to\infty$.
Differentiating \eqref{u:eq:common-EJ} and using
\eqref{u:w-potential-exact}, we obtain 
\begin{equation}
J_t=\frac{a-\lambda}{t}w_{t}^2
 +\frac\lambda t w\mathcal U_w+\mathcal U_t
 +\frac{4\mathcal{A}}{t^2}w_{t}^3
 -\frac{4\lambda \mathcal{A}}{t^3}ww_{t}^2+\frac{\lambda(1-a)}{t^2}ww_t
 -F_0 w_t+\frac\lambda t wF_0,
\end{equation}
where $\mathcal{A}=\mathcal{A}(t,w)$ and $a=a(t,w)$. By using \eqref{u:potbounds} and the definition of $\lambda$ and $E$, the principal term is controlled as follows:
\begin{equation*}
\frac{a-\lambda}{t}w_{t}^2
 +\frac\lambda t w\mathcal U_w+\mathcal U_t\ge \frac{c_*-\lambda+o(1)}{t}w_{t}^2+\frac{\lambda+o(1)}{t}\mathcal U\ge \frac{\lambda+o(1)}{t}E.
\end{equation*}
Moreover, it follows from the fact that $w_{t}^2=O(E)$ and $w^2/t^2=o(E)$,  \eqref{u:potbounds} and \eqref{weakeresti} that
\begin{equation*}
\frac{4\mathcal{A}}{t^2}w_{t}^3
 -\frac{4\lambda \mathcal{A}}{t^3}ww_{t}^2+\frac{\lambda(1-a)}{t^2}ww_t=o(E/t).
\end{equation*}
Finally, by Young's inequality, \eqref{u:potbounds} and the fact that $w^2/t^2=o(E)$, we have
\begin{equation}
     |-F_0 w_t+\frac\lambda t wF_0|\le  \frac{(\lambda-2)w_{t}^2}{4t}+\frac{w^2}{t^3}+O(t^{-3}(\log t)^2)\le \frac{(\lambda-2+o(1))E}{2t}+O(t^{-3}(\log t)^2).
\end{equation}
We recall that $J=(1+o(1))E$ as $t\to\infty$. Thus, from the above estimates, we obtain
\begin{equation}
 J_t\ge
 \frac{\mu}{t}J
 -C\frac{(\log t)^2}{t^3},\quad \text{where $\mu=2+\frac{\lambda-2}{4}$}.
\end{equation}
We also recall that $J=o(t^2)$ as $t\to\infty$. Thus, 
\begin{equation*}
    t^{-\mu}J(t)\le C\int_{t}^{\infty}s^{-\mu-3}(\log s)^2\,ds=O(t^{-\mu-2}(\log t)^2),
\end{equation*}
which implies that $E\simeq J=O(t^{-2}(\log t)^2)$. Thus, we have $w_{t}=O(t^{-1}\log t)$ and $w\to 0$ as $t\to \infty$. Therefore, we obtain $w(t)=O(t^{-1}\log t)$ as $t\to \infty$. 
\end{proof}
\subsection{Proof of Theorem \ref{asythm}}
We first establish the following estimates under assumptions weaker than \eqref{asF1}.
\begin{lemma}\label{u:lem:FIRT-weak}
Assume \eqref{asF1-1} and \eqref{asHweak}. Then, the singular solution $U_{\infty}$ in Theorem \ref{FIRTthm} satisfies
\begin{equation}
 w_{\infty}(t),\ w_{\infty,t}(t)\to0\quad \text{as $t\to\infty$},
\end{equation}
where $w_{\infty}$ is obtained from $U_{\infty}$ via \eqref{u:def:y} and \eqref{u:def:w}.
\end{lemma}
\begin{proof}
Throughout the proof, we use $\rho=-2\log r=t^2/4$.
By Lemma \ref{u:lem:hierarchy} and Theorem \ref{FIRTthm}, there exists a radial singular solution $U_{\infty}$ to \eqref{eqf}. Let $y_{\infty}$ and $w_{\infty}$ be the functions obtained from $U_\infty$ via the transformations \eqref{u:def:y} and \eqref{u:def:w}, respectively.

\smallskip\noindent\emph{Step 1. Proof of $w_{\infty}(t)\to 0$ as $t\to\infty$.}
We define $\varphi(\rho)=\Tilde{u}(e^{-\rho/2})$ and 
$x(\rho)=g(\varphi(\rho))$. 
Note that $\varphi(\rho),x(\rho)\to\infty$ as $\rho\to\infty$.
From the definition of $\Tilde{u}$, we have
\begin{equation}\label{standardid}
F(\varphi)=\frac{B}{4}(\rho+1)e^{-\rho}.
\end{equation}
Hence,
it follows from 
\eqref{Tidentity} that
\begin{equation}
x(\rho)=\log \left(Y'(x)T(x)/F(\varphi(\rho))\right)=\rho+\log(\frac{4Y'(x)T(x)}{B(\rho+1)}).
\end{equation}
Hence, by Lemma \ref{u:lem:G} and Lemma \ref{Tlem}, we have $x=\rho+O(\log \rho)$ as $\rho\to\infty$. Thus,
\begin{align*}
 x(\rho)-\rho-l(\rho)
 &=\log\frac{1}{BG(\rho)}
   +\log\frac{Y'(x(\rho))}{Y'(\rho)}
   +\log T(x(\rho))+\log\frac{\rho}{\rho+1}=\log\frac{1}{BG(\rho)}
   +O\left(\frac{\log\rho}{\rho}\right)\to 0 
\end{align*}
as $\rho\to \infty$.
Here, we used the following estimate derived from Lemma \ref{u:lem:G}.
\begin{equation}
\log(Y'(x)/Y'(\rho))=-\int_{\rho}^{x}\frac{G(s)}{s}\,ds=O(|\log(\rho/x)|)=O(\frac{\log \rho}{\rho}).
\end{equation}
Moreover, Theorem \ref{FIRTthm} and Lemma \ref{Tlem}
imply that
\begin{equation}\label{u:eq:FIRT-C1-data}
 |y_{\infty}(\rho)-\varphi(\rho)|
  \le C f(\varphi)F(\varphi)R(e^{-\rho/2})
  =CY'(x(\rho))T(x(\rho))R(e^{-\rho/2}),
 \quad
 \left|\frac{y_{\infty}'(\rho)}{\varphi'(\rho)}-1\right|
  \le\frac{CR(e^{-\rho/2})}{\sqrt{1+\rho}}.
\end{equation}
By \eqref{u:Y-shift},
$Y'(x+h)/Y'(x)=1+O(1/x)$ 
uniformly for $|h|\le 1$
as $x\to\infty$.
Thus,
$$
|Y(x+1)-Y(x)|,\quad  |Y(x-1)-Y(x)|\ge \frac{1}{2}Y'(x).
$$
We remark that $\varphi(\rho)=Y(x)$ and $R(e^{-\rho/2})\to 0$, $T(x(\rho))\to 1$ as $\rho\to\infty$. Hence, by the monotonicity of $Y$, we obtain
$$
Y(x-1)<y_{\infty}(\rho)<Y(x+1).
$$
Hence, we get $|g(y_{\infty})-x|<1$ for any sufficiently large $\rho$. As a result, we have
\begin{equation}
o(Y'(x))=|\varphi-y_{\infty}(\rho)|=|Y(x)-Y(g(y_{\infty}))|=|Y'(x)||x-g(y_{\infty})|(1+O(1/x)).
\end{equation}
This implies that $|x-g(y_{\infty})|=o(1)$ as $\rho\to\infty$. This fact and \eqref{u:Y-shift} yield
\begin{equation}\label{u:eq:FIRT-s-close}
\frac{g'(y_{\infty})}{g'(\varphi)}=\frac{Y'(x(\rho))}{Y'(g(y_{\infty}))}=1+o(\rho^{-1}) \quad \text{as $t\to \infty$}.
\end{equation}
Moreover, we have
\begin{equation*}
|w_{\infty}(t)|\le |g(y_{\infty})-x|+|x-\rho-l(\rho)|=o(1) \quad \text{as $t\to \infty$}.
\end{equation*}

\smallskip\noindent\emph{Step 2. Proof of $w_{\infty,t}(t)\to 0$ as $t\to\infty$.} Recall that $Y(x)=\varphi$. Then, 
by \eqref{standardid}, \eqref{Tidentity} and \eqref{Texpansion}, we obtain
\[
 -\frac{\varphi'}{f(\varphi)}
 =-\frac B4\rho e^{-\rho},\qquad
 \varphi'
 =\frac\rho{\rho+1}f(\varphi)F(\varphi),\qquad
 g'(\varphi)\varphi'=\frac\rho{\rho+1}T(x(\rho))
 =1+O(\rho^{-1}).
\]
Combining this with \eqref{u:eq:FIRT-C1-data} and
\eqref{u:eq:FIRT-s-close} gives
\[
 g'(y_{\infty})y_{\infty}'
 =\frac{g'(y_{\infty})}{g'(\varphi)}
   \frac{y_{\infty}'}{\varphi'}
   g'(\varphi)\varphi'
 =1+O\left(\frac{R(e^{-\rho/2})}{\sqrt\rho}
                +\frac1\rho\right).
\]
Since $l'(\rho)=O(\rho^{-1})$ by Lemma~\ref{u:lem:G}, we obtain
\[
 w_{\infty,t}(t)=\frac t2\left(g'(y_{\infty}) y_{\infty}'-1-l'(\rho)\right)
 =O\left(R(e^{-\rho/2})+\rho^{-1/2}\right)
 \longrightarrow0\qquad \text{as $t\to\infty$.}
\]

\end{proof}

\begin{proof}[Proof of Theorem \ref{asythm}]
Assume \eqref{asF1}. Let $y_{\infty}$ and $w_{\infty}$ be the functions obtained from $U_{\infty}$ via \eqref{u:def:y} and \eqref{u:def:w}, where $\rho=-2\log r=t^2/4$. By Lemmata \ref{u:lem:hierarchy} and \ref{u:lem:FIRT-weak}, we have $w_{\infty},w_{\infty,t}\to0$ as $t\to\infty$.
Thus, we can apply Lemma \ref{u:lem:F}.
As a result, we obtain \eqref{u:wasy} and thus \eqref{gasym}. Finally, we have
\begin{equation}
-rg'(U_{\infty})U_{\infty}'=2g'(y_{\infty})y_{\infty}'(\rho)= (2+2l'(\rho)+\frac{4}{t}w_{\infty,t})=2+
O(\log \rho/\rho).
\end{equation}
Thus, we complete the proof.
\end{proof}

\section{Asymptotic behavior of any singular solution}
Throughout this and the next section, let $U\in C^2(0,r_0]$ be a radial singular solution of \eqref{eqf} and
$U_{\infty}\in C^2(0,r_0]$ be the singular solution in Theorem \ref{FIRTthm} with some $r_0>0$. Moreover,
we set $y(\rho)=U(r)\in C^2[\rho_0,\infty)$ and 
$y_{\infty}(\rho):=U_{\infty}(r)\in C^2[\rho_0,\infty)$ with $\rho=-2\log r$. Then, $y$ and $y_{\infty}$ satisfy
\begin{equation}\label{eqy-uniqueness}
y''+\frac{1}{4}e^{g(y)-\rho}=0 \quad \text{in $(\rho_0,\infty)$},\quad y(\rho)\to\infty \quad \text{as $\rho\to\infty$}, \quad \text{where $\rho_0=-2\log r_0$.} 
\end{equation}
The purpose of this section is to prove the following.
\begin{theorem}
\label{u:prop:unified-profile}
Assume that $f$ satisfies
\eqref{asF1-1} and \eqref{asHweak} with $B<2$. Then, any radial singular solution $U\in C^2(0,r_0]$ 
to \eqref{eqf} satisfies
\begin{equation}\label{u:unified:profile}
 \frac{y(\rho)-y_\infty(\rho)}{\rho Y'(\rho)}\longrightarrow0,
 \qquad \frac{g(y(\rho))}{\rho}\longrightarrow1 \quad \text{as $\rho\to\infty$,}
\end{equation}
where $y(\rho)=U(r)$ with $\rho=-2\log r$. Moreover,
\begin{equation}\label{u:ref:zlocal}
y(\rho)=Y(\rho)+o\bigl(\rho Y'(\rho)\bigr),\qquad
 y'(\rho)=(1+o(1))Y'(\rho),\qquad g'(y(\rho))y'(\rho)\to1 \quad \text{as $\rho\to\infty$.}
\end{equation}
In particular, 
$w(t):=g(y(\rho))-\rho-l(\rho)$ with $t=2\sqrt\rho$
satisfies
\begin{equation}\label{u:common:start}
 w=o(t^2),\qquad w_t=o(t),\qquad e^{w}=o(t^2) \quad \text{as $t\to\infty$}.
\end{equation}
\end{theorem}
The essential part of the proof is to establish the first limit
in \eqref{u:unified:profile}. To this end, we introduce the following 
transformation:
\begin{equation}
S(x)=\frac{y(\rho)-y_{\infty}(\rho)}{\rho Y'(\rho)} \quad \text{with} \quad x=\log \rho.
\end{equation}
Thus, the first limit in \eqref{u:unified:profile}
is equivalent to $S\to0$. Moreover, $S$ satisfies
\begin{equation}\label{u:scalar:exact}
 S_{xx}-(2\Gamma-1)S_x
 -\left[\Gamma(1-\Gamma)+\Gamma_x\right]S
 =K(x)(1-\Phi (x,S))  \quad \text{in $(x_0,\infty)$},
\end{equation}
for some $x_0>0$ depending only on $U$ and $g$, where 
\begin{equation}
\Gamma(x)=G(\rho), \quad K(x)=-\frac{\rho y''_{\infty}(\rho)}{Y'(\rho)}, \quad  \Phi(x,S)=\frac{f(y_{\infty}(\rho)+S\rho Y'(\rho))}{f(y_{\infty}(\rho))}.
\end{equation}
By \eqref{eqy-uniqueness} and Lemmata \ref{u:lem:FIRT-weak} and \ref{u:lem:G}, we obtain
\begin{equation}\label{u:scalar:K}
 K(x)=\frac{\rho e^{g(y_\infty)-\rho}}{4Y'(\rho)}=G(\rho)e^{w_{\infty}(2\sqrt\rho)}\longrightarrow\frac{1}{B}, \quad \Gamma\to \frac{1}{B}, \quad \Gamma_{x}=\rho G'(\rho)\to 0  \quad \text{as $x\to\infty$},
\end{equation}
where $w_{\infty}$ is as in Lemma \ref{u:lem:FIRT-weak}. Moreover, as will be shown in \eqref{u:scalar:direct-F-bound}, $\Phi(x,S)\to0$
as $x\to\infty$ uniformly over its domain with $S\le-\varepsilon$
for any fixed $\varepsilon>0$.
Thus, away from $S=0$ in the negative region, the exact equation formally approaches the following
simple model equation:
\begin{equation}
S_{xx}-(\frac{2}{B}-1)S_{x}-\frac{1}{B}(1-\frac{1}{B})S=\frac{1}{B}.
\end{equation}
The significance of this model equation is that the energy
$$
\mathcal{Q}(x)=\frac{1}{2}S_{x}^2-\frac{1}{2B}(1-\frac{1}{B})S^2-\frac{S}{B}
$$
satisfies $\mathcal{Q}_{x}=(2/B-1)S_{x}^2\ge 0$ under the supercritical condition $1\le B<2$. This monotonicity is the key mechanism in our proof
of $S\to0$. Our strategy is to recover the energy-gain
property of the model equation in the analysis of \eqref{u:scalar:exact}.
First, in Subsection \ref{sec4-1}, we show that the positive part of $S$ tends to zero and that $S$ has infinitely many simple zeros unless
$S\equiv0$. Therefore, we may focus on the excursions
of $S$ over 
$[a_n,b_n]$, where 
\begin{equation*}
a_n\to \infty, \quad 
a_n<b_n<a_{n+1},\quad 
S<0 \quad \text{on $(a_n,b_n)$}, 
\quad S=0 \quad \text{at $x=a_n, b_n$,}\quad S>0 \quad \text{on $(b_n, a_{n+1})$}. 
\end{equation*}
In Subsection \ref{sec4-2}, we obtain
\[
S_x(b_n)^2-S_x(a_n)^2
\ge c|S_x(a_n)|^3-o(1),
\]
which reflects the energy gain on $[a_n,b_n]$ suggested by the model equation.
Moreover, we prove
\[
|S_x(b_n)|=(1+o(1))|S_x(a_{n+1})|,
\]
which implies the asymptotic preservation of $|S_x|$ at the endpoints of each positive interval.

Thus, the energy gain on each negative interval is
asymptotically retained across the subsequent positive
interval. Together with the boundedness of $S_x(a_n)$,
this forces $S_x(a_n), S_x(b_n)\to0$.
This in turn yields $S\to0$, which is the main step
in the proof of Theorem~\ref{u:prop:unified-profile}.

\subsection{Upper bound and infinite oscillation of $S$}\label{sec4-1}
We begin by collecting precise asymptotic estimates
for the solution $y_\infty$. 
\begin{lemma}
\label{u:lem:common-reference}
Suppose \eqref{asF1-1} and \eqref{asHweak}. Then, $y_{\infty}(\rho)=U_{\infty}(e^{-\rho/2})$ satisfies
\begin{equation}\label{u:ref:rates}
 \begin{gathered}
 g(y_\infty)=\rho+l(\rho)+w_{\infty}(2\sqrt\rho)=\rho+O(\log\rho),\quad 
g'(y_\infty)y_\infty'=1+o(\rho^{-1/2}),\\
 y_\infty=Y(\rho)+O(\log\rho\,Y'(\rho)),\qquad
 y_\infty'=Y'(\rho)(1+o(\rho^{-1/2}))
 \end{gathered}
\end{equation}
as $\rho\to\infty$, where $U_{\infty}$ is a singular solution as in Theorem \ref{FIRTthm}. Moreover, we have
\begin{equation}\label{u:ref:linearized}
 \frac14e^{-\rho}f'(y_\infty)=-y_\infty''g'(y_\infty)
 =\frac{K(x)}\rho Y'(\rho)g'(y_\infty)
 =\frac{\frac{1}{B}+o(1)}\rho \quad \text{as $\rho\to\infty$.}
\end{equation}
Moreover, there exists $\varepsilon>0$ depending only on $B$ such that
\begin{align}\label{u:ref:scale}
\begin{split}
&c\rho\le \rho Y'(\rho)g'(y_\infty+\rho Y'(\rho)\sigma)\le C\rho
 \quad \text{for any $\rho>\rho_{1}$ and $|\sigma|\le\varepsilon$},\\
 &\frac{g(y_\infty+\rho Y'(\rho)\sigma)}{g(y_\infty)},\,
 \frac{g'(y_\infty+\rho Y'(\rho)\sigma)}{g'(y_\infty)}\to1
 \quad\text{if $\sigma=\sigma(\rho)\to0$ as $\rho\to\infty$},
\end{split}
\end{align}
where $\rho_1$ and $c,C$ are positive constants depending only on $g$, $B$ and $\varepsilon$.
\end{lemma}
\begin{proof}
We first prove \eqref{u:ref:rates}. We set $s=g(y_{\infty})$.
By Lemma \ref{u:lem:FIRT-weak} and \eqref{u:G-bounds}, we have
\[
 s=\rho+l(\rho)+w_{\infty}(2\sqrt\rho)=\rho+O(\log\rho),\quad
 s'=1+l'(\rho)+\rho^{-1/2}w_{\infty,t}(2\sqrt\rho)=1+o(\rho^{-1/2}).
\]
Moreover, by \eqref{u:Y-local}, we have
\[
 y_\infty-Y(\rho)=\int_\rho^sY'(v)\,dv
 =O(\log\rho\,Y'(\rho)).
\]
Here, we remark that $y_{\infty}'=Y'(s)s'=Y'(\rho)s'(1+O(\log\rho/\rho))$ as $\rho\to\infty$ by \eqref{u:Y-local}. As a result, the estimate of $y'_{\infty}$ follows from the estimate of $s'$. 

Next, we prove \eqref{u:ref:linearized}. The identities in \eqref{u:ref:linearized}
directly follow from the definition of $K$ and \eqref{eqy-uniqueness}. Moreover, we remark that
\begin{equation}\label{u:ref:gprime-ratio}
    Y'(\rho)g'(y_{\infty})=\frac{g'(y_{\infty})}{g'(Y(\rho))}=\frac{Y'(\rho)}{Y'(s)}=1+O(\log \rho/\rho).
\end{equation}
As a result, \eqref{u:ref:linearized} follows from \eqref{u:scalar:K} and the above estimate.

Finally, we prove \eqref{u:ref:scale}. Define $\varphi(u)=g(u)/g'(u)$. Since $Y'(s)=1/g'(Y(s))=1/g'(y_{\infty})$, it follows from \eqref{u:Y-local}
that 
\begin{equation}
 \varphi'(u)=1-H(u)\to 1-1/B \quad \text{as $u\to\infty$,}\quad \frac{\varphi(y_{\infty})}{\rho Y'(\rho)}=\frac{sY'(s)}{\rho Y'(\rho)}\to 1  \quad \text{as $\rho\to\infty$}.
\end{equation}
By \eqref{u:Y-regimes}, we have $\rho Y'(\rho)/Y(\rho)\to1-1/B<1$. Hence, by \eqref{u:ref:rates}, $y_{\infty}/Y(\rho)\to1$. Taking $\varepsilon>0$ sufficiently small, we obtain
\begin{equation}
\rho Y'(\rho)|\sigma|\le Y(\rho)|\sigma|=(1+o(1))y_{\infty}(\rho)|\sigma|<\frac{y_{\infty}}{2}
\end{equation}
for all sufficiently large $\rho$ and $|\sigma|\le\varepsilon$.
Thus, we obtain 
\[
 \frac{\varphi(y_\infty+\rho Y'(\rho)\sigma)}{\rho Y'(\rho)}
 =\frac{\varphi(y_\infty)}{\rho Y'(\rho)}+\int_0^\sigma[1-H(y_\infty+\rho Y'(\rho)r)]\,dr
 =1+(1-1/B)\sigma+o(1)
\]
uniformly for $|\sigma|\le\varepsilon$. Decreasing $\varepsilon$ if necessary, the left-hand side is bounded between $1/2$ and $2$ for all sufficiently large $\rho$. Consequently,
\[
\begin{aligned}
 \left|\log\frac{g(y_\infty+\rho Y'(\rho)\sigma)}{g(y_\infty)}\right|
 &=\left|\int_0^\sigma\frac{\rho Y'(\rho)}{\varphi(y_\infty+\rho Y'(\rho)r)}\,dr\right|
 \le2|\sigma|,\\
 \frac{\rho Y'(\rho)g'(y_\infty+\rho Y'(\rho)\sigma)}\rho
 &=\frac{g(y_\infty+\rho Y'(\rho)\sigma)}\rho\frac{\rho Y'(\rho)}{\varphi(y_\infty+\rho Y'(\rho)\sigma)}\simeq \frac{g(y_{\infty})}{\rho}\simeq 1.
\end{aligned}
\]
In addition, by the above estimates, we have
\[
 \frac{g'(y_\infty+\rho Y'(\rho)\sigma)}{g'(y_\infty)}
 =\frac{g(y_\infty+\rho Y'(\rho)\sigma)}{g(y_\infty)}
   \frac{\varphi(y_\infty)}{\varphi(y_\infty+\rho Y'(\rho)\sigma)}\to1 \quad \text{if $\sigma(\rho)\to 0$ as $\rho\to\infty$.}
\]
Thus, the proof is complete.
\end{proof}
Next, we obtain the upper bound of $S$.

\begin{lemma}
\label{u:lem:common-system}
Assume \eqref{asF1-1} and \eqref{asHweak}. Then, every positive singular solution $y$ of \eqref{eqy-uniqueness} satisfies
\begin{equation}\label{u:ref:upper}
 y'>0,\quad y''<0,\quad y'(\rho)\to0,\quad
 g(y(\rho))\le\rho+\log4
\end{equation}
for any $\rho$ sufficiently large. 
On the set where $y\ge y_\infty$, we have
\begin{equation}\label{u:ref:oneside}
 0\le S(x)\le C\frac{\log\rho}{\rho}
\end{equation}
for any $\rho$ sufficiently large.
\end{lemma}
\begin{proof}
By \eqref{eqy-uniqueness}, we have $y''<0$. Thus, we obtain $y'>0$. If $y'\to a$ with some $a>0$, then $y\ge a\rho/2$ for all sufficiently large $\rho$. 
From Lemma \ref{u:lem:hierarchy}, we have 
\begin{equation*}
\frac{g(y(\rho))}{\rho}\ge\frac{g(a\rho/2)-g(a\rho/4)}{\rho}\ge \frac{a}{4}
g'(a\rho/4)\to\infty.
\end{equation*}
Thus, we have $-y''\to\infty$ as $\rho\to\infty$, which is a contradiction. Hence, $y'\to0$ as $\rho\to\infty$. By integrating \eqref{eqy-uniqueness}, we obtain
\[
 1\ge y'(\rho)=\frac14\int_\rho^\infty e^{g(y(s))-s}\,ds\ge\frac14e^{g(y(\rho))-\rho}
\]
for all sufficiently large $\rho$. Thus, we obtain \eqref{u:ref:upper}. Moreover, on the set where $y\ge y_\infty$, the
convexity of $g$ and \eqref{u:ref:rates} give
\[
 0\le \rho Y'(\rho)g'(y_\infty)S\le g(y)-g(y_\infty)
 \le\rho+\log4-g(y_\infty)\le C\log\rho
\]
for any $\rho$ sufficiently large.
Note that $Y'(\rho)g'(y_{\infty})=1+o(1)$ by \eqref{u:ref:gprime-ratio}. Thus, we obtain \eqref{u:ref:oneside}.
\end{proof}

We recall the following form of Sturm's comparison theorem (see \cite[Theorem 1.1]{swanson}).
\begin{lemma}\label{strum}
Let $Q_0,Q_1\in C([a,b])$ satisfy
$Q_0<Q_1$ in $(a,b)$.
Suppose that $u_0$ and $u_1$ are nontrivial solutions of
\[
u_j''+Q_j(x)u_j=0 \quad \text{in $[a,b]$}
\quad \text{for $j=0,1$.}
\]
If $u_0(c)=u_0(d)=0$ for some $a\le c<d\le b$,
then $u_1$ has a zero in $(c,d)$.
\end{lemma}
We next prove the following.

\begin{proposition}
\label{u:lem:common-cross}
Suppose $f=e^g\in C^2(u_{0},\infty)$ 
satisfies $f(u)>0$, $f'(u)>0$ and $g''(u)\ge0$ for all sufficiently large $u$. In addition, we assume that $g'(u)\to\infty$ as $u\to\infty$ and that
\eqref{o:eq:shrink} holds. Let $y,y_0\in C^2(\rho_{0},\infty)$ be positive singular solutions to \eqref{eqy-uniqueness} with some $\rho_0>0$.
Assume that
\[
 \frac{g(y_0(\rho))}{\rho}\to1 \quad \text{as $\rho \to \infty$} \quad \text{and} \quad
 \frac14e^{-\rho}f'(y_0(\rho))\ge\frac{c}{\rho}
 \quad\text{for any  $\rho$ sufficiently large}
\]
with some $c>0$. Then $y\equiv y_0$ or $y-y_0$
has infinitely many simple zeros as $\rho\to\infty$.
\end{proposition}
\begin{proof}
Suppose that $y\not\equiv y_0$. By the uniqueness of
solutions to the initial value problem, every zero of
$y-y_0$ is simple. Assume to the contrary that $y-y_0$ has no zeros in $(\rho_*,\infty)$ for some sufficiently large $\rho_*>0$. Then, either $y>y_0$ or
$y<y_0$ occurs on $(\rho_*,\infty)$.

First, we consider the case
$y>y_{0}$ for $\rho>\rho_{*}$. Then, 
$z=y-y_0$ satisfies 
\begin{equation}
z''+Qz=0 \quad \text{in $(\rho_{*},\infty)$}
\quad \text{with} \quad Q=\frac{e^{-\rho}}4\frac{f(y)-f(y_0)}{y-y_0}
 \ge\frac{e^{-\rho}}4 f'(y_{0})\ge\frac c\rho.
\end{equation}
For sufficiently large $T>\rho_*$, we have $Q\ge c/(2T)$ on $[T,2T]$, with strict inequality in $(T,2T)$.
Since $\sin(\sqrt{c/(2T)}(\rho-T))$ has consecutive zeros at $T$ and $T+\pi\sqrt{2T/c}<2T$, Lemma \ref{strum} implies that $z$ has a zero in $(T,2T)$, which contradicts $z>0$ on $(\rho_*,\infty)$.

Next, we consider the case $y<y_{0}$ for $\rho>\rho_{*}$. In this case, we set $z=y_0-y>0$. Then, 
we have $z''<0$ for $\rho>\rho_{*}$
by the equation of $z$. Here, we claim that $y'(\rho),y_0'(\rho)\to0$ as $\rho\to\infty$. Indeed,
we have $y''<0$ and thus $y'\ge 0$ for any $\rho>\rho_{*}$. If $y'\to q>0$, we obtain $y\ge \frac{q}{2}\rho$ for any $\rho$ sufficiently large. Hence,
$$
-y''=\frac{1}{4}e^{g(y)-\rho}\ge \frac{1}{4}e^{g'(\frac{q}{4}\rho)(y-\frac{q}{4}\rho)-\rho}\to\infty,
$$
which contradicts the fact that $y'\to q$. Thus, we obtain $y'(\rho)\to0$ as $\rho\to\infty$. By the same argument, we obtain $y_{0}'(\rho)\to0$ as $\rho\to\infty$.

As a result, we deduce that $z'(\rho)\to 0$ as $\rho\to\infty$ and thus $z'>0$ for $\rho>\rho_{*}$. Hence, we have $z>z(\rho_{*})>0$ for $\rho>\rho_{*}$. Thus, by convexity of $g$, we have
\[
 \frac{f(y)}{f(y_0)}
 =e^{g(y)-g(y_0)}\le e^{-z(\rho_{*})g'(y)}\to0 \quad \text{as $\rho\to\infty$.}
\]
Thus, for any fixed $\delta\in(0,1)$ and sufficiently
large $\rho$, $-y''\le\delta(-y_0'')$.
Integrating from $\rho$ to infinity and then in $\rho$
gives $y'\le\delta y_0'$ and $y\le\delta y_0+C_\delta$.
By \eqref{o:eq:shrink}, for some $\vartheta<1$,
\[
 g(y)\le g(\delta y_0+C_\delta)\le\vartheta g(y_0)
 =(\vartheta+o(1))\rho.
\]
We choose $\sigma\in(0,1-\vartheta)$. Then, we have
$-y''\le Ce^{-\sigma\rho}$ and thus
$y'(\rho)\le(C/\sigma)e^{-\sigma\rho}$ for any sufficiently large $\rho$. This implies the boundedness of $y$. Hence, we obtain a contradiction.
\end{proof}
We obtain the following intersection property for singular
solutions satisfying the asymptotic estimate of \eqref{FIRTprofile}.

\begin{corollary}\label{cor:FIRT-intersection}
Assume that $f$ satisfies \eqref{asF2}.
Let $U_1,U_2\in C^2(0,r_0]$ be two distinct radial singular
solutions to \eqref{eqf} with some $r_0>0$.
Suppose that $U_2$ satisfies
\[
 U_2(r)=\widetilde{u}(r)
 +o(f(\widetilde{u}(r))F(\widetilde{u}(r)))
 \quad \text{as $r\to0$},
\]
where $\Tilde{u}$ is as in \eqref{FIRTprofile}.
Then, $U_{2}$ satisfies
\begin{equation*}
\frac{g(U_2)}{\rho}\to1,\qquad
 \frac14e^{-\rho}f'(U_2)
 =\frac{e^{-\rho}}{4F(U_2)}f'(U_2)F(U_2)
 =\frac{1+o(1)}{B\rho}\quad \text{as $\rho\to\infty$}
\end{equation*}
with $\rho=-2\log r$. Moreover,
$U_1$ and $U_2$ intersect infinitely many times
near $r=0$.
\end{corollary}

\begin{proof}
Set $h=fF$ and $\rho=-2\log r$.
Since $h'=f'F-1=o(1)$ as $u\to\infty$, we have
\[
 |h(s)-h(\widetilde{u})|
 \le C|U_2-\widetilde{u}|
 =o(h(\widetilde{u}))
\]
uniformly for $s$ between $U_2$ and $\widetilde{u}$.
Therefore,
\[
 \left|\log\frac{F(U_2)}{F(\widetilde{u})}\right|
 =\left|\int_{\widetilde{u}}^{U_2}\frac{ds}{h(s)}\right|
 \le C\frac{|U_2-\widetilde{u}|}{h(\widetilde{u})}
 =o(1).
\]
Consequently,
\[
 F(U_2)=(1+o(1))F(\widetilde{u})
 =(\frac{B}{4}+o(1))e^{-\rho}(\rho+1).
\]
Combining this with $f'F\to1$ and
$g(u)=-(1+o(1))\log F(u)$ (see Lemma \ref{u:lem:hierarchy}),
we obtain
\[
 \frac{g(U_2)}{\rho}\to1,\qquad
 \frac14e^{-\rho}f'(U_2)
 =\frac{e^{-\rho}}{4F(U_2)}f'(U_2)F(U_2)
 =\frac{1+o(1)}{B\rho}
 \quad\text{as $\rho\to\infty$}.
\]
Thus, by Lemma~\ref{u:lem:hierarchy}, all the
assumptions of Proposition~\ref{u:lem:common-cross}
are satisfied for sufficiently large $\rho$.
The conclusion follows from this proposition.
\end{proof}

\subsection{Analysis of successive excursions of $S$}\label{sec4-2} Throughout this subsection, we assume \eqref{asF1-1} and \eqref{asHweak} with $B\in[1,2)$ and $y\not\equiv y_\infty$.
By Proposition \ref{u:lem:common-cross} with $y_0=y_\infty$, together with \eqref{u:ref:rates}, \eqref{u:ref:linearized},
and Lemma~\ref{u:lem:hierarchy}, 
there exist sequences $a_n, b_n$ such that
\begin{equation*}
a_n\to \infty, \quad 
a_n<b_n<a_{n+1},\quad 
S<0 \quad \text{on $(a_n,b_n)$}, 
\quad S=0 \quad \text{at $x=a_n, b_n$,}\quad S>0 \quad \text{on $(b_n, a_{n+1})$}. 
\end{equation*}
Moreover, by the uniqueness of solutions to the ODE, we obtain 
\begin{equation*}
-S_{x}(a_n)>0,\quad S_{x}(b_n)>0.
\end{equation*}
The purpose of this subsection is to show the following.
\begin{proposition}\label{goodprop}
Assume \eqref{asF1-1} and \eqref{asHweak} with $B<2$ and $y\not\equiv y_{\infty}$. Then, there exists $c_0>0$ so that
\begin{enumerate}
    \item $S_{x}(b_n)=-(1+o(1))S_{x}(a_{n+1})$ and $S_{x}(b_n)\le 1+o(1)$
    as $n\to \infty$.
    \item $|b_n-a_n|=O(1)$ and  $S_{x}(b_n)^2-S_{x}(a_n)^2\ge -c_{0}S_{x}(a_n)^3+o(1)$ as $n\to\infty$.
\end{enumerate}
\end{proposition}
We first introduce the following lemma.

\begin{lemma}
\label{u:lem:positive-transfer}
Assume \eqref{asF1-1} and \eqref{asHweak} with $B<2$ and $y\not\equiv y_{\infty}$.
Then, there exists $C>0$ such that
\begin{align}
\begin{split}
0<e^{a_{n+1}}&-e^{b_n}\le Ce^{b_n/2} \qquad  \text{for all sufficiently large $n$,}\\
(\frac{y'(e^{a_{n+1}})}{y'_{\infty}(e^{a_{n+1}})}-1)^2&=(1+o(1))(\frac{y'(e^{b_n})}{y'_{\infty}(e^{b_n})}-1)^2 \qquad \text{as $n\to\infty$.}
\end{split}
\end{align}
\end{lemma}
\begin{proof}
We set $\alpha_n=e^{b_n}$ and $\beta_n=e^{a_{n+1}}$, and define $z=y-y_\infty$. Then, $z>0$ on $(\alpha_n,\beta_n)$ and $z(\alpha_n)=z(\beta_n)=0$. By \eqref{eqy-uniqueness}, the convexity of $f$ and \eqref{u:ref:linearized}, we obtain
\[
 z''+Q(\rho)z=0,\qquad
 Q(\rho)=\frac{e^{-\rho}}4\frac{f(y)-f(y_\infty)}{y-y_\infty}
 \ge\frac{e^{-\rho}}4f'(y_\infty)
 =\frac{1+o(1)}{B\rho}
 \qquad\text{on $(\alpha_n,\beta_n)$}
\]
for all sufficiently large $n$. The coefficient $Q$ extends continuously to the endpoints. We claim that $\beta_n-\alpha_n\le \pi\sqrt{2B\alpha_n}$ for all sufficiently large $n$. Indeed, if not, we set $z_n=\sin(\sqrt{1/(2B\alpha_n)}(\rho-\alpha_n))$. Then, we have
$$
z_n''+\frac{1}{2B\alpha_n}z_n=0,\quad Q(\rho)\ge\frac{3}{4B\rho}\ge\frac{3}{4B(\alpha_n+\pi\sqrt{2B\alpha_n})}>\frac{1}{2B\alpha_n}\quad \text{on $(\alpha_n,\alpha_n+\pi\sqrt{2B\alpha_n})$}
$$
for all sufficiently large $n$, and $z_n(\alpha_n)=z_n(\alpha_n+\pi\sqrt{2B\alpha_n})=0$. By Lemma \ref{strum}, we deduce that $z$ has a zero in $(\alpha_n,\beta_n)$. This is a contradiction.

We define
\[
 \mathcal{V}(\rho,z)=\frac{e^{-\rho}}4\int_0^z
 [f(y_\infty+s)-f(y_\infty)]\,ds,\qquad
 E(\rho)=\tfrac12(z')^2+\mathcal{V}(\rho,z(\rho)).
\]
Since $z''=-\mathcal{V}_z(\rho,z(\rho))$, we obtain $E'=\mathcal{V}_{\rho}(\rho,z(\rho))$. Thus, we have
\begin{align*}
4e^{\rho}E'&=\int_{0}^{z}[y'_{\infty}(f'(y_{\infty}+s)-f'(y_{\infty}))-(f(y_{\infty}+s)-f(y_{\infty}))] \,ds\\
&=\int_{0}^{z}\int_{y_{\infty}}^{y_{\infty}+s}(\frac{y'_{\infty}f''(t)}{f'(t)}-1)f'(t)\,dt\,ds.
\end{align*}
By \eqref{asF1-1}, \eqref{u:ref:rates} and \eqref{u:ref:upper}, we have
\[
0\le\log\frac{g'(y_\infty+z)}{g'(y_\infty)}
=\int_{y_{\infty}}^{y}\frac{H(t)g'(t)}{g(t)}\,dt\le \frac{C}{g(y_{\infty})}(g(y)-g(y_{\infty}))\le \frac{C\log \rho}{\rho}
\]
for all sufficiently large $\rho$ satisfying $y>y_{\infty}$.
By using this estimate and \eqref{u:ref:rates}, we obtain
\begin{equation*}
y'_{\infty}(\rho)\frac{f''(t)}{f'(t)}=y'_{\infty}(\rho)g'(t)(1+\frac{H(t)}{g(t)})\le g'(y_{\infty}+z)y'_{\infty}(\rho)(1+O(1/\rho))=1+o(\rho^{-1/2})
\end{equation*}
uniformly for $t\in[y_{\infty},y_{\infty}+z]$ and all sufficiently large $\rho$ satisfying $y>y_{\infty}$. On the same set, by $H\ge0$, $g''\ge0$ and \eqref{u:ref:rates}, we have
\[
y'_{\infty}(\rho)\frac{f''(t)}{f'(t)}\ge y'_{\infty}(\rho)g'(y_{\infty})=1+o(\rho^{-1/2}).
\]
By using these estimates and the identity for $E'$, we obtain
$$
|E'(\rho)|\le o(\rho^{-1/2})\frac{e^{-\rho}}4\int_0^z\int_{y_\infty}^{y_\infty+s}f'(t)\,dt\,ds=o(\rho^{-1/2})\mathcal{V}(\rho,z(\rho))\le o(\rho^{-1/2})E(\rho)
$$
for any $\rho\in (\alpha_n,\beta_n)$ and all sufficiently large $n$. Note that $E>0$ on $[\alpha_n,\beta_n]$ and $\beta_n-\alpha_n\le C\sqrt{\alpha_n}$. Thus, we have
\begin{equation*}
\frac{y_{\infty}'(\beta_n)^2}{y_{\infty}'(\alpha_n)^2}\cdot \frac{(y'(\beta_n)/y'_{\infty}(\beta_n)-1)^2}{(y'(\alpha_n)/y'_{\infty}(\alpha_n)-1)^2}=\frac{E(\beta_n)}{E(\alpha_n)}=\exp(\int_{\alpha_n}^{\beta_n}\frac{E'}{E}\,d\rho)=\exp(o(1)\frac{\beta_n-\alpha_n}{\sqrt{\alpha_n}})=1+o(1)
\end{equation*}
as $n\to\infty$.
On the other hand, by \eqref{u:ref:rates} and \eqref{u:Y-shift},
we have
\[
\frac{y_\infty'(\beta_n)^2}{y_\infty'(\alpha_n)^2}
=(1+o(1))\frac{Y'(\beta_n)^2}{Y'(\alpha_n)^2}
=(1+o(1))\exp\left(-2\int_{\alpha_n}^{\beta_n}
\frac{G(\rho)}{\rho}\,d\rho\right)=1+o(1),
\]
where we used $\beta_n/\alpha_n\to1$. As a result, we obtain the desired estimates.
\end{proof}
\begin{proof}[Proof of Proposition \ref{goodprop} (i)]
It follows from the definition of $S$, $a_n$, $b_n$ and \eqref{u:ref:rates} that
\begin{align*}
S_x(b_n)&=\frac{y'(e^{b_n})-y'_{\infty}(e^{b_n})}{Y'(e^{b_n})}=\frac{y'_{\infty}(e^{b_n})}{Y'(e^{b_n})}(\frac{y'}{y'_{\infty}}(e^{b_n})-1)=(1+o(1))(\frac{y'}{y'_{\infty}}(e^{b_n})-1),\\
S_x(a_{n+1})&=\frac{y'(e^{a_{n+1}})-y'_{\infty}(e^{a_{n+1}})}{Y'(e^{a_{n+1}})}=\frac{y'_{\infty}(e^{a_{n+1}})}{Y'(e^{a_{n+1}})}(\frac{y'}{y'_{\infty}}(e^{a_{n+1}})-1)=(1+o(1))(\frac{y'}{y'_{\infty}}(e^{a_{n+1}})-1).
\end{align*}
Using these estimates, Lemma \ref{u:lem:positive-transfer} and the fact that $S_x(a_{n+1})<0$ and $S_x(b_n)>0$, we obtain $S_x(b_n)=-(1+o(1))S_x(a_{n+1})$ as $n\to\infty$. In addition, since $y', y'_{\infty}>0$, we have $S_{x}(a_{n+1})\ge -1+o(1)$. Hence, we obtain the result.
\end{proof}
Next, we prove Proposition \ref{goodprop} (ii).
\begin{proof}[Proof of Proposition \ref{goodprop} (ii).] We divide the proof into the following four steps.

\medskip\noindent
\emph{Step 1. Estimate of $\Phi$.}
Set $\delta=2/B-1>0$ and $\varphi(u)=g(u)/g'(u)$. By Lemma \ref{u:lem:G} and \eqref{u:ref:rates}, we have
\begin{align*}
\varphi'(u)&=1-H(u)\to 1-\frac{1}{B},\quad \frac{\varphi(y_{\infty})}{\rho Y'(\rho)}=\frac{g(y_{\infty})/\rho}{g'(y_{\infty})Y'(\rho)}
\to 1,\\
y_{\infty}-B\rho Y'(\rho)&=(1+o(1))Y-(B-1+o(1))Y\to\infty\quad \text{as $\rho\to\infty$.}
\end{align*}
Thus, uniformly for $-B\le\sigma\le0$, we obtain
\[
 \frac{\varphi(y_\infty+\rho Y'(\rho)\sigma)}{\rho Y'(\rho)}
 =\frac{\varphi(y_\infty)}{\rho Y'(\rho)}+\int_0^\sigma[1-H(y_\infty+\rho Y'(\rho)v)]\,dv
 =1+(1-\frac{1}{B})\sigma+o(1)\ge\frac{\delta B}{2}.
\]
In particular,
\begin{align*}
 \log\frac{g(y_\infty+\rho Y'(\rho)\sigma)}{g(y_\infty)}
 &=\int_0^\sigma\frac{\rho Y'(\rho)}{\varphi(y_\infty+\rho Y'(\rho)v)}\,dv=O(1),\\
 \rho Y'(\rho)g'(y_\infty+\rho Y'(\rho)\sigma)
 &=\frac{\rho Y'(\rho)g(y_\infty+\rho Y'(\rho)\sigma)}{\varphi(y_\infty+\rho Y'(\rho)\sigma)}\ge c\rho \quad \text{with some $c>0$}.
\end{align*}
Consequently, by the monotonicity of $f$ and the definition of $\Phi$, we obtain
\begin{equation}\label{u:scalar:direct-F-bound}
 0<\Phi(x,S)=\exp\left(-\int_0^{-S}\rho Y'(\rho)g'(y_\infty-\rho Y'(\rho)v)\,dv\right)
 \le e^{c e^x\max\{S,-B\}}
\end{equation}
for all sufficiently large $x$ and $S\le0$ in the domain of $\Phi(x,\cdot)$.

\emph{Step 2. Estimate of the depth.}
We set $l_n=b_n-a_n$, $k_n=ce^{a_n}$ and
\begin{align*}
u_n(t)&=-S(b_n-t), \quad \Gamma_n(t)=\Gamma(b_n-t),\quad K_n(t)=K(b_n-t),\quad \delta_n(t)=2\Gamma_n(t)-1;\\
\gamma_n(t)&=[\Gamma(1-\Gamma)+\Gamma_x](b_n-t), \quad \Phi_n(t,u)=\Phi(b_n-t,-u)
\end{align*}
for $t\in [0,l_n]$, where $c>0$ is as in Step 1.
By \eqref{u:scalar:exact} and  Proposition \ref{goodprop} (i), we have
\begin{equation}\label{u:scalar:reverse}
 u_n''+\delta_nu_n'-\gamma_nu_n=-K_n(1-\Phi_n(t,u_n))\quad \text{in $(0,\ell_n)$},\quad u_n(0)=0,\quad u_n'(0)=S_x(b_n)\le1+o(1)
\end{equation}
as $n\to\infty$. Moreover, it follows from \eqref{u:scalar:K} that
\begin{equation}\label{hima}
\delta_n\to\delta, \quad \gamma_n\to\frac{1}{B}(1-\frac{1}{B}),\quad K_n\to\frac{1}{B} \quad \text{ as $n\to\infty$}
\end{equation}
uniformly on $[0,l_n]$. In addition, by \eqref{u:scalar:direct-F-bound}, we have $\Phi_n(t,u)\le e^{-k_nu}$ whenever $0\le u\le B$. Since $(1-e^{-k_nu})/u$ is decreasing in $u>0$, we get
\begin{equation}\label{u:scalar:direct-restoring}
 \frac{K_n(1-\Phi_n(t,u))}{u}-\gamma_n
 \ge K_n\frac{1-e^{-k_nB}}B-\gamma_n
 =\frac{\delta}{B}+o(1)>0\qquad (0<u\le B)
\end{equation}
for all sufficiently large $n$.
We define $t_n$ as the first number satisfying $u_n(t_n)=B$ or $t_n=l_n$. Then,
thanks to \eqref{u:scalar:reverse} and \eqref{u:scalar:direct-restoring}, we have $u_n''<0$
at every critical point of $u_n$ in $(0,t_n)$.

Now, we prove that $t_n=l_n$ for sufficiently large $n$. Assume to the contrary that $t_n<l_n$ by choosing a subsequence if necessary. Then, $u_n'(t)>0$ on $[0,t_n)$ and $u_n(t_n)=B$.

We define the energy
\begin{equation}
 J_n(t)=\frac12u_n'^2+\frac{1}{B}u_n-\frac{1}{2B}(1-\frac{1}{B})u_n^2.
\end{equation}
By \eqref{u:scalar:reverse}, we have
\begin{equation}\label{u:scalar:direct-energy-derivative}
 J_n'=-\delta_nu_n'^2+(\gamma_n-\frac{1}{B}(1-\frac{1}{B}))u_nu_n'+(\frac{1}{B}-K_n)u_n'+K_n\Phi_n(t,u_n)u_n'.
\end{equation}
Therefore, thanks to \eqref{u:scalar:direct-F-bound} and \eqref{hima}, we obtain
\[
 \begin{aligned}
 J_n(t_n)&\le\frac{S_x(b_n)^2}{2}+o(1)\int_0^{t_n}(u_n+1)u_n'\,dt+C\int_0^{t_n}e^{-k_nu_n}u_n'\,dt\\
 &\le\frac{S_x(b_n)^2}{2}+o(1)(B+B^2/2)+\frac C{k_n}\le\frac12+o(1).
 \end{aligned}
\]
On the other hand, we have 
$$
J_n(t_n)\ge1-\frac{B}{2}(1-\frac{1}{B})=\frac{3-B}{2}>\frac12.
$$
This is a contradiction. Thus, we obtain $t_n=l_n$ for sufficiently large $n$. This means that 
\begin{equation}\label{u:scalar:barrier}
 0<u_n(t)<B\qquad \text{in $(0,l_n)$}
\end{equation}
for all sufficiently large $n$.

\emph{Step 3. Proof of $b_n-a_n=O(1)$.}
We set 
\begin{equation*}
v_n(t)=\exp(\frac12\int_0^t\delta_n(s)\,ds)u_n(t).  
\end{equation*}
Then, we can deduce that
\begin{align*}
 &v_n''+\Psi_n(t)v_n=0 \quad 
\text{in $[0,l_n]$,}\quad v_n>0
\quad \text{in
$(0,l_n)$},\quad v_n(0)=v_n(l_n)=0,\\
&\Psi_n(t)=\frac{K_n(1-\Phi_n(t,u_n))}{u_n}-\frac14.
\end{align*}
From \eqref{u:scalar:barrier}, \eqref{u:scalar:direct-restoring} and the fact that
\begin{equation*}
\frac{1-\Phi(x,-u)}{u}\to\Phi_S(x,0)
=\rho Y'(\rho)g'(y_\infty)
\quad \text{as $u\downarrow0$ uniformly on $[a_n,b_n]$},
\end{equation*}

we obtain
\begin{equation*}
\Psi_n\in C^{0}[0,l_n], \qquad
\Psi_n(t)\ge K_n\frac{1-e^{-k_nB}}B-\frac14=\frac1{B^2}-\frac14+o(1). 
\end{equation*}
Set $\kappa_0=(1/B^2-1/4)/2>0$ and
$v_{0}:=\sin(\sqrt{\kappa_0}t)$. Since
\begin{equation*}
    v_{0}''+(\frac{1}{2B^2}-\frac{1}{8})v_0=0 \quad \text{in $\R$}, \quad v_0>0 \quad \text{in $(0,\pi\kappa_0^{-1/2})$},\quad v_0(0)=v_{0}(\pi \kappa_{0}^{-1/2})=0, 
\end{equation*}
it follows from Lemma \ref{strum} that
\begin{equation}
 b_n-a_n=l_n\le\frac\pi{\sqrt{\kappa_0}}
\end{equation}
for all sufficiently large $n$.

\emph{Step 4. Estimate of the slopes.}
By Step 2, we deduce that 
$u_n'$ changes sign exactly once from positive to negative, and $\Phi_n(t,u_n)\le e^{-k_n u_n}$.
Hence, \eqref{u:scalar:barrier} implies that
\[
 \int_0^{\ell_n}|u_n'|\,dt\le2B, \qquad \int_0^{\ell_n}\Phi_n(t,u_n)|u_n'|\,dt\le2\int_0^B e^{-k_ns}\,ds\le\frac2{k_n}.
\]
Since $\frac{1}{B}u-\frac{1}{2B}(1-\frac{1}{B})u^2\ge0$ for $0\le u\le B$, \eqref{u:scalar:direct-energy-derivative} and \eqref{u:scalar:reverse} yield $\tfrac12u_n'(t)^2\le J_n(t)$ and
\begin{align*}
J_n(t)&=
 \tfrac12S_x(b_n)^2-\int_0^t\delta_n(s)u_n'^2\,ds
 +O\left(o(1)\int_0^t(u_n+1)|u_n'|\,ds
 +\int_0^t\Phi_n(s,u_n)|u_n'|\,ds\right)\\
 &=\tfrac12S_x(b_n)^2-\int_0^t\delta_n(s)u_n'^2\,ds+o(1)\le C
\end{align*}
in $[0,l_n]$.
Thus, we have $|u_n'|\le C$ in $[0,l_n]$. Hence, $|u_n''|\le C$ follows from \eqref{u:scalar:reverse}. Moreover, by substituting $t=l_n$, we have
\begin{equation}
 \frac12(S_x(b_n)^2-S_x(a_n)^2)
 =\int_0^{l_n}\delta_n(s)u_n'^2\,ds+o(1)
 \ge(\delta-o(1))\int_0^{l_n}u_n'^2\,ds-o(1).
\end{equation}
Since $|u_n''|\le C$, we have
\[
|u_n'(t)-u_n'(\ell_n)|\le C(\ell_n-t)
\quad\text{for } 0\le t\le\ell_n.
\]
In particular, since $u_n'(\ell_n)=S_x(a_n)<0<u_n'(0)$, we obtain
\[
|S_x(a_n)|\le u_n'(0)-u_n'(\ell_n)\le C\ell_n.
\]
Moreover, for $\ell_n-|S_x(a_n)|/(2C)\le t\le\ell_n$,
we have
\[
u_n'(t)\le S_x(a_n)+C(\ell_n-t)
\le -\frac{|S_x(a_n)|}{2}.
\]
Hence, we get
\[ \int_0^{\ell_n}u_n'^2\,dt\ge\frac{|S_x(a_n)|^3}{8C}\quad \text{and thus}\quad  S_x(b_n)^2-S_x(a_n)^2\ge\frac{\delta}{4C}|S_x(a_n)|^3-o(1)
\]
as $n\to\infty$.
\end{proof}

\subsection{Proof of Theorem \ref{u:prop:unified-profile}}
Thanks to Lemma \ref{u:lem:common-reference}, it is sufficient to consider the case $y\not\equiv y_\infty$. We first claim that $S_x(a_{n})\to 0$ as $n\to\infty$. 
Indeed, we set $H_0=\limsup_{n\to\infty} -S_{x}(a_n)$. Then, there exists a subsequence $n_{j}$ such that $-S_{x}(a_{n_{j}})\to H_0$ as $j\to\infty$. By using Proposition \ref{goodprop}, we have $H_{0}\le 1$ and
\[
-c_0 S_{x}(a_{n_{j}})^3+o(1)\le S_x(b_{n_{j}})^2-S_x(a_{n_j})^2=(1+o(1))S_x(a_{n_j+1})^2-S_{x}(a_{n_j})^2.
\]
Letting $j\to\infty$, we obtain $H_0=0$. Since $S_{x}(a_n)<0$ for all large $n$, we obtain the result.

Next, we prove \eqref{u:unified:profile}.
On a negative excursion
$(a_n,b_n)$, we put $d=y_\infty-y>0$ and $\alpha_n=e^{a_n}$. Then, we can deduce that
\[
 d''=-\frac{e^{-\rho}}4[f(y_\infty)-f(y)]<0,
 \quad d(\alpha_n)=0,\quad d'(\alpha_n)=-S_{x}(a_n)Y'(\alpha_n).
\]
In particular, we have
\begin{equation*}
   0\le d(\rho)\le -S_{x}(a_n)Y'(\alpha_n)(\rho-\alpha_n) \quad \text{for $\rho\in[\alpha_n,e^{b_n}]$.}
\end{equation*}
Moreover, Proposition \ref{goodprop} yields
\begin{equation*}
0\le\log(\rho/\alpha_n)\le\sup_{n\ge 1}|b_n-a_n|<C \quad \text{for $\rho\in[\alpha_n,e^{b_n}]$} \qquad\text{and} \qquad (\log Y')'=-G/\rho.
\end{equation*}
Thus, we have
\[
 \begin{aligned}
 0\le-S(\log\rho)=\frac{d(\rho)}{\rho Y'(\rho)}
 \le -S_{x}(a_n)\frac{Y'(\alpha_n)}{Y'(\rho)}
       \left(1-\frac{\alpha_n}{\rho}\right)\le -S_{x}(a_n)\exp\left(\int_{\alpha_n}^{\rho}
\frac{G(s)}s\,ds\right)
 \le -CS_{x}(a_n)
 \end{aligned}
\]
for $x\in [a_n, b_n]$.
Therefore, we obtain $S(x)\to 0$ as $x\to\infty$ by using \eqref{u:ref:oneside}, which means the first limit of \eqref{u:unified:profile}.
In addition, by using \eqref{u:ref:scale} and \eqref{u:ref:rates}, we have $g(y)/g(y_\infty)\to1$ and thus  $g(y)/\rho\to1$ as $\rho\to\infty$. This completes the proof of \eqref{u:unified:profile}.

Next, we prove \eqref{u:ref:zlocal}. By \eqref{u:ref:rates}, we get
\[
 y(\rho)-Y(\rho)=(y(\rho)-y_\infty(\rho))+(y_\infty(\rho)-Y(\rho))
 =S(\log\rho)\rho Y'(\rho)+O(\log\rho\,Y'(\rho))
 =o(\rho Y'(\rho)).
\]
We fix $0<\delta<1$. By the above estimate and the fact that $Y'\in \mathrm{RV}_{-\frac{1}{B}}$ (see Lemma \ref{u:lem:G}), we have
\begin{align*}
y'(\rho)\le
 \frac{y(\rho)-y((1-\delta)\rho)}{\delta\rho}\le \frac{1}{\delta\rho}\int_{(1-\delta)\rho}^{\rho}Y'(s)\,ds+
 o(\frac{Y'(\rho)}{\delta})\le \frac{Y'(\rho)}{\delta}\int_{1-\delta}^{1}s^{-1/B}\,ds+  o(\frac{Y'(\rho)}{\delta}).
\end{align*}
In the same way, we obtain
\begin{equation*}
   y'(\rho)\ge \frac{y((1+\delta)\rho)-y(\rho)}{\delta\rho}
   =\frac{Y'(\rho)}{\delta}\int_1^{1+\delta}s^{-1/B}\,ds
   +o(\frac{Y'(\rho)}{\delta}).
\end{equation*}
From these estimates, we obtain
\[
 \frac1\delta\int_1^{1+\delta}s^{-1/B}\,ds
\le\liminf_{\rho\to\infty}\frac{y'(\rho)}{Y'(\rho)}
 \le\limsup_{\rho\to\infty}\frac{y'(\rho)}{Y'(\rho)}
 \le\frac1\delta\int_{1-\delta}^1s^{-1/B}\,ds.
\]
By letting $\delta\downarrow0$, we have $y'=(1+o(1)) Y'$ as $\rho\to\infty$. In addition, it follows from Lemma \ref{u:lem:common-reference} and \eqref{u:unified:profile} that
\begin{equation*}
y-y_\infty=o(\rho Y'(\rho)), \quad Y-y_\infty=o(\rho Y'(\rho)).
\end{equation*}
By using \eqref{u:ref:scale}, we obtain
\begin{equation*}
\frac{g'(y)}{g'(Y)}
=\frac{g'(y)}{g'(y_{\infty})}
\cdot\frac{g'(y_{\infty})}{g'(Y)}
=1+o(1) \quad \text{as $\rho\to\infty$}.
\end{equation*}
We recall that $g'(Y)Y'=1$. From the above estimates, we obtain $g'(y)y'\to1$ as $\rho\to\infty$. This completes the proof of \eqref{u:ref:zlocal}.

Finally, we prove \eqref{u:common:start}. By \eqref{u:unified:profile}, \eqref{u:ref:zlocal} and \eqref{u:G-bounds},
we have
\[
w=g(y)-\rho-l=o(t^2),\qquad
 w_t=\frac t2[g'(y)y'-1-l'(\rho)]=o(t).
\]
In addition, it follows from \eqref{eqy-uniqueness} and \eqref{u:ref:zlocal} that
\[
 \frac{d}{d\rho}\log(-y'')=g'(y)y'-1=o(1) \quad \text{
 and thus}
 \quad\frac{-y''(\rho+s)}{-y''(\rho)}
 =\exp\left(\int_\rho^{\rho+s}(g'(y)y'-1)\,dv\right)
 =1+o(1)
\]
uniformly for $0\le s\le1$. Hence, by \eqref{u:ref:zlocal} and the fact that $Y'(\rho+1)/Y'(\rho)\to1$ (see Lemma \ref{u:lem:G}), we obtain
\begin{align*}
   -y''(\rho)=(1+o(1))\int_\rho^{\rho+1}-y''(v)\,dv
 &=(1+o(1))[y'(\rho)-y'(\rho+1)]\\
 &=(1+o(1))Y'(\rho)-(1+o(1))Y'(\rho+1)=o(Y'(\rho)).
\end{align*}
Therefore, by the definition of $l$ and \eqref{eqy-uniqueness}, we obtain
\[
 e^{w(t)}=e^{g(y)-\rho-l(\rho)}
 =\frac{\rho(-y''(\rho))}{G(\rho)Y'(\rho)}
 =o(\rho)=o(t^2).
\]
Hence, we get \eqref{u:common:start}.
\qed

\section{Uniqueness of singular solutions}

The purpose of this section is to prove Theorem~\ref{mainthm-1} (i). We introduce the following uniqueness result.
\begin{proposition}\label{uniqueprop}
Assume \eqref{asF1}. Let $w_{1},w_{2}\in C^2(t_0,\infty)$ be solutions of \eqref{u:w-potential-exact} satisfying \eqref{u:w-virial-final}. Then, $w_1=w_2$ for all sufficiently large $t$.
\end{proposition}
Theorem \ref{mainthm-1} (i) directly follows from Theorem \ref{u:prop:unified-profile}, Proposition \ref{uniqueprop}
and Lemma \ref{u:lem:virial} as follows.

\begin{proof}[Proof of Theorem \ref{mainthm-1} (i)]
Let $U_{1}, U_{2}\in C^2(0,r_0]$ be radial singular solutions of \eqref{eqf} with some $r_0>0$. By Lemma \ref{u:lem:hierarchy}, we have \eqref{asHweak}.
From Theorem \ref{u:prop:unified-profile} and Lemma \ref{u:lem:virial},
we deduce that $w_i\in C^2(t_{0},\infty)$ satisfies \eqref{u:w-potential-exact} and
\eqref{u:w-virial-final},
where $w_{i}=g(y_{i}(\rho))-\rho-l(\rho)$ and $y_{i}(\rho)=U_{i}(r)$ with $i=1,2$, $\rho=-2\log r$. Therefore, by Proposition \ref{uniqueprop},
we obtain $w_{1}=w_{2}$ for all sufficiently large $t$. This implies that $U_1=U_2$ for all sufficiently small $r$. Thus, the result follows from the uniqueness of solutions to an ODE. The existence 
and the asymptotic estimate \eqref{maineq-1} of a singular solution follow from Theorem \ref{asythm}.
\end{proof}
In the following, we prove Proposition \ref{uniqueprop}. Thanks to Lemma \ref{u:lem:virial} and Theorem \ref{u:prop:unified-profile}, we obtain \eqref{u:w-virial-final}. However, the estimate \eqref{u:w-virial-final} is too weak to establish the monotonicity of an energy functional for
$w_1-w_2$ by treating the quadratic
term in the expansion of $e^w-1$ as a small perturbation.
This makes a direct proof of uniqueness difficult.
To eliminate the quadratic terms, we introduce
the following change of variables:
$$
\widehat{w}_{i}=w_i+\frac{w_i^2}{6}+\frac{w_{i,t}^2}{3G(t^2/4)}, \quad \widehat{p}_{i}=w_{i,t}-\frac{w_{i}w_{i,t}}{3}.
$$
Then, since
$$
w_{i,tt}=\frac{1+4G(t^2/4)}{t} w_{i,t}-G(t^2/4)(e^{w_i}-1)+\mathcal F(t,w_i,w_{i,t}),
$$
$\widehat{w}_{i}$ and $\widehat{p}_{i}$ satisfy
\begin{equation*}
\widehat{w}_{i}'=\widehat{p}_{i}+R_{i,1},\quad \widehat{p}_{i}'=\frac{1+4G(t^2/4)}{t}\widehat{p}_{i}-G(t^2/4)\widehat{w}_{i}+R_{i,2},
\end{equation*}
where
\begin{equation}
\begin{aligned}
R_{i,1}(t)=&\left(\frac{2(1+4G(t^2/4))}{3tG(t^2/4)}-\frac{tG'(t^2/4)}{6G(t^2/4)^2}\right)w_{i,t}^2
 -\frac13w_{i}^{2}w_{i,t}-\frac23 w_{i,t}N(w_{i})+\frac{2w_{i,t}}{3G(t^2/4)}\mathcal F(t,w_{i},w_{i,t}),\\
R_{i,2}(t)=&G(t^2/4)\left(\frac16w_{i}^3-(1-\frac{w_{i}}{3})N(w_{i})\right)
    +(1-\frac {w_{i}}{3})\mathcal F(t,w_i,w_{i,t}) \quad \text{with} \quad N(w)=e^w-1-w-\frac{w^2}{2}.
\end{aligned}
\end{equation}
Then, we obtain the following lemma.
\begin{lemma}\label{u:lem:nf-difference}
Under the assumptions of Proposition \ref{uniqueprop},
we define $\Delta R_{i}:=R_{1,i}-R_{2,i}$, $d=\widehat{w}_{1}-\widehat{w}_2$ and $v=\widehat{p}_{1}-\widehat{p}_2$. Then,
\begin{equation}\label{eq-dv}
|d|+|v|=(1+o(1))(|w_1-w_2|+|w_{1,t}-w_{2,t}|),\qquad
|\Delta R_{1}|+|\Delta R_{2}|=O\left(\frac{(\log t)^2}{t^2}(|v|+|d|)\right) \quad \text{as $t\to\infty$.}
\end{equation}
\end{lemma}
\begin{proof}
We set $p_i=w_{i,t}$ and $\mathcal F_i=\mathcal F(t,w_i,p_i)$ for $i=1,2$. By Lemmas \ref{u:lem:G}, \ref{u:lem:F} and \eqref{u:w-virial-final}, we have
\begin{equation}\label{u:nf:basic}
 \begin{gathered}
 |w_i|+|p_i|=O(\frac{\log t}{t}),\quad \frac{2(1+4G(t^2/4))}{3tG(t^2/4)}-\frac{tG'(t^2/4)}{6G(t^2/4)^2}=O(t^{-1}) \quad \text{as $t\to\infty$,}\\
 G(t^2/4)=\frac{1+o(1)}{B},\quad t^2G'(t^2/4)=o(1) \quad \text{as $t\to\infty$,} \\
 |\mathcal F|+|\mathcal F_w|+|\mathcal F_p|
 \le C\frac{\log t}{t^2}\qquad \text{as $t\to\infty$ uniformly on $|w|, |p|\le C\log t/t$.}
 \end{gathered}
 \end{equation}
Hence, we obtain
 \[
 d-(w_1-w_2)=o(1)(w_1-w_2)
   +o(1)(w_{1,t}-w_{2,t}), \quad  v-(w_{1,t}-w_{2,t})=o(1)(w_1-w_2)+o(1)(w_{1,t}-w_{2,t})
\]
as $t\to \infty$.
This implies the first assertion of \eqref{eq-dv}. Moreover, since
$|N(w)|\le C|w|^3$ and $|N'(w)|\le Cw^2$ for all $|w|<1$, we get
\[
\begin{aligned}
 &|p_1^2-p_2^2|\le C\frac{\log t}{t}(|d|+|v|),\quad
 |w_1^2p_1-w_2^2p_2|\le C(\frac{\log t}{t})^2(|d|+|v|), \\
 &|p_1N(w_1)-p_2N(w_2)|\le C(\frac{\log t}{t})^3(|d|+|v|), \quad |w_1^3-w_2^3|\le C(\frac{\log t}{t})^2(|d|+|v|),\\
 &|p_1\mathcal F_1-p_2\mathcal F_2|
   \le C(\log t)t^{-2}(|d|+|v|), \quad
 |(1-w_1/3)\mathcal F_1-(1-w_2/3)\mathcal F_2| \le C(\log t)t^{-2}(|d|+|v|),\\
  &|(1-w_1/3)N(w_1)-(1-w_2/3)N(w_2)|\le C(\frac{\log t}{t})^2(|d|+|v|).
\end{aligned}
\]
The second assertion of \eqref{eq-dv} follows from the above estimates and \eqref{u:nf:basic}.
\end{proof}
The estimates in Lemma \ref{u:lem:nf-difference}
are sufficient to establish the monotonicity of
an energy functional for the transformed difference system. We now prove 
Proposition \ref{uniqueprop}.

\begin{proof}[Proof of Proposition \ref{uniqueprop}]
By Lemma \ref{u:lem:nf-difference}, we have
\begin{equation}\label{u:nf:diff}
 d'=v+\Delta R_{1},\qquad v'=\frac{1+4G(t^2/4)}{t}v-G(t^2/4)d+\Delta R_2,\qquad
 |\Delta R_{1}|+|\Delta R_{2}|\le C\frac{(\log t)^2}{t^2}(|d|+|v|).
\end{equation}
We define
\begin{equation*}
J=E-\frac{\gamma dv}{t} \quad \text{with}\quad
E=\frac{v^2+G(t^2/4)d^2}{2} \quad\text{and}\quad  \gamma= \frac{1+4/B}{2}.
\end{equation*}
We remark that $J=(1+O(t^{-1}))E\simeq d^2+v^2$ as $t\to\infty$ by using $G(t^2/4)\to 1/B>0$.
In addition, by using \eqref{u:nf:diff}, we obtain
\begin{align*}
 E'&=\frac{1+4G(t^2/4)}{t}v^2+\frac{t}{4} G'(t^2/4)d^2+v\Delta R_2+G(t^2/4)d \Delta R_1,\\
 (dv)'&=v^2+\frac{1+4G(t^2/4)}{t} dv-G(t^2/4)d^2+v\Delta R_1+d\Delta R_2.
\end{align*}
Hence, by using \eqref{u:nf:diff} and \eqref{u:nf:basic}, we have
\begin{align*}
 J'&=\left(\frac{1-\gamma+4G(t^2/4)}{t}\right)v^2
   +\left(\frac{tG'(t^2/4)}{4}+\frac{\gamma G(t^2/4)}t\right)d^2
   -\frac{4\gamma G(t^2/4)}{t^2}dv
   \\
   &\qquad+\left(v-\frac{\gamma d}t\right)\Delta R_2
   +\left(G(t^2/4)d-\frac{\gamma v}t\right)\Delta R_1\\
   &\ge \frac{\gamma+o(1)}t v^2
    +\frac{\gamma+o(1)}{Bt} d^2
    \ge\frac{c_0}tJ
\end{align*}
with some $c_0>0$.
By \eqref{u:nf:basic} and \eqref{eq-dv}, we have $J(t)\to0$ as $t\to\infty$. If $J(T)>0$ for some sufficiently large $T>0$,
then $J(t)\ge J(T)(t/T)^{c_0}\to\infty$. It is
a contradiction. Thus, $d=v=0$ for all sufficiently large $t$. By \eqref{eq-dv}, we obtain $w_1=w_2$ for all sufficiently large $t$.
\end{proof}

\section{Infinite multiplicity of singular solutions}\label{sec:infinite-multiplicity}
In this section, we prove Theorem \ref{mainthm-1} (ii). The key idea is to construct the nonlinearity $f$
indirectly by prescribing a suitable function appearing
in a transformed equation. Throughout this section, $B\ge1$ is fixed, and $C$ denotes a positive constant depending only on $B$, whose value may change from line to line unless otherwise stated.
\subsection{Idea of the construction}
We first employ a variant of the transformation introduced by Fujishima, Ioku, Ruf, and Terraneo \cite{FIRT,FIRT26}. Let $U$ be a radial singular solution of \eqref{eqf} and suppose that $f$ satisfies \eqref{asF2}. We define 
\begin{equation}
V(\rho):=-\log F(U(r)),\qquad \rho:=-2\log r,
\end{equation}
and
\begin{equation}\label{defk}
k(V):=f'(\Psi(V))F(\Psi(V))-1,\qquad
\Psi(s):=F^{-1}(e^{-s}).
\end{equation}
Then,
\begin{equation}\label{relation:psi-u}
\Psi(V(\rho))=U(r).
\end{equation}
Moreover, the equation \eqref{eqf} is transformed to
\begin{equation*}
V''+k(V)V'^2+\frac{1}{4}e^{V-\rho}=0 \quad \text{in $(\rho_{0},\infty)$ with some $\rho_0>0$}.
\end{equation*}
In view of the asymptotic behavior stated in Theorem \ref{mainthm-1} (ii), we introduce
\begin{equation}\label{eq:V0}
V_0(\rho):=-\log F(\widetilde u(r))
=\rho-\log(\rho+1)+\log\frac4B
\end{equation}
and set
\begin{equation}\label{eq:v-V}
    v(t)=V(\rho)-V_{0}(\rho),\quad \rho=\frac{t^2}{4}.
\end{equation}
We define $D_0$ by
\begin{equation}\label{eq:D-defect}
V_{0}''+k(V_0)V_{0}'^{2}+\frac14e^{V_0-\rho}
=\frac{D_0(2\sqrt\rho)}{B\rho} \quad \text{in $(\rho_1,\infty)$} \quad
\text{with some $\rho_1>0$}.
\end{equation}
Equivalently, $D_0$ and $k$ are related by
\begin{equation}\label{eq:D-k}
k(V_0(\rho))
=\frac{(\rho+1)^2}{B\rho^3}D_0(2\sqrt{\rho})
-\frac{\rho+1}{B\rho^2}-\frac1{\rho^2}.
\end{equation}
Hence, $v\in C^2(t_1,\infty)$ satisfies the following equation
\begin{equation}\label{eq:v-equation}
v''-\frac{1+4/B}{t}v'+\frac{1}{B}(e^v-1+D_0(t))
=\mathcal R_0(t,v,v') \quad \text{in $(t_1,\infty)$ with some $t_1>0$,}
\end{equation}
where
\begin{align*}
\mathcal R_0(t,v,p)
=\frac{e^v-1}{B(\rho+1)}
-\frac{\rho^3}{(\rho+1)^2}\bigl(k(V_0+v)-k(V_0)\bigr)
-\left(\frac{\rho t}{\rho+1}k(V_0+v)+\frac4{Bt}\right)p
-k(V_0+v)p^2.
\end{align*}
The key idea of our construction is to reverse this process. More precisely, we first prescribe $D_0$ so 
that \eqref{eq:v-equation} admits infinitely many 
solutions $v$ with the desired asymptotic behavior. Then, we recover $k$ and $f$ from \eqref{eq:D-k} and 
\eqref{defk}. We also recover $V$ and $U$ from \eqref{eq:v-V} and \eqref{relation:psi-u}. 
The following lemma specifies the conditions on $D_0$
and the asymptotic estimates for $v$
needed to carry out this strategy.

\begin{lemma}\label{lem:FIRT-D}
Let $B\ge1$ and let $D_0\in C^1([t_0,\infty))$ for some $t_0>0$. 
Assume that $D_0$ satisfies
\begin{equation}\label{eq:D-condition}
D_0(t)\to0,\qquad tD_0'(t)\to0
\quad\text{as }t\to\infty, \quad \text{and} \quad \int_{t_0}^\infty\frac{|D_0(t)|}{t}\,dt<\infty.
\end{equation}
Then, there exists $f\in C^2([u_0,\infty))$ for some $u_0>0$ satisfying \eqref{asF2} such that the following hold.
\begin{enumerate}
    \item The function $k\in C^1([-\log F(u_0),\infty))$ defined by \eqref{defk} satisfies \eqref{eq:D-k} and
\begin{equation*}
\Psi''(V_0(\rho))=k(V_0(\rho))\Psi'(V_0(\rho))
\end{equation*}
for all sufficiently large $\rho$, and
\begin{equation*}
   \rho k(V_0(\rho))\to -1/B,\quad \rho^2 k'(V_{0}(\rho))\to 1/B \quad \text{as $\rho\to\infty$}. 
\end{equation*}
\item If $D_{0}\in C^{\infty}([t_0,\infty))$, then $f\in C^{\infty}([u_0,\infty))$.
\item  We have
\begin{equation}\label{relation:DR}
\mathcal{D}(t)=O(R(r)) \quad \text{as $r\to 0$},
\end{equation} 
where $t=2\sqrt{-2\log r}$, $R$ is as in \eqref{defR} and
\begin{equation}\label{eq:D-tail}
\mathcal D(t):=
\sup_{s\ge t}\bigl(|D_0(s)|+s|D_0'(s)|\bigr).
\end{equation}
\item  Let $v_{1}, v_{2}\in C^2([t_1,\infty))$ be solutions 
of \eqref{eq:v-equation} with some $t_1>0$. Suppose that both $v=v_{1}$ and $v=v_2$ satisfy
\begin{equation}\label{eq:v-target}
v(t)=O(\mathcal D(t))
\quad\text{as }t\to\infty.
\end{equation}
Then, \eqref{eqf} admits radial singular solutions $U_{1},U_{2}\in C^{2}(0,r_0]$ with some $r_0>0$. Moreover, both $U=U_{1}$ and $U=U_2$ satisfy
\begin{equation}\label{eq:FIRT-asymptotics}
U(r)=\widetilde u(r)
+O\left(
f(\widetilde u(r))F(\widetilde u(r))R(r)
\right)\quad \text{as $r\to0$.}
\end{equation}
If $v_1\not\equiv v_2$, then $U_{1}$ and $U_2$ intersect infinitely many times near $r=0$.
\end{enumerate}
\end{lemma}

In view of Lemma \ref{lem:FIRT-D}, our main task is
to choose $D_0$ satisfying \eqref{eq:D-condition}
so that \eqref{eq:v-equation} admits infinitely many
solutions satisfying \eqref{eq:v-target}. 
Our idea is to determine $D_0\in C^{\infty}([t_0,\infty))$ so that a carefully
chosen function $q_0$ solves the equation obtained
from \eqref{eq:v-equation} by setting $\mathcal R_0=0$. More precisely, we set
\begin{equation}\label{eq:D0-choice}
D_0(t):=-B
\left(q_0''-\frac{(1+4/B)}{t}q_0'
+\frac1B(e^{q_0}-1)\right)
\end{equation}
and
\begin{equation}
q_0(t):=Q(A(t),\theta(t)),\qquad A(t)=t^{-2/5}, \qquad
\theta(t):=\omega t
-\frac{5}{24B^{1/2}}t^{1/5}
-\log t, 
\end{equation}
where 
\begin{equation}\label{eq:Q}
\omega=\frac{1}{\sqrt{B}},\qquad 
Q(a,\theta)=a\cos \theta +a^2(-\frac{1}{4}+\frac{\cos 2\theta}{12})+\frac{a^3\cos3\theta}{96}.
\end{equation}
We note that
\begin{equation}
\theta'(t)=\Omega(A(t))-\frac{1}{t},
\qquad \Omega(a):= B^{-1/2}\left(1-\frac{a^2}{24}\right).
\end{equation}
By the definition of $D_0$, we have
\begin{equation}\label{eq:q0}
q_0''-\frac{\gamma}{t}q_0'
+\omega^2(e^{q_0}-1+D_0)=0,\qquad \gamma=1+4/B.
\end{equation}
There are two important reasons for this choice of $q_0$. 
First, the functions $Q$ and $\Omega$ are chosen
so that
\begin{equation}\label{eq:profile-defect}
\Omega(a)^2Q_{\theta\theta}(a,\theta)
+\omega^2(e^{Q(a,\theta)}-1)=O(a^4)
\end{equation}
as $a\to0$, uniformly in $\theta$.
This cancellation yields \eqref{eq:D-condition} and $\mathcal D(t)\simeq A(t)$ as $t\to\infty$ (see Lemma \ref{lem:D0} in Appendix \ref{app:nonunique}). As a result, we can reconstruct $f\in C^{\infty}(u_0,\infty)$ satisfying \eqref{asF2} by Lemma \ref{lem:FIRT-D}.

Second, the amplitude and phase of $q_0$ are chosen
so that a stable direction emerges in the linearized
equation around $q_0$.
Indeed, setting $z:=v-q_0$ and subtracting
\eqref{eq:q0} from \eqref{eq:v-equation}, we obtain
\[
z''-\frac{(1+4/B)}{t}z'+\omega^2 e^{q_0}z
=g_0(t)+\mathcal{N}(t,z,z'),
\]
where
\begin{align*}
g_0(t):=\mathcal{R}_{0}(t,q_0,q_0'),\quad
\mathcal{N}(t,z,p):=\mathcal{R}_{0}(t,q_0+z,q_0'+p)
-\mathcal{R}_{0}(t,q_0,q_0')-\omega^2
e^{q_0}(e^z-1-z).
\end{align*}
Setting 
\[
\mu:=\frac{(1+4/B)}{2},\qquad
\chi:=\mu(\mu+1),\qquad
p:=z'-\frac{\mu}{t}z,
\]
we rewrite the equation as
\begin{equation}\label{eq:wp-system}
\frac{d}{dt}
\begin{pmatrix}z\\p\end{pmatrix}
=M(t)\begin{pmatrix}z\\p\end{pmatrix}
+\begin{pmatrix}
0\\
g_0(t)+\mathcal N(t,z,p+\mu z/t)
\end{pmatrix},
\end{equation}
where
\[
M(t):=
\begin{pmatrix}
\mu/t&1\\
-\omega^2e^{q_0}+\chi/t^2&\mu/t
\end{pmatrix}.
\]
To reveal the stable direction, we introduce
the change of variables
\[
\begin{pmatrix}z\\p\end{pmatrix}
=\mathfrak{B}(t)Z,\qquad
\mathfrak{B}(t):=
\bigl(\Xi_a(A,\theta),\sqrt t\Xi_\theta(A,\theta)\bigr)=
\begin{pmatrix}
Q_a & \sqrt{t}Q_\theta\\
\Omega'Q_\theta+\Omega Q_{a\theta}
& \sqrt{t}\Omega Q_{\theta\theta}
\end{pmatrix},
\]
where
\[
\Xi(a,\theta):=
\begin{pmatrix}
Q(a,\theta)\\
\Omega(a)Q_\theta(a,\theta)
\end{pmatrix}
\]
is the leading-order approximation to $(q_{0}(t), q_{0}'(t))^{T}$ when evaluated at $(A(t),\theta(t))$. 
The vectors $\Xi_a$ and $\Xi_\theta$ describe variations
in the amplitude and phase of the reference profile $q_0$,
respectively.

Since $\mathfrak B(t)$ is invertible for all sufficiently
large $t$ (see Lemma \ref{lem:matrix} below),
\eqref{eq:wp-system} becomes
\begin{equation}\label{eq:Z-equation}
Z'=K(t)Z+\mathfrak{B}(t)^{-1}
\begin{pmatrix}
0\\
g_0(t)+\mathcal N(t,z,p+\mu z/t)
\end{pmatrix},
\end{equation}
where
\[
K(t):=\mathfrak{B}(t)^{-1}
\bigl(M(t)\mathfrak{B}(t)-\mathfrak{B}'(t)\bigr).
\]
The following lemma describes the asymptotic behavior of $K(t)$.
\begin{lemma}\label{lem:matrix}
For all sufficiently large $t$, the matrix $\mathfrak B$ is invertible and
\begin{equation}\label{eq:detB}
\det\mathfrak B=-\omega A\sqrt t\,(1+O(A)).
\end{equation}
Moreover,
\begin{equation}\label{eq:boundB}
|\mathfrak B|\le CA\sqrt t,\qquad |\mathfrak B^{-1}|\le C.
\end{equation}
Set
\[
 K_0:=\begin{pmatrix}0&-1\\-\omega/12&0\end{pmatrix},\qquad
 E_K(t):=t^{9/10}K(t)-K_0.
\]
Then
\begin{equation}\label{eq:Kfinal}
 K(t)=t^{-9/10}(K_0+E_K(t)),\qquad |E_K(t)|\le Ct^{-1/10}.
\end{equation}
\end{lemma}
The constant matrix $K_0$ in \eqref{eq:Kfinal} has two
eigenvalues $\pm\sqrt{\omega/12}$ of opposite signs.
We stress that a stable direction emerges despite the presence
of the anti-damping term in the original equation.
We exploit this direction to construct
a one-parameter family of solutions of
\eqref{eq:v-equation} satisfying \eqref{eq:v-target}
by a contraction argument.
In the following subsections, we prove Lemmas
\ref{lem:FIRT-D} and \ref{lem:matrix} and complete
the proof of Theorem \ref{mainthm-1} (ii).

\subsection{Proofs of Lemmas \ref{lem:FIRT-D} and \ref{lem:matrix}}

\begin{proof}[Proof of Lemma \ref{lem:FIRT-D}] We divide the proof into the following five steps. 

\medskip\noindent
\emph{Step 1. Construction of $f$.}
We fix $u_0>0$ and choose $\rho_0>t_{0}^2/4$ sufficiently large.
Since $V_0'(\rho)=\rho/(\rho+1)>0$ and $V_0(\rho)\to\infty$, we can define $k\in C^1([V_0(\rho_0),\infty))$ by \eqref{eq:D-k}. We set
\begin{equation}\label{eq:FI-reconstruction}
 \Psi(V):=u_0+\int_{V_0(\rho_0)}^V
 \exp\left(\int_{V_0(\rho_0)}^s k(\xi)\,d\xi\right)ds
 \quad\text{for $V\ge V_0(\rho_0)$}.
\end{equation}
Then $\Psi\in C^3([V_0(\rho_0),\infty))$, $\Psi'>0$ and $\Psi''=k\Psi'$.
To define $f$ on $[u_0,\infty)$, we first show that $\Psi(V)\to\infty$ as $V\to\infty$.
By \eqref{eq:D-k}, we have
\begin{align*}
 \frac{d}{d\rho}\log\left(\frac{d}{d\rho}\Psi(V_0(\rho))\right)
 &=\frac{V_0''}{V_0'}+k(V_0)V_0'
 =\frac{\rho+1}{B\rho^2}D_0(2\sqrt\rho)-\frac1{B\rho}.
\end{align*}
Since $\Psi'(V_0(\rho_0))=1$, integrating this identity gives
\[
 \frac{d}{d\rho}\Psi(V_0(\rho))
 =\frac{\rho_0}{\rho_0+1}\left(\frac{\rho}{\rho_0}\right)^{-1/B}
 \exp\left(\frac1B\int_{\rho_0}^{\rho}
 \frac{s+1}{s^2}D_0(2\sqrt{s})\,ds\right).
\]
Moreover, by \eqref{eq:D-condition},
\[
 \int_{\rho_0}^\infty\frac{s+1}{s^2}|D_0(2\sqrt{s})|\,ds
 =2\int_{2\sqrt{\rho_0}}^\infty\left(\frac1t+\frac4{t^3}\right)|D_0(t)|\,dt<\infty.
\]
Hence, there exists $C_0>0$ depending only on $B$, $D_0$ and $\rho_0$ such that
\[
 \frac{d}{d\rho}\Psi(V_0(\rho))\ge C_0\rho^{-1/B}
 \quad\text{for $\rho\ge\rho_0$}.
\]
Since $B\ge1$, integration gives $\Psi(V_0(\rho))\to\infty$ as $\rho\to\infty$, and thus $\Psi(V)\to\infty$ as $V\to\infty$.
Therefore, $\Psi$ is a bijection from $[V_0(\rho_0),\infty)$ onto $[u_0,\infty)$, and we define a positive function $f\in C^2([u_0,\infty))$ by
\begin{equation*}
 f(u):=e^{\Psi^{-1}(u)}\Psi'(\Psi^{-1}(u))\quad\text{for $u\ge u_0$},
 \qquad\text{i.e.,}\quad f(\Psi(V))=e^V\Psi'(V).
\end{equation*}

\medskip\noindent\emph{Step 2. Verification of \eqref{asF2} and proof of (i).}
By the definition of $f$, we have
\begin{equation}\label{Fconfirm}
 F(\Psi(V))=\int_V^\infty\frac{\Psi'(s)}{f(\Psi(s))}\,ds
 =\int_V^\infty e^{-s}\,ds=e^{-V}.
\end{equation}
In particular, $F(u_0)<\infty$, $V_0(\rho_0)=-\log F(u_0)$ and $\Psi(V)=F^{-1}(e^{-V})$.
Moreover, since $\Psi''=k\Psi'$, differentiating $f(\Psi(V))=e^V\Psi'(V)$ yields
\[
 f'(\Psi(V))=e^V(1+k(V)),\qquad
 f''(\Psi(V))=\frac{e^V}{\Psi'(V)}(1+k(V)+k'(V)).
\]
It follows from \eqref{Fconfirm} that $f'(\Psi(V))F(\Psi(V))-1=k(V)$.
Thus, the functions $\Psi$ and $k$ constructed above coincide with those in \eqref{defk}, and the reconstructed $f$ realizes the prescribed $D_0$ through \eqref{eq:D-k}.

We next show the limits in (i). Differentiating \eqref{eq:D-k} with respect to $\rho$ and using $V_0'=\rho/(\rho+1)$ and $dt/d\rho=2/t$, we obtain
\begin{equation}\label{eq:FI-kprime}
\begin{aligned}
 k'(V_0)&=-\frac{(\rho+1)^2(\rho+3)}{B\rho^5}D_0(t)
 +\frac{2(\rho+1)^3}{Bt\rho^4}D_0'(t)
 +\frac{\rho+1}{B\rho^3}+\frac{2(B+1)(\rho+1)}{B\rho^4}.
\end{aligned}
\end{equation}
By \eqref{eq:D-k} and \eqref{eq:FI-kprime}, we have
\begin{align*}
 \rho k(V_0)=-\frac1B+O(|D_0(t)|+\rho^{-1}),\qquad
 \rho^2 k'(V_0)=\frac1B+O(|D_0(t)|+t|D_0'(t)|+\rho^{-1}).
\end{align*}
Thus, \eqref{eq:D-condition} implies $\rho k(V_0(\rho))\to-1/B$ and $\rho^2 k'(V_0(\rho))\to1/B$ as $\rho\to\infty$. This proves (i).
In particular, $k,k'\to0$ as $V\to\infty$. Choosing $\rho_0$ sufficiently large, we thus have $f'>0$ and $f''>0$ on $[u_0,\infty)$.
Furthermore, by \eqref{Fconfirm} and the formulas for $f'$ and $f''$, we have
\begin{equation}\label{B-1-2-condition}
 \frac1{B_1[f](u)}=-Vk(V),\qquad
 \frac1{B_2[f](u)}=V^2(1+k(V))\left(\frac{1+k(V)+k'(V)}{1+k(V)}-1\right)=V^2k'(V)
\end{equation}
with $u=\Psi(V)$ for all sufficiently large $V$.
Since $V_0(\rho)=(1+o(1))\rho$ and $\Psi(V_0(\rho))\to\infty$ as $\rho\to\infty$, the limits in (i) yield
\[
 f'(u)F(u)\to1,\qquad B_2[f](u)\to B\quad\text{as $u\to\infty$}.
\]
Thus, $f$ satisfies \eqref{asF2}.

\medskip\noindent\emph{Step 3. Proof of (ii).}
If $D_0\in C^\infty([t_0,\infty))$, then $k\in C^\infty([V_0(\rho_0),\infty))$ by \eqref{eq:D-k} and the smoothness of the inverse of $V_0$.
By \eqref{eq:FI-reconstruction}, $\Psi\in C^\infty([V_0(\rho_0),\infty))$. Since $\Psi'>0$, its inverse is smooth and the definition of $f$ gives $f\in C^\infty([u_0,\infty))$.

\medskip\noindent\emph{Step 4. Proof of (iii).}
Let $F_0$ and $k_0$ be the counterparts of $F$ and $k$ for the model nonlinearity $f_0$ in Theorem \ref{FIRTthm}.
By the explicit expressions for $f_0$ and $\widetilde u_0$, we have
\[
 F_0(\widetilde u_0)=\frac B4\int_\rho^\infty s e^{-s}\,ds=\frac B4 e^{-\rho}(\rho+1),\qquad
 -\log F_0(\widetilde u_0)=-\log F(\widetilde u)=V_0(\rho).
\]
Moreover, we have
\[
 V_0''+k_0(V_0)(V_0')^2+\frac14e^{V_0-\rho}=0.
\]
Hence, the corresponding $D_0$ vanishes identically by \eqref{eq:D-defect}. Thus, by \eqref{eq:D-k} and \eqref{eq:FI-kprime}, 
we obtain
\begin{align*}
 k(V_0)-k_0(V_0)=\frac{(\rho+1)^2}{B\rho^3}D_0(t),\qquad 
 k'(V_0)-k_0'(V_0)=-\frac{(\rho+1)^2(\rho+3)}{B\rho^5}D_0(t)
 +\frac{2(\rho+1)^3}{Bt\rho^4}D_0'(t).
\end{align*}
Hence, by \eqref{B-1-2-condition} and $V_0(\rho)=(1+o(1))\rho$, we have
\begin{align*}
 \frac1{B_1[f](\widetilde u)}-\frac1{B_1[f_0](\widetilde u_0)}
 &=-V_0(k(V_0)-k_0(V_0))=-\left(\frac1B+o(1)\right)D_0(t),\\
 \frac1{B_2[f](\widetilde u)}-\frac1{B_2[f_0](\widetilde u_0)}
 &=V_0^2(k'(V_0)-k_0'(V_0))=\left(\frac1{2B}+o(1)\right)tD_0'(t)-\left(\frac1B+o(1)\right)D_0(t).
\end{align*}
It follows that
\[
 |D_0(t)|+t|D_0'(t)|\le C\left(\left|\frac1{B_1[f](\widetilde u)}-\frac1{B_1[f_0](\widetilde u_0)}\right|
 +\left|\frac1{B_2[f](\widetilde u)}-\frac1{B_2[f_0](\widetilde u_0)}\right|\right)
\]
for all sufficiently large $t$. Taking the supremum over $s\ge t$ and recalling $t=2\sqrt{-2\log r}$, we obtain \eqref{relation:DR} by \eqref{defR} and \eqref{eq:D-tail}.

\medskip\noindent\emph{Step 5. Proof of (iv).}
Let $v$ be either $v_1$ or $v_2$. By \eqref{eq:D-condition} and \eqref{eq:v-target}, we have $\mathcal D(t)\to0$ and $v(t)\to0$ as $t\to\infty$.
Since $V_0(\rho)+v(2\sqrt\rho)\to\infty$ as $\rho\to\infty$, the function
\[
 U(r)=\Psi(V_0(\rho)+v(t)),\qquad \rho=-2\log r,\quad t=2\sqrt\rho,
\]
is well-defined for all sufficiently small $r>0$ and tends to infinity as $r\to0$.
Reversing the transformations leading to \eqref{eq:v-equation}, we deduce that $U$ is a radial singular solution of \eqref{eqf}.
Moreover, $\widetilde u(r)=\Psi(V_0(\rho))$ by \eqref{eq:V0} and \eqref{Fconfirm}.
Since $\Psi''=k\Psi'$, $k(V)\to0$ as $V\to\infty$ and $v(t)\to0$ as $t\to\infty$, we have
\[
 \frac{\Psi'(V_0+\theta v)}{\Psi'(V_0)}
 =\exp\left(\int_{V_0}^{V_0+\theta v}k(s)\,ds\right)=1+o(1)
 \quad\text{as $t\to\infty$, uniformly for $0\le\theta\le1$}.
\]
Thus, by the mean value theorem, \eqref{eq:v-target} and \eqref{relation:DR}, we obtain
\[
 \frac{U(r)-\widetilde u(r)}{\Psi'(V_0)}
 =\frac{\Psi(V_0+v)-\Psi(V_0)}{\Psi'(V_0)}
 =(1+o(1))v(t)=O(\mathcal D(t))=O(R(r)).
\]
Since $\Psi'(V_0)=f(\widetilde u)F(\widetilde u)$ by the definition of $f$ and \eqref{Fconfirm}, this proves \eqref{eq:FIRT-asymptotics}.
If $v_1\not\equiv v_2$, then, by the uniqueness of solutions to \eqref{eq:v-equation} and the strict monotonicity of $\Psi$, the corresponding singular solutions $U_1$ and $U_2$ are distinct.
Since $R(r)\to0$ as $r\to0$, the intersection property follows from \eqref{eq:FIRT-asymptotics} and Corollary \ref{cor:FIRT-intersection}.
\end{proof}

\begin{proof}[Proof of Lemma \ref{lem:matrix}]
It follows from \eqref{eq:Q} and the definition
of $\Omega$ that
\begin{align*}
 \Xi(a,\theta)&=a\binom{\cos\theta}{-\omega\sin\theta}+O(a^2),\quad\Xi_a =\binom{\cos\theta}{-\omega \sin\theta}+O(a),\quad
 \Xi_\theta=a\binom{-\sin\theta}{-\omega\cos\theta}+O(a^2),\\
 \Xi_{aa}&=O(1),\quad
 \Xi_{a\theta}=O(1),\quad \Xi_{\theta\theta}=-a\binom{\cos\theta}{-\omega\sin\theta}+O(a^2)
 =-a\Xi_a+O(a^2), \quad \Xi_{a\theta}=\frac{\Xi_\theta}{a}+O(a)
\end{align*}
as $a\to 0$, uniformly in $\theta$. We set $a=A(t)$ and $\theta=\theta(t)$. Then,
\begin{align*}
 \det\mathfrak B=\det(\Xi_a,\sqrt t\Xi_\theta)
 =-\omega A\sqrt t(1+O(A)), \quad |\mathfrak B|\le C(1+A\sqrt t)\le CA\sqrt t \quad \text{as $t\to\infty$}
\end{align*}
since $A\sqrt t=t^{1/10}\ge 1$. Hence, we have $|\mathfrak B^{-1}|\le C|\mathfrak B|/|\det\mathfrak B|\le C$. This proves \eqref{eq:detB} and \eqref{eq:boundB}.

Now, we compute $K$. We define 
\[
 \mathcal E(a,\theta):=\Omega^2 Q_{\theta\theta}+(\omega)^2(e^Q-1),
 \qquad F_0((x,y)^{T}):=\binom{y}{-\omega^2(e^x-1)}.
\]
From Lemma \ref{lem:D0}, we have $\mathcal E_a=O(a^3)$ and $\mathcal E_\theta=O(a^4)$. Moreover, we point out that
\begin{equation*}
    F_0(\Xi)=\Omega\Xi_\theta-(0,\mathcal E)^T.
\end{equation*}
By differentiating the identity, we have
\begin{align*}
 DF_0(\Xi)\Xi_a-\Omega\Xi_{a\theta}
 =\Omega'\Xi_\theta-(0,\mathcal E_a)^T,\quad
 DF_0(\Xi)\Xi_\theta-\Omega\Xi_{\theta\theta}
 =-(0,\mathcal E_\theta)^T.
\end{align*}
Here $DF_0$ denotes the Jacobian of $F_0$, and $I_2$ denotes the identity matrix. Evaluating at $(A(t),\theta(t))$ and using the fact that $\mathfrak B=(\Xi_a,\sqrt t\Xi_\theta)$, we have
\begin{equation*}
DF_{0}(\Xi)\mathfrak B=\left(\Omega\Xi_{a\theta}+\Omega'\Xi_\theta-(0,\mathcal E_a)^T, \sqrt t(\Omega\Xi_{\theta\theta}-(0,\mathcal E_\theta)^T)\right),
\end{equation*}
\begin{align*}
\mathfrak B'
=\left(A'\Xi_{aa}+\theta'\Xi_{a\theta},\,
\sqrt t\left(A'\Xi_{a\theta}
+\theta'\Xi_{\theta\theta}+\frac{\Xi_\theta}{2t}
\right)
\right).
\end{align*}
Since $\theta'=\Omega-1/t$, we obtain
\begin{align*}
&M\mathfrak B-\mathfrak B'
-(M-DF_0(\Xi))\mathfrak B\\
&=\left(
\Omega'\Xi_\theta-(0,\mathcal E_a)^T
-A'\Xi_{aa}+\frac{\Xi_{a\theta}}{t},\,
\sqrt t\left(
-(0,\mathcal E_\theta)^T-A'\Xi_{a\theta}
+\frac{\Xi_{\theta\theta}}{t}
-\frac{\Xi_\theta}{2t}
\right)
\right).
\end{align*}
We recall that
\[
\mathcal E_a=O(A^3),\quad
\mathcal E_\theta=O(A^4),\quad
\Xi_{aa}=O(1),\quad
\Xi_{a\theta}=\frac{\Xi_\theta}{A}+O(A),\quad
\Xi_{\theta\theta}=-A\Xi_a+O(A^2).
\]
Thus, by using $A=t^{-2/5}$ and $\Omega'(A)=-\omega A/12$, we obtain
\begin{align*}
&M\mathfrak B-\mathfrak B'
-(M-DF_0(\Xi))\mathfrak B=\left(
\Omega'\Xi_\theta,\,
-\frac{A}{\sqrt t}\Xi_a
-\frac{\Xi_\theta}{10\sqrt t}
\right)+
\left(
O(A^3+t^{-1}+A/t),\,
O(\sqrt t A^4+A^2/\sqrt t)
\right)\\
&=\mathfrak B
\begin{pmatrix}
0&-A/\sqrt t\\
-\omega A/(12\sqrt t)&-1/(10t)
\end{pmatrix}
+O(t^{-1}).
\end{align*}
Moreover, since
\[
M-DF_0(\Xi)
=\frac{\mu}{t}I_2
+\frac{\chi}{t^2}\begin{pmatrix}0&0\\1&0\end{pmatrix},
\]
we have
\[
|\mathfrak B^{-1}(M-DF_0(\Xi))\mathfrak B|
\le \frac{\mu}{t}+\frac{C}{t^2}A\sqrt t
=O(t^{-1}).
\]
Therefore, we obtain
\begin{align*}
K=\mathfrak B^{-1}(M\mathfrak B-\mathfrak B')=t^{-9/10}
\left[
\begin{pmatrix}
0&-1\\
-\omega/12&0
\end{pmatrix}
+O(t^{-1/10})
\right].
\end{align*}
\end{proof}

\subsection[Construction of the singular solutions]{Construction of the singular solutions and proof of Theorem \ref{mainthm-1} (ii)}
Fix the function $D_0$ in \eqref{eq:D0-choice}. Then, Lemma \ref{lem:D0} ensures \eqref{eq:D-condition}. Thus, Lemma \ref{lem:FIRT-D} yields a positive nonlinearity $f$ satisfying \eqref{asF2}. Since $D_0$ is smooth, $k,\Psi$ and $f$ 
are smooth by the proof of Lemma \ref{lem:FIRT-D} (ii).
We shall construct a one-parameter family of solutions
$v$ for this fixed $f$.
\begin{lemma}\label{lem:R0-bound}
For every fixed $\delta>0$ there exists $C>0$ depending only on $B$ and $\delta$ such that for all
sufficiently large $t$ and $|v|+|p|\le\delta$,
\begin{equation}\label{eq:R0-bound}
 \mathcal R_0(t,0,0)=\mathcal{N}(t,0,0)=0,  \qquad
 |\partial_v\mathcal R_0(t,v,p)|+|\partial_p\mathcal R_0(t,v,p)|\le Ct^{-2}.
\end{equation}
In particular, for $|z_i|+|p_i|\le\delta/2$ ($i=1,2$),
\begin{align}
 |g_0(t)|&\le CA/t^2,\label{eq:g0-bound}\\
 |\mathcal N(t,z_1,p_1)-\mathcal N(t,z_2,p_2)|
 &\le C(t^{-2}+|z_1|+|z_2|)(|z_1-z_2|+|p_1-p_2|).
 \label{eq:N-bound}
\end{align}
\end{lemma}
\begin{proof}
By Lemma \ref{lem:D0}, $D_0$ satisfies $D_0=O(A/t)$ and \eqref{eq:D-condition}. Thus, by Lemma \ref{lem:FIRT-D} and \eqref{eq:V0}, we have $|k(V)|\le C/V$ and $|k'(V)|\le C/V^2$ for any $V$ sufficiently large. Hence, we obtain
\[
 |k(V_0+v)|\le C/\rho,\quad |k'(V_0+v)|\le C/\rho^2,\quad
 |k(V_0+v)-k(V_0)|\le C|v|/\rho^2
\]
uniformly for $|v|\le\delta$. In addition, we see from \eqref{eq:D-k} that
\begin{align*}
 \frac{\rho t}{\rho+1} k(V_0)+\frac4{Bt}
 =t\left(\frac{(\rho+1)D_0}{B\rho^2}
 -\frac1{B\rho}-\frac1{\rho(\rho+1)}\right)+\frac4{Bt}
=\frac{t(\rho+1)D_0}{B\rho^2}-\frac t{\rho(\rho+1)}.
\end{align*}
From the above identity and the fact that $\rho=t^2/4$, we get
\[
 \left|\frac{\rho t}{\rho+1} k(V_0+v)+\frac4{Bt}\right|
 \le C(A/t^2+t^{-3}+|v|t^{-3})\le Ct^{-2}.
\]
On the other hand, it follows from a direct computation that
\begin{align*}
 (\mathcal R_0)_v(t,v,p)&=\frac{e^v}{B(\rho+1)}-\frac{\rho^3}{(\rho+1)^2} k'(V_0+v)
 -\frac{\rho t}{\rho+1} k'(V_0+v)p-k'(V_0+v)p^2,\\
 (\mathcal R_0)_p(t,v,p)&=-\left(\frac{\rho t}{\rho+1} k(V_0+v)+\frac4{Bt}\right)-2k(V_0+v)p.
\end{align*}
Therefore, by combining the above estimates, we obtain \eqref{eq:R0-bound}. In addition, it follows from the definition of $q_0$ that
\begin{equation*}
 q_0=O(A), \quad q_0'=A'Q_a+\theta'Q_\theta=O(A)
\end{equation*}
as $t\to \infty$. By the definitions of $g_0$ and $\mathcal{N}$, and the mean value theorem, we have
\begin{align*}
|g_{0}(t)|=|\mathcal{R}_0(t,q_{0},q_{0}')|&=|q_{0}(\mathcal{R}_0)_{v}(t,\zeta_{1}q_0, \zeta_1 q_{0}')+q_{0}' (\mathcal{R}_0)_{p}(t,\zeta_{1}q_0, \zeta_{1}q_{0}')|=O(A t^{-2}),
\\
|\mathcal{N}(t,z_{2},p_{2})-\mathcal{N}(t,z_1,p_1)|&=|\mathcal{R}_{0}(t,q_0+z_2,q_0'+p_2)
-\mathcal{R}_{0}(t,q_0+z_1,q_0'+p_1)-\omega^2
e^{q_0}(\varphi(z_2)-\varphi(z_1))|\\
&=O(|z_2-z_1|t^{-2})+O(|p_2-p_1|t^{-2})+O((|z_{2}|+|z_1|)|z_2-z_1|),
\end{align*}
where $\zeta_1\in(0,1)$ and $\varphi(z)=e^{z}-1-z$. Here, we have used the following estimate
\begin{equation*}
    |\varphi(z_2)-\varphi(z_1)|=\left|(z_1-z_2)\int_0^1
 (e^{z_2+s(z_1-z_2)}-1)\,ds\right|\le C|z_{2}-z_{1}|(|z_2|+|z_1|).
\end{equation*}
Therefore, we obtain the result.
\end{proof}
\begin{proof}[Proof of Theorem \ref{mainthm-1} (ii)] We divide the proof into the following three steps.

\medskip\noindent
\emph{Step 1. A contraction argument.}
By \eqref{eq:Kfinal}, equation \eqref{eq:Z-equation} becomes
\begin{equation}\label{eq:weighted-Z}
 Z'=t^{-9/10}(K_0Z+\mathcal G(t,Z)),
\end{equation}
where
\[
 \mathcal G(t,Z):=E_K(t)Z+t^{9/10}\mathfrak B(t)^{-1}
 \binom{0}{g_0(t)+\mathcal N(t,z,p+\mu z/t)},
 \qquad \binom zp=\mathfrak B(t)Z.
\]
By \eqref{eq:boundB}, we have
\begin{equation}\label{eq:mode-size}
 |z|+|p+\mu z/t|\le CA\sqrt t\,|Z|.
\end{equation}
Let $t_0\ge1$ be sufficiently large (to be fixed below), and set
\[
 \lambda:=\sqrt{\omega/12},\quad
 \sigma(t,s):=\int_s^t r^{-9/10}\,dr=10(t^{1/10}-s^{1/10}),\quad
 P_\pm:=\frac{\lambda I\pm K_0}{2\lambda},\quad
 e_-:=\frac{1}{\sqrt{1+\lambda^2}}\begin{pmatrix}1\\\lambda\end{pmatrix},
\]
where $I$ is the identity matrix. Since
\[
 K_0=\begin{pmatrix}0&-1\\-\lambda^2&0\end{pmatrix},\qquad
 K_0^2=\lambda^2I,\qquad K_0e_-=-\lambda e_-,
\]
we have
\[
 P_-+P_+=I,\quad P_-P_+=0,\quad P_\pm^2=P_\pm,
 \qquad (K_0\mp\lambda I)P_\pm=0,\qquad P_-e_-=e_-.
\]
For a parameter $c\in[-1,1]$, we consider the integral equation
\begin{equation}\label{eq:LP}
 \begin{aligned}
 Z(t)=ct_0^{-3/2}e^{-\lambda\sigma(t,t_0)}e_-+\int_{t_0}^t e^{-\lambda\sigma(t,s)}
 P_-\mathcal G(s,Z(s))s^{-9/10}\,ds-\int_t^\infty e^{\lambda\sigma(t,s)}
 P_+\mathcal G(s,Z(s))s^{-9/10}\,ds.
 \end{aligned}
\end{equation}
Denote the right-hand side by $(\mathcal T_cZ)(t)$.
We apply the contraction mapping theorem to $\mathcal T_c$ in 
\[
 \mathcal X:=\left\{Z\in C([t_0,\infty);\mathbb R^2):\|Z\|_*\le M_{*}\right\},
 \qquad \|Z\|_*:=\sup_{t\ge t_0}t^{3/2}|Z(t)|,
\]
where $M_*>0$ is to be fixed below. Let $Z,Y\in\mathcal X$. Then, by \eqref{eq:mode-size}, we have
\[
 |z|+|p+\mu z/t|\le CM_*A/t=C_{1}M_*t^{-7/5}.
\]
Here, $C_1>0$ depends only on $B$. We take $t_0\ge1$
sufficiently large so that
\begin{equation}\label{AS-1}
\begin{aligned}
&\text{all the estimates in Lemmata \ref{lem:matrix}
and \ref{lem:R0-bound} with $\delta=1$
hold for $t\ge t_0$,}\\
&C_1M_*t_0^{-7/5}\le\frac12,\qquad
\frac32t_0^{-1/10}\le\frac{\lambda}{2}.
\end{aligned}
\end{equation}
Then, by \eqref{eq:g0-bound}, \eqref{eq:N-bound},
\eqref{eq:Kfinal} and \eqref{eq:mode-size}, we have
\begin{align*}
 t^{3/2}|\mathcal G(t,0)|
 &\le Ct^{12/5}|g_0(t)|\le C,\\
 t^{3/2}|\mathcal G(t,Z(t))&-\mathcal G(t,Y(t))|\le Ct^{3/2}\left(t^{-1/10}|Z-Y|+t^{9/10}(t^{-2}+M_*A/t)A\sqrt t\,|Z-Y|\right)\\
 &\le C(t^{-1/10}+t^{-1}+M_*t^{-2/5})\|Z-Y\|_*
\end{align*}
for $t\ge t_0$.
Here, in the last inequality, we used $A(t)=t^{-2/5}$ and $|Z(t)-Y(t)|\le t^{-3/2}\|Z-Y\|_*$. Since $t_0\ge1$, it follows that
\begin{equation}\label{eq:mode-Lip}
 \begin{aligned}
 \sup_{t\ge t_0}t^{3/2}|\mathcal G(t,Z(t))|
 &\le C+C(t_0^{-1/10}+M_*t_0^{-2/5})M_*,\\
 \sup_{t\ge t_0}t^{3/2}|\mathcal G(t,Z(t))-\mathcal G(t,Y(t))|
 &\le C(t_0^{-1/10}+M_*t_0^{-2/5})\|Z-Y\|_*
 \end{aligned}
\end{equation}
for any $Z, Y\in \mathcal{X}$. Here,
the constants in these estimates are independent of $t_0$, $M_*$ and $c$. Moreover, for $t,s\ge t_0$, we have
\[
 \left|\log\frac ts\right|
 =\left|\int_s^t r^{-1/10}r^{-9/10}\,dr\right|
 \le t_0^{-1/10}|\sigma(t,s)|.
\]
Therefore, it follows from \eqref{AS-1} that
\[
 (t/s)^{3/2}e^{-\lambda|\sigma(t,s)|}
 \le e^{-\lambda|\sigma(t,s)|/2},\qquad
 (t/t_0)^{3/2}e^{-\lambda\sigma(t,t_0)}\le1.
\]
Since $\partial_s\sigma(t,s)=-s^{-9/10}$, we also have
\begin{align*}
 \int_{t_0}^\infty e^{-\lambda|\sigma(t,s)|/2}s^{-9/10}\,ds
 &=\int_{t_0}^t e^{-\lambda\sigma(t,s)/2}s^{-9/10}\,ds
   +\int_t^\infty e^{\lambda\sigma(t,s)/2}s^{-9/10}\,ds\\
 &=\frac2\lambda(1-e^{-\lambda\sigma(t,t_0)/2})+\frac2\lambda
 \le\frac4\lambda.
\end{align*}
Using \eqref{eq:LP} and \eqref{eq:mode-Lip}, we obtain
\begin{align*}
 t^{3/2}|(\mathcal T_cZ)(t)|
 &\le |c|+C\int_{t_0}^\infty (t/s)^{3/2}e^{-\lambda|\sigma(t,s)|}
 s^{-9/10}\left(s^{3/2}|\mathcal G(s,Z(s))|\right)\,ds\\
 &\le 1+C\sup_{s\ge t_0}s^{3/2}|\mathcal G(s,Z(s))| \le C+C(t_0^{-1/10}+M_*t_0^{-2/5})M_*,\\
 t^{3/2}|(\mathcal T_cZ)(t)&-(\mathcal T_cY)(t)|\\
 &\le C\int_{t_0}^\infty (t/s)^{3/2}e^{-\lambda|\sigma(t,s)|}s^{-9/10}
 \left(s^{3/2}|\mathcal G(s,Z(s))-\mathcal G(s,Y(s))|\right)\,ds\\
 &\le C\sup_{s\ge t_0}s^{3/2}|\mathcal G(s,Z(s))-\mathcal G(s,Y(s))| \le C(t_0^{-1/10}+M_*t_0^{-2/5})\|Z-Y\|_*,
\end{align*}
where $C>0$ is independent of $t_0$, $M_*$ and $c$.
Consequently, by \eqref{eq:mode-Lip}, there exists $C_2>0$ depending only on $B$ such that
\begin{align*}
 \|\mathcal T_cZ\|_*&\le C_2+C_2(t_0^{-1/10}+M_*t_0^{-2/5})M_*,\\
 \|\mathcal T_cZ-\mathcal T_cY\|_*&\le C_2(t_0^{-1/10}+M_*t_0^{-2/5})\|Z-Y\|_*.
\end{align*}
We first fix $M_*>\max\{1,4C_2\}$. We then take $t_0\ge 1$ satisfying \eqref{AS-1} and
\[
C_2(t_0^{-1/10}+M_*t_0^{-2/5})M_{*}\le \frac{1}{4}.
\]
Then, for every $c\in(-1,1)$ and $Z,Y\in\mathcal X$, we have
\[
 \|\mathcal T_cZ\|_*\le C_2+\frac{M_*}{4}<M_*,\qquad
 \|\mathcal T_cZ-\mathcal T_cY\|_*\le\frac14\|Z-Y\|_*.
\]
By the contraction mapping theorem, there exists a function 
$Z_c\in C^{0}([t_{0},\infty); \R^2)$ satisfying $|Z_c(t)|\le M_*t^{-3/2}$ for all $t\ge t_0$.
By the continuity of $\mathcal G(t,Z_c(t))$ and \eqref{eq:LP}, we see that $Z_c\in C^1([t_0,\infty);\R^2)$ and it
satisfies
\eqref{eq:weighted-Z}. Moreover, evaluating \eqref{eq:LP} at $t=t_0$ and applying $P_-$, we obtain
\[
 P_-Z_{c_1}(t_0)=c_1t_0^{-3/2}e_-\neq c_2t_0^{-3/2}e_-=P_-Z_{c_2}(t_0)
 \qquad\text{whenever $c_1\neq c_2$}.
\]
Thus, we obtain $Z_{c_1}\not\equiv Z_{c_2}$ whenever $c_1\neq c_2$.

\medskip\noindent\emph{Step 2. Reconstruction of singular solutions.}
For each $|c|<1$, we define
\[
 \binom{z_c}{p_c}=\mathfrak B(t)Z_c(t),\qquad v_c=q_0+z_c.
\]
By \eqref{eq:weighted-Z} and the definition of $\mathcal G$, $(z_c,p_c)$ satisfies \eqref{eq:wp-system}. In particular, $p_c=z_c'-\mu z_c/t$, and $v_c\in C^2([t_0,\infty))$ satisfies \eqref{eq:v-equation}. By the invertibility of $\mathfrak B$ and the relation between $p_c$ and $z_c'$, we have $v_{c_1}\not\equiv v_{c_2}$ whenever $c_1\neq c_2$. Moreover, by \eqref{eq:mode-size},
\[
 |z_c|+|z_c'|\le CA\sqrt t\,|Z_c|\le CM_*A/t.
\]
Since $|q_0|+|q_0'|\le CA$, this gives
\begin{equation}
 |z_c|+|z_c'|\le CA/t,\qquad |v_c|+|v_c'|\le CA
\end{equation}
uniformly for $|c|<1$ and $t\ge t_0$. Thus, $v_c=O(\mathcal D)$ uniformly for $|c|<1$ by Lemma \ref{lem:D0}. 
Hence, by Lemma \ref{lem:FIRT-D},
we obtain a one-parameter family of pairwise distinct
radial singular solutions
$\{U_c\}_{|c|<1}\subset C^2(0,r_0]$ with some $r_0>0$
satisfying \eqref{eq:FIRT-asymptotics}.
Moreover, $U_{c_1}$ and $U_{c_2}$ intersect infinitely
many times near $r=0$ whenever $c_1\neq c_2$.

\medskip\noindent\emph{Step 3. Verification of the conditions on $f$.}
By Lemma \ref{lem:FIRT-D}, $f$ satisfies \eqref{asF2} with the prescribed value of $B$ and is smooth for all sufficiently large $u$. By Lemma \ref{u:lem:hierarchy} (ii), we have \eqref{asF1} except for (H1) and (H2).
The remaining conditions follow from Lemma \ref{lem:H-oscillation} in Appendix \ref{app:nonunique}.
\end{proof}

\section{Bifurcation structure}
In this section, we prove Theorems \ref{mainthm-2} and \ref{mainthm-3}.
Throughout this section, we assume that $f$ satisfies \eqref{asf2} and
\eqref{asF2}.
We extend $f$ to a locally Lipschitz function
on $\R$ by setting $f(u)=f(0)$ for $u<0$.
For each $\alpha>0$, we define
\[
 v(r,\alpha):=u(\lambda(\alpha)^{-1/2}r,\alpha).
\]
Then $v$ extends to a solution of
\begin{equation}
\begin{cases}
 v''+\dfrac{1}{r}v'+f(v)=0,
     & 0<r<\infty,\\
 v(0,\alpha)=\alpha,\quad v'(0,\alpha)=0.
\end{cases}
\end{equation}
Moreover, $\sqrt{\lambda(\alpha)}$ coincides with the first zero of $v(r,\alpha)$. Here, by Lemma \ref{u:lem:hierarchy}, we have
$f''(u)>0$ for any large $u$ and $f'(u)\to \infty$, $f(u)/u\to\infty$ as $u\to \infty$. Thus, by \cite[Propositions 3.1 and 3.3.1]{Dup}, there exists $\bar{\lambda}\in(0,\infty)$ such that $\sup_{\alpha>0}\lambda(\alpha)<\bar{\lambda}$. In addition,
by the argument used in the proof of \cite[Theorem 1.1]{kikuchi-kumagai}, every radial singular solution $U\in C^2(0,r_0]$ of \eqref{eqf} extends to a solution $U\in C^2((0,\infty))$ and satisfies $U'(r)<0$ for all $r>0$ and $U(r_{*})=0$ for some $r_{*}>0$.
We then obtain the following.
\begin{proposition}\label{prop:bifurcation}
Assume that $f$ satisfies \eqref{asf2} and \eqref{asF2} with $B<2$.
Let $U$ be a radial singular solution of \eqref{eqf} satisfying
\eqref{FIRTprofile}.
Let $r_{*}>0$ be the first zero of $U$ and set
$\lambda_*=r_{*}^{2}$.
Then the bifurcation curve oscillates infinitely
many times around $\lambda=\lambda_*$.
\end{proposition}
\begin{proof}
By Lemma~\ref{u:lem:hierarchy}, we see that \eqref{supercritical} holds.
Hence, by the argument in the proof of
\cite[Theorem 1.1 (B)]{kuma2025}\footnote{The argument in \cite{kuma2025}
also applies to nonlinearities satisfying \eqref{asf2}, \eqref{supercritical} and $f'\ge 0$ for large $u$.}, for any sequence $\alpha_n\to\infty$, there exists a radial singular solution $V\in C^2(0,\sqrt{\bar{\lambda}+1})$ such that
\begin{equation}\label{bif:compact}
 v(\cdot,\alpha_n)\to V
 \quad\text{in } C^2_{\loc}(0,\sqrt{\bar{\lambda}+1})
\end{equation}
by passing to a subsequence if necessary. In addition,
arguing as in the proof of \cite[Lemma 5]{Mi2015}, we see that it suffices to prove the following:
\begin{equation}\label{bif:intersection}
 \#\{r\in(0,\sqrt{\lambda_{*}}]:v(r,\alpha)=U(r)\}
 \to\infty\quad\text{as $\alpha\to\infty$}.
\end{equation}
We now show \eqref{bif:intersection}. Suppose to the contrary that there exists a sequence $\alpha_n\to\infty$ along which the number of intersections is bounded. Then, we obtain \eqref{bif:compact}
with some singular solution $V$ by passing to a subsequence. It suffices to show that the number of intersections of $v(\cdot,\alpha_n)$ with $U$ tends to infinity along this subsequence.

If $V\not\equiv U$, Corollary \ref{cor:FIRT-intersection} shows that $V$ intersects $U$ infinitely many times in $(0,\sqrt{\lambda_{*}})$. Since the intersections are simple, we obtain a contradiction by \eqref{bif:compact}. If $V\equiv U$, Corollary \ref{cor:FIRT-intersection} and \cite[Proposition 5.1]{kikuchi-kumagai} ensure that there exist
mutually disjoint closed intervals
$I_j\subset(0,\sqrt{\lambda_{*}})$ arbitrarily close to $0$ and functions
$\varphi_j\in C^{0,1}_0(I_j)$ such that
\[
 \int_{I_j}|\varphi_j'|^2r\,dr
 <\int_{I_j}f'(U)\varphi_j^2r\,dr.
\]
By \eqref{bif:compact}, for any fixed $M\in\N$ and all sufficiently large $n$,
the same inequality holds with $U$ replaced by
$v(\cdot,\alpha_n)$
for all $1\le j\le M$.
Thus, by \cite[Lemma 5.3]{kikuchi-kumagai},
$v(\cdot,\alpha_n)$ intersects $U$ in each $I_j$ with
$1\le j\le M$. Since $M$ is arbitrary, we obtain a contradiction.
\end{proof}

\begin{proof}[Proof of Theorems \ref{mainthm-2} and \ref{mainthm-3}]
We first prove Theorem \ref{mainthm-2}.
By Theorem~\ref{FIRTthm}, there exists a radial
singular solution $U$ of \eqref{eqf} satisfying
\eqref{FIRTprofile}.
Let $R$ be its first positive zero.
Then $(\lambda_*,U_*):=(R^2,U(R\cdot))$
is a singular solution of \eqref{gelfand}.
The oscillation property follows from
Proposition~\ref{prop:bifurcation}.
The uniqueness of solutions for sufficiently small
$\lambda>0$ follows by the same argument as in the
proof of \cite[Theorem 1.1 (A)]{kuma2025}.

Next, we prove Theorem \ref{mainthm-3} (i). By Lemma \ref{u:lem:hierarchy}, $f$ satisfies \eqref{asF2}. Thus, Theorem \ref{mainthm-1} implies that \eqref{eqf} admits a unique radial singular solution $U_{\infty}$ satisfying \eqref{FIRTprofile}. Hence,
we deduce that \eqref{gelfand} also admits a unique radial singular solution $(\lambda_{*}, U_{*}(r))=(r_{*}^2,U_{\infty}(r_{*}r))$, where $r_{*}$ is the first zero of $U_{\infty}$. Moreover,
it follows from \eqref{bif:compact} and the uniqueness result that
$v(r,\alpha)\to U_{\infty}(r)$ in $C^{2}_{\loc}(0,\sqrt{\bar{\lambda}+1})$ as $\alpha\to\infty$. Since $\sqrt{\lambda(\alpha)}$ is the first zero of $v(\cdot,\alpha)$ and $U_{\infty}'(r_*)<0$, we obtain $\lambda(\alpha)\to\lambda_*$ and $u(r,\alpha)=v(\sqrt{\lambda(\alpha)}r,\alpha)\to U_*(r)$ in $C^2_{\loc}(0,1]$. 

Finally, we prove Theorem \ref{mainthm-3} (ii). Let $f$ and two distinct radial singular solutions $U_1,U_2$ be given by Theorem~\ref{mainthm-1} (ii).
Then, there exists a sufficiently large $a>0$ such that, after relabeling if necessary,
\[
 U_1(r_1)=U_2(r_2)=a,\qquad 0<r_1<r_2.
\]
Replacing $f(u)$ by $f(u+a)$ and $U_i$ by $U_i-a$,
we may assume that $r_i$ is the first positive zero
of $U_i$ for $i=1,2$. Note that this translation preserves all the
assumptions on $f$ and the asymptotic estimate \eqref{FIRTprofile} for $U_i$. 

By the above argument, we have $\lambda_{-}>0$. Moreover, by applying Proposition~\ref{prop:bifurcation} to $U_1$ and $U_2$, we deduce that
\[
 0<\lambda_-\le r_{1}^2<r_{2}^2 \le \lambda_+<\bar{\lambda}.
\]
Hence, by the continuity of $\lambda(\alpha)$,
every $\lambda\in(\lambda_-,\lambda_+)$ is attained
at infinitely many values of $\alpha$. In particular, for each $\lambda\in [\lambda_-,\lambda_+]$, we can choose a sequence $\alpha_n\to \infty$ such that $\lambda(\alpha_n)\to \lambda$. Thus, by \eqref{bif:compact}, we obtain a radial singular solution $V$ satisfying $V(\sqrt{\lambda})=0$. This gives a radial singular solution $V(\sqrt{\lambda}\,\cdot)$ of \eqref{gelfand} for this $\lambda$.
\end{proof}
\begin{remark}\label{rem:Naimen}
The nonlinearities constructed in Theorem \ref{mainthm-3} (ii)
with $B>1$ satisfy (H1) and (H2) in \cite{Naimen2-2}.
Indeed, since these nonlinearities satisfy \eqref{asf2},
\eqref{asF1-1} and \eqref{asHweak}, by Lemma \ref{u:lem:G} (iv),
we have (H1). Moreover, (H2) follows from \eqref{asf2} and \eqref{sec2cl-1}.
\end{remark}

\appendix
\renewcommand{\thesection}{\Alph{section}}
\renewcommand{\thesubsection}{\thesection.\arabic{subsection}}
\renewcommand{\thesubsubsection}{\thesubsection.\arabic{subsubsection}}
\renewcommand{\thetheorem}{\thesection.\arabic{theorem}}
\renewcommand{\theequation}{\thesection.\arabic{equation}}

\section{Typical nonlinearities satisfying \eqref{asF1}}
\label{apena}
\begin{lemma}\label{lem:F1-examples}
Let $g=\log f\in C^4(u_0,\infty)$ and $g,g'>0$ in $(u_0,\infty)$
for some $u_0>0$.
\begin{enumerate}
\item Suppose that, for some $p>1$,
\[
\frac{ug'}{g}\to p,\qquad
\frac{u^2g''}{g}\to p(p-1),\qquad
\frac{u^3|g^{(3)}|}{g}+\frac{u^4|g^{(4)}|}{g}=O(1)
\quad \text{as $u\to\infty$}.
\]
Then, $f$ satisfies \eqref{asF1} with $B=p/(p-1)$.
\item If $f$ satisfies \eqref{asF1}, then $e^f$ also satisfies
\eqref{asF1} with $B=1$.
\end{enumerate}
\end{lemma}
\begin{proof}
We first prove (i). From the assumption, for any
$\delta\in(0,p-1)$, we have $g'/g\ge (p-\delta)/u$
for all sufficiently large $u$. Hence, we obtain
$g(u)\ge Cu^{p-\delta}$ with some $C>0$. It implies that
$\int_{u}^\infty ds/g(s)<\infty$. Moreover,
\[
H[g]=\frac{u^2g''/g}{(ug'/g)^2}\to\frac{p-1}{p}
\quad \text{as $u\to\infty$}.
\]
By differentiating $H=H[g]$, we obtain
\begin{align*}
H'=\frac{g''}{g'}+\frac{gg^{(3)}}{(g')^2}
-\frac{2g(g'')^2}{(g')^3},\qquad
H''=\frac{2g^{(3)}}{g'}-\frac{3(g'')^2}{(g')^2}
+\frac{gg^{(4)}}{(g')^2}
-\frac{6gg''g^{(3)}}{(g')^3}
+\frac{6g(g'')^3}{(g')^4}.
\end{align*}
Since $g^{(j)}/g=O(u^{-j})$ for $j=2,3,4$ and
$g'/g=(p+o(1))/u$, we obtain
$H'=O(u^{-1})$ and $H''=O(u^{-2})$ as $u\to\infty$.
Thus, (H1) and (H2) hold.
Next, we prove (ii). Since $f=e^g$, we have
$\int_{u}^\infty ds/f(s)<\infty$ and
\[
\frac{f'}{f}=g',\qquad
H[f]=1+\frac{H[g]}{g}\to 1
\quad \text{as $u\to\infty$}.
\]
Moreover, we have
\[
(H[f])'=\frac{H'}{g}-\frac{Hg'}{g^2},\qquad
(H[f])''=\frac{H''}{g}-\frac{2H'g'}{g^2}
-\frac{Hg''}{g^2}+\frac{2H(g')^2}{g^3}.
\]
By (H1), (H2) and $g''=H(g')^2/g$, we obtain
\[
|(H[f])'|\le C\frac{g'}{g^2}
\le C\frac{f'}{f},\qquad
|(H[f])''|\le C\frac{(g')^2}{g^3}
\le C\left(\frac{f'}{f}\right)^2
\]
for all sufficiently large $u$.
Thus, $e^f$ satisfies \eqref{asF1} with $B=1$.
\end{proof}
By Lemma \ref{lem:F1-examples} (i), the nonlinearities
\[
f(u)=u^q(\log u)^k e^{u^p},\qquad
f(u)=e^{u^p+u^s},\qquad
f(u)=e^{u^p(\log u)^q}
\]
satisfy \eqref{asF1} with $B=p/(p-1)$, where
$p>1$, $0<s<p$ and $q,k\in\R$.
Moreover, since $f(u)=e^{e^u}$ satisfies \eqref{asF1}
with $H[\log f]\equiv1$, Lemma \ref{lem:F1-examples} (ii)
ensures that
$f(u)=e^{e^{u^p}}$, $f(u)=e^{e^{\cdots^{e^u}}}$
satisfy \eqref{asF1} with $B=1$ for any $p>1$.

\section{Auxiliary estimates for infinite multiplicity}
\label{app:nonunique}
Throughout this appendix, $B\ge1$ is fixed, $\omega=B^{-1/2}$ and $\gamma=1+4/B$. We retain the definitions of
$A,\theta,Q,\Omega,q_0,D_0$ in Section \ref{sec:infinite-multiplicity}.

\begin{lemma}\label{lem:D0}
Set
\[
 \mathcal E(a,\vartheta):=\Omega(a)^2Q_{\vartheta\vartheta}(a,\vartheta)
 +\omega^2(e^{Q(a,\vartheta)}-1),\qquad
 d(\vartheta):=-2\cos\vartheta-(\gamma+4/5)\sin\vartheta.
\]
For $0\le i\le3$ and each fixed $j\ge0$,
\begin{equation}\label{eq:profile-derivatives}
|\partial_a^i\partial_\vartheta^j\mathcal E(a,\vartheta)|
 \le C_{ij}a^{4-i}
\end{equation}
for all sufficiently small $a>0$, uniformly in $\vartheta$.
Moreover, for $0\le j\le3$,
\begin{equation}\label{eq:D0-derivative-error}
 \left|\frac{d^j}{dt^j}\left(D_0(t)-\frac{A(t)}{\omega t}d(\theta(t))\right)\right|
 \le C_j\left(A^4+\frac{A^2}{t}+\frac A{t^2}\right),\qquad
 |D_0^{(j)}(t)|\le C_j\frac At
\end{equation}
for all sufficiently large $t$.
In particular,
\begin{equation}\label{eq:D0-derivative-leading}
 \begin{aligned}
 tD_0'(t)=A d'(\theta)+O(t^{-3/5}),\quad
 tD_0''(t)=\omega A d''(\theta)+O(t^{-3/5}).
 \end{aligned}
\end{equation}
Consequently, we have \eqref{eq:D-condition} 
and $\mathcal D(t)\simeq A(t)$ as $t\to\infty$.
\end{lemma}
\begin{proof}
\emph{Step 1. Proof of \eqref{eq:profile-derivatives}.}
We first show that the choice of $Q$ and $\Omega$ cancels
the terms of order $a$, $a^2$ and $a^3$ in the conservative equation.
Write
\[
 Q=\sum_{n=1}^3 a^n q_n(\vartheta),\qquad
 q_1=\cos\vartheta,\quad
 q_2=-\frac14+\frac{\cos2\vartheta}{12},\quad
 q_3=\frac{\cos3\vartheta}{96}.
\]
Since
\[
 e^Q-1=Q+\frac12Q^2+\frac16Q^3+O(a^4),
 \qquad
 \frac{\Omega^2}{\omega^2}
 =1-\frac{a^2}{12}+\frac{a^4}{576},
\]
we obtain
\begin{align*}
 &\omega^{-2}\mathcal E
 =\frac{\Omega^2}{\omega^2}Q_{\vartheta\vartheta}
   +e^Q-1\\
 &=a(q_1''+q_1)
   +a^2\left(q_2''+q_2+\frac12q_1^2\right)
   +a^3\left(q_3''+q_3+q_1q_2+\frac16q_1^3
   -\frac1{12}q_1''\right)+\omega^{-2}a^4R(a,\vartheta),
\end{align*}
where $R$ is a bounded remainder.
Here and below, primes on $q_n$ denote differentiation
with respect to $\vartheta$. By direct computation, we find that
the coefficients of $a$, $a^2$ and $a^3$ vanish. Thus,
$\partial_a^i\mathcal E(0,\vartheta)=0$
for $0\le i\le3$.
Taylor's formula with integral remainder gives
\[
 \mathcal E(a,\vartheta)=a^4R(a,\vartheta),\qquad
 R(a,\vartheta)
 =\frac1{3!}\int_0^1(1-s)^3
   \partial_a^4\mathcal E(sa,\vartheta)\,ds.
\]
Since $\mathcal E$ is smooth and periodic in $\vartheta$, $R$ is also smooth and periodic. Thus, all its derivatives are uniformly bounded
for small $a$. Differentiating the identity
$\mathcal E=a^4R$, we obtain
\[
 |\partial_a^i\partial_\vartheta^j
   \mathcal E(a,\vartheta)|
 \le C_{ij}a^{4-i},\qquad 0\le i\le3.
\]
This proves \eqref{eq:profile-derivatives} and thus \eqref{eq:profile-defect}.

\medskip\noindent
\emph{Step 2. Proof of \eqref{eq:D0-derivative-error}.}
Throughout this step, we evaluate functions of $(a,\theta)$ at $(A(t),\theta(t))$ unless
otherwise specified.
Recall that
\[
 A'=-\frac{2 A}{5t},\quad
 A''=\frac{14A}{25t^2},\quad
 \theta'=\Omega-\frac1t,\quad
 \theta''=\Omega'A'+\frac1{t^2}.
\]
Since $q_0(t)=Q(A(t),\theta(t))$, we have
\begin{align*}
 q_0'=A'Q_a+\theta'Q_\theta,\quad 
 q_0''=(A')^2Q_{aa}+A''Q_a
 +2A'\theta'Q_{a\theta}
 +\theta''Q_\theta+(\theta')^2Q_{\theta\theta}.
\end{align*}
Substituting these identities into the definition of $D_0$
and recalling the definition of $\mathcal E$, we obtain
\begin{align*}
 -\omega^2D_0=\mathcal E+((\theta')^2-\Omega^2)Q_{\theta\theta}
 +2A'\theta'Q_{a\theta}+\left(\theta''-\frac{\gamma}{t}\theta'\right)Q_\theta
 +(A')^2Q_{aa}
 +\left(A''-\frac{\gamma}{t}A'\right)Q_a.
\end{align*}
Using the above expressions for $A',A'',\theta'$ and
$\theta''$, we rewrite this identity as
\begin{equation}\label{eq:D0-exact}
\begin{aligned}
 -\omega^2D_0
 &=\mathcal E
 +\frac{\Omega}{t}
 \left(-2Q_{\theta\theta}-\frac45 A Q_{a\theta}
 -\gamma Q_\theta\right)
 -\frac{2A\Omega'}{5t}Q_\theta\\
 &\quad+\frac1{t^2}
 \left(Q_{\theta\theta}+\frac45 A Q_{a\theta}
 +\frac4{25}A^2Q_{aa}+\frac25\left(\frac75+\gamma\right)AQ_a
 +(1+\gamma)Q_\theta\right).
\end{aligned}
\end{equation}
We now extract the leading term in this identity.
Since $Q=\sum_{n=1}^3 a^nq_n(\theta)$ and $q_1=\cos\theta$,
we have
\begin{align*}
 -2Q_{\theta\theta}-\frac45 A Q_{a\theta}-\gamma Q_\theta&=A\left(2\cos\theta+\left(\frac45+\gamma\right)\sin\theta\right)+\sum_{n=2}^3 A^n
 \left(-2q_n''-\left(\frac{4n}5+\gamma\right)q_n'\right)\\
 &=-Ad(\theta)+\sum_{n=2}^3 A^n
 \left(-2q_n''-\left(\frac{4n}5+\gamma\right)q_n'\right).
\end{align*}
Moreover, by Step 1, $\mathcal E=a^4R(a,\theta)$,
where $R$ is smooth and periodic in $\theta$.
Hence, by using 
\[
 \Omega-\omega=-\frac{\omega A^2}{24},\qquad
 \Omega'=-\frac{\omega A}{12},
\]
we deduce from \eqref{eq:D0-exact} that
\begin{equation}\label{eq:D0-error-exact}
 -\omega^2 D_0=-\frac{\omega A}{t}d(\theta)
 +A^4R(A,\theta)
 +\frac{A^2}{t}R_2(A,\theta)
 +\frac{A}{t^2}R_3(A,\theta),
\end{equation}
where
\begin{align*}
 R_2(a,\theta)
 &=\frac{\omega a}{24}d(\theta)
 +\Omega(a)\sum_{n=2}^3 a^{n-2}
 \left(-2q_n''-\left(\frac{4n}5+\gamma\right)q_n'\right)+\frac{\omega a}{30}
 \sum_{n=1}^3 a^{n-1}q_n',\\
 R_3(a,\theta)
 &=\sum_{n=1}^3 a^{n-1}
 \left(q_n''+\left(\frac{4n}5+1+\gamma\right)q_n'
 +\frac{2n}5\left(\frac{2n}5+1+\gamma\right)q_n\right).
\end{align*}
In particular, $R,R_2,R_3$ are smooth and periodic
in $\theta$.

We next estimate the time derivatives of the
remainders in \eqref{eq:D0-error-exact}.
For any function $I(a,\theta)$ smooth near $a=0$ and periodic in $\theta$
and any $m,q\ge0$, we have
\begin{align*}
 \frac{d}{dt}\left[t^{-q}A^mI(A,\theta)\right]
 =t^{-q}A^m\Omega I_\theta-t^{-q-1}A^m
 \left(\left(q+\frac{2m}5\right)I
 +\frac25 A I_a+I_\theta\right).
\end{align*}
Both $\Omega(a)I_\theta$ and
$(q+2m/5)I+(2/5)aI_a+I_\theta$ are smooth and
periodic in $\theta$. Therefore,
we obtain
\begin{equation}\label{eq:derivative-rule}
 \left|\frac{d^j}{dt^j}
 \left[t^{-q}A^mI(A,\theta)\right]\right|
 \le C_jt^{-q}A^m,\qquad 0\le j\le3.
\end{equation}
Applying \eqref{eq:derivative-rule} to each remainder
in \eqref{eq:D0-error-exact}, we obtain
\begin{align*}
 \left|\frac{d^j}{dt^j}
 \left(D_0-\frac{A}{\omega t}d(\theta)\right)\right|
\le C_j\left(A^4+\frac{A^2}{t}+\frac{A}{t^2}\right)=o(A/t), \qquad 
\left|\frac{d^j}{dt^j}\left(\frac{A}{\omega t}d(\theta)\right)\right|=O(A/t)
\end{align*}
as $t\to\infty$ for any $0\le j\le3$.
This proves \eqref{eq:D0-derivative-error}.

\medskip\noindent
\emph{Step 3. Proof of the remaining assertions.}
Set $E_D=D_0-Ad(\theta)/(\omega t)$.
Differentiating this identity, we obtain
\begin{align*}
 tD_0'=\frac{A}{\omega}
 \left(\theta'd'-\frac{7}{5t}d\right)+tE_D',\qquad
 tD_0''=\frac{A}{\omega}
 \left((\theta')^2d''+\theta''d'
 -\frac{14}{5t}\theta'd'
 +\frac{84}{25t^2}d\right)+tE_D''.
\end{align*}
Since
\[
 \theta'=\omega+O(A^2+t^{-1}),\qquad
 \theta''=\frac{\omega A^2}{30t}+\frac1{t^2}, \qquad  t(|E_D'|+|E_D''|)
 \le C(tA^4+A^2+A/t),
\]
we obtain
\begin{align*}
 |tD_0'-Ad'|+|tD_0''-\omega Ad''|
\le C(A^3+A/t)+t(|E_D'|+|E_D''|)\le Ct^{-3/5}.
\end{align*}
This proves \eqref{eq:D0-derivative-leading}.
Moreover, it follows from
\eqref{eq:D0-derivative-error} that
\[
 |D_0|+t|D_0'|\le CA,\qquad
 \frac{|D_0|}{t}\le Ct^{-12/5},
\]
which gives \eqref{eq:D-condition} and $\mathcal D(t)\le CA(t)$.

We now prove the lower bound for $\mathcal{D}$. Note that $d'(\pi/2)=2$
and $\theta'\ge\omega/2$ for all sufficiently large $t$.
Hence, there exists 
$t_*\in[t,t+4\pi/\omega]$ such that
$\theta(t_*)\equiv\pi/2\pmod{2\pi}$.
By \eqref{eq:D0-derivative-leading}, we have
\[
 \mathcal D(t)\ge t_*|D_0'(t_*)|
 \ge 2A(t_*)-Ct_*^{-3/5}\ge A(t)
\]
for all sufficiently large $t$.  This completes the proof.
\end{proof}
\subsection[Verification of the oscillatory conditions on H]{Verification of the oscillatory conditions on $H$}
\begin{lemma}\label{lem:H-oscillation}
Let $f$ be the nonlinearity reconstructed by Lemma \ref{lem:FIRT-D} from $D_0$ in
Lemma \ref{lem:D0}. Then, for $g=\log f$ and $H=gg''/(g')^2$, we have
\begin{equation}\label{eq:H-limits}
 \lim_{u\to\infty}\frac{H'}{g'/g}=0,\qquad
 \liminf_{u\to\infty}\frac{H''}{(g'/g)^2}=-\infty,\qquad
 \limsup_{u\to\infty}\frac{H''}{(g'/g)^2}=\infty.
\end{equation}
\end{lemma}
\begin{proof}
We set $\phi(\rho)=\Psi(V_0(\rho))$ and $t=2\sqrt\rho$. Throughout this proof, we write $g=g(\phi(\rho))$ and $H=H(\phi(\rho))$. Then, by Lemma \ref{lem:FIRT-D}, $f$ satisfies \eqref{asF2}. Moreover, $\Psi''=k\Psi'$.

By \eqref{eq:D-k} and Lemma \ref{lem:FIRT-D}, we have
\[
 \frac{\phi_{\rho\rho}}{\phi_\rho}
 =\frac{V_0''}{V_0'}+k(V_0)V_0'
 =-\frac{1}{B\rho}+\frac{\rho+1}{B\rho^2}D_0(t).
\]
Since $f(\Psi(V))=e^V\Psi'(V)$ and $V_0'=\rho/(\rho+1)$,
\begin{align*}
 g&=V_0+\log\frac{\phi_\rho}{V_0'}
 =\rho-\log\rho+\log(4/B)+\log\phi_\rho\\
 &=\rho-(1+\frac{1}{B})\log\rho
 +\frac{1}{B}\int_{\rho_0}^{\rho}\frac{s+1}{s^2}D_0(2\sqrt{s})\,ds+C_0,
\end{align*}
where $\rho_0>0$ is fixed and sufficiently large and $C_0$ is a constant. By \eqref{eq:D-condition}, the integral is bounded. In particular,
\begin{equation}\label{eq:H-g-explicit}
 g=\rho+O(\log t),\qquad
 g_\rho=1-\frac{4(1+1/B)}{t^2}
 +\frac4{Bt^2}\left(1+\frac4{t^2}\right)D_0(t).
\end{equation}
On the other hand, since
\begin{equation*}
 g'=g_\rho/\phi_\rho, \quad    g''=(g_{\rho\rho}-g_\rho\phi_{\rho\rho}/\phi_\rho)/\phi_\rho^2,
\end{equation*}
we obtain the following:
\begin{align}\label{eq:H-direct-identity}
 g_\rho H=g\left(\frac{g_{\rho\rho}}{g_\rho}
 -\frac{\phi_{\rho\rho}}{\phi_\rho}\right)=\frac{g}{\rho}\Gamma(t),
\end{align}
where
\begin{equation*}
    \Gamma(t)=\left[\frac{1}{B}(1-D_0)-\frac{4}{Bt^2}D_0
 +\frac{t}{2}(\log g_\rho)_t\right].
\end{equation*}

We claim that
\begin{equation}\label{eq:H-t-derivatives}
 H_t=-\frac{1}{B} D_0'+O(t^{-2}),\qquad H_{tt}=-\frac{1}{B} D_0''+O(t^{-2}).
\end{equation}
Indeed, it follows from Lemma \ref{lem:D0} that $D_0^{(j)}=O(t^{-7/5})$ for $0\le j\le3$.  Hence, by \eqref{eq:H-g-explicit}, we have
\begin{equation*}
\frac{g}{\rho g_{\rho}}=1+O(t^{-2}\log t), \quad
(\frac{g}{\rho g_{\rho}})_{t}=O(t^{-3}\log t), \quad (\frac{g}{\rho g_{\rho}})_{tt}=O(t^{-3}\log t).
\end{equation*}
Moreover, since 
\begin{align*}
 (\log g_\rho)_t&=\frac{(g_\rho)_t}{g_\rho}=O(t^{-3}),\qquad
 (\log g_\rho)_{tt}=\frac{(g_\rho)_{tt}}{g_\rho}
 -\frac{((g_\rho)_t)^2}{g_\rho^2}=O(t^{-3}),\\
 (\log g_\rho)_{ttt}&=\frac{(g_\rho)_{ttt}}{g_\rho}
 -\frac{3(g_\rho)_t(g_\rho)_{tt}}{g_\rho^2}
 +\frac{2((g_\rho)_t)^3}{g_\rho^3}=O(t^{-3}),
\end{align*}
we obtain
\begin{equation*}
\Gamma=\frac{1}{B}(1-D_0)+O(t^{-2}), \quad \Gamma_{t}= -\frac{D_0'}{B}+O(t^{-2}), \quad \Gamma_{tt}=-\frac{D_0''}{B}+O(t^{-2}).
\end{equation*}
As a result, by \eqref{eq:H-direct-identity}, we obtain \eqref{eq:H-t-derivatives}.

Finally, by the chain rule,
\[
 \frac{H'}{g'/g}=\frac{g}{g_t}H_t=-\frac{tD_{0}'}{2B}+O(t^{-1}),\qquad
 \frac{H''}{(g'/g)^2}=\left(\frac{g}{g_t}\right)^2
 \left(H_{tt}-\frac{\phi_{tt}}{\phi_t}H_t\right)=-\frac1{4B}t^2D_0''+O(1).
\]
Here we used the fact that $D_{0}^{(j)}=O(t^{-7/5})$ for $0\le j\le 3$ and
\begin{equation*}
 \frac{g}{g_t}=\frac{2g}{tg_\rho}=\frac{t+O(t^{-1}\log t)}{2}, \quad \frac{\phi_{tt}}{\phi_t}=\frac1t+\frac t2\frac{\phi_{\rho\rho}}{\phi_\rho}
 =O(t^{-1}).   
\end{equation*}
Thanks to 
\eqref{eq:D0-derivative-leading}, we obtain
\begin{align}
 \frac{H'}{g'/g}=-\frac{A(t)d'(\theta)}{2B}+o(A),\qquad \frac{H''}{(g'/g)^2}=-\frac1{4B}t^2D_0''+O(1)
 =-\frac{\omega tA}{4B}d''(\theta)+o(tA).
\end{align}
Thus, we obtain the first limit of \eqref{eq:H-limits}. Moreover, we recall that $\theta'\to\omega>0$. Thus, we can choose a sequence $t_n\to\infty$ such that $d''(\theta(t_{2n}))=2$ and $d''(\theta(t_{2n-1}))=-2$ for any sufficiently large $n$. By using the above estimate again, we obtain the other limits of \eqref{eq:H-limits}. 
\end{proof}
\subsection*{Acknowledgements}
The author is grateful to Professors Daisuke Naimen,
Hiroaki Kikuchi,
Norisuke Ioku, and Yohei Fujishima for many fruitful
discussions and valuable exchanges of ideas at various conferences over the past several years.

\subsection*{AI Use Declaration}
The author had been investigating the problem addressed
in this paper for nearly three years. In the final few
months of this research, the author used ChatGPT
(GPT-6.2, OpenAI) and shared the research notes
accumulated over the preceding years.
The main ideas and approaches originated with the author.
ChatGPT contributed to the development of these ideas and
to the technical details of the construction.
The author independently verified the resulting
mathematical arguments and takes full responsibility
for the correctness and presentation of the final results.

{\small
\bibliographystyle{abbrv}
\bibliography{manuscript.bib}
}

\end{document}